\documentclass[11pt,reqno]{amsart}
\usepackage[T1]{fontenc}
\usepackage{lmodern,amssymb,mathtools,booktabs,microtype}
\usepackage{graphicx}
\usepackage{float}
\usepackage[margin=1.04in]{geometry}
\usepackage{cite}
\usepackage[colorlinks=true,citecolor=blue,linkcolor=blue,urlcolor=blue]{hyperref}
\usepackage{tikz}
\hypersetup{pdftitle={Geometric rigidity and flexibility in inverse obstacle scattering from a single far-field pattern},pdfauthor={Huaian Diao, Hongyu Liu, Longyue Tao}}
\numberwithin{equation}{section}
\newtheorem{theorem}{Theorem}[section]
\newtheorem{proposition}{Proposition}[section]
\newtheorem{corollary}{Corollary}[section]
\newtheorem{lemma}{Lemma}[section]
\theoremstyle{definition}
\newtheorem{definition}{Definition}[section]
\theoremstyle{remark}
\newtheorem{remark}{Remark}[section]
\title[Rigidity and flexibility in inverse obstacle scattering]{Geometric rigidity and flexibility in inverse obstacle scattering from a single far-field pattern}

\author{Huaian Diao}
\address{School of Mathematics, Jilin University, Changchun 130012, China}
\email{diao@jlu.edu.cn, hadiao@gmail.com}

\author{Hongyu Liu}
\address{Department of Mathematics, City University of Hong Kong, Kowloon, Hong Kong SAR, China}
\email{hongyu.liuip@gmail.com, hongyliu@cityu.edu.hk}

\author{Longyue Tao}
\address{Department of Mathematics, City University of Hong Kong, Kowloon, Hong Kong SAR, China}
\email{sdyctly@163.com, longyue.tao@my.cityu.edu.hk}

\date{}
\makeatletter
\@ifundefined{subjclassname@2020}{\@namedef{subjclassname@2020}{\textup{2020} Mathematics Subject Classification}}{}
\makeatother
\begin{document}

\begin{abstract}
We investigate geometric rigidity and flexibility in inverse obstacle scattering under Dirichlet, Neumann and Robin boundary conditions.
The uniqueness and stability problems in inverse scattering by polyhedral obstacles from a single far-field pattern are now resolved for all three classical boundary conditions.
We show that geometric restrictions are essential for uniqueness in all three cases.
In every dimension $n\ge2$, the far-field pattern of a single prescribed plane wave need not determine the volume of a sound-soft or sound-hard obstacle even when its convex hull is known.
In the Robin case, even the convex hull can remain undetermined.
For any prescribed plane wave or point source, two distinct smooth strictly convex obstacles can produce the same nonzero far-field pattern under a common smooth spatial impedance.
Even this flexibility is subject to geometric constraints.
In three dimensions, a common far-field pattern forces their interiors to overlap, even for independently chosen impedances with positive imaginary parts.
\end{abstract}
\maketitle
% Accommodate the AMS title-page footnotes at the first page break.
\enlargethispage{4pt}

\section{Introduction}\label{sec:main}

A longstanding problem in inverse acoustic scattering is whether a single far-field pattern at a fixed wavenumber uniquely determines an obstacle~\cite{colton2000recent,colton2018looking}.
We show that geometric restrictions are essential for uniqueness under Dirichlet, Neumann and Robin boundary conditions.
In each case, even the volume of an obstacle homeomorphic to a closed ball can remain undetermined.

\subsection{Problem formulation}\label{sec:forward-components}

Let $\Sigma\subset\mathbb R^n$, $n\ge2$, be a compact obstacle of one of the classes in Section~\ref{sec:main-results}, with connected exterior $\mathbf{G}=\mathbb R^n\setminus\Sigma$.
A polyhedral obstacle may consist partly or entirely of faces with two exterior sides.
Fix a wavenumber $k>0$ and prescribe a single incident field
\begin{equation}\label{eq:main-inc}
 u^i(\mathbf{x})=
 \begin{cases}
 \mathrm{e}^{\mathrm{i}k\mathbf{p}\cdot \mathbf{x}}, & \mathbf{p}\in\mathbb S^{n-1} \quad\text{(plane wave)},\\[2pt]
 \Phi(\mathbf{x},\mathbf{z}):=\dfrac{\mathrm{e}^{\mathrm{i}k|\mathbf{x}-\mathbf{z}|}}{4\pi|\mathbf{x}-\mathbf{z}|},\quad \mathbf{x}\ne \mathbf{z},
   & n=3,\ \mathbf{z}\in\mathbf{G} \quad\text{(unit point source)}.
 \end{cases}
\end{equation}
Here $\mathbf{p}$ is the incident direction and $\Phi(\cdot,\mathbf{z})$ is the outgoing fundamental solution of the Helmholtz equation in $\mathbb R^3$.

The direct problem is to find the scattered field $u^s$ satisfying
\begin{equation}\label{eq:scattering-model}
\begin{cases}
 \Delta u^s+k^2u^s=0 & \text{in }\mathbf{G},\\[1ex]
 Bu=0 & \text{on }\partial\mathbf{G},\\[1ex]
 \displaystyle\lim_{r\to\infty}r^{\frac{n-1}{2}}
 \left(\frac{\partial u^s}{\partial r}-\mathrm{i}ku^s\right)=0
 & (r=|\mathbf{x}|).
\end{cases}
\end{equation}
Here $u=u^i+u^s$ is the total field and the boundary operator $B$ is given by
\[
 Bu=
 \begin{cases}
  u & \text{for a sound-soft obstacle (Dirichlet)},\\[2pt]
  \partial_\nu u & \text{for a sound-hard obstacle (Neumann)},\\[2pt]
  \partial_\nu u+\eta u & \text{for an impedance obstacle (Robin)}.
 \end{cases}
\]
We impose $Bu=0$ in the weak trace sense on each boundary side, with the unit normal $\nu$ pointing into $\mathbf{G}$.
On a face with two exterior sides, the normals are opposite and, in the Robin case, the impedances may differ.
In the generalized impedance formulation~\cite{diao2026stably}, $\eta=0$ gives the Neumann condition and $\eta=+\infty$ formally denotes the Dirichlet condition.
In the Robin case, the complex impedance $\eta$ is essentially bounded and satisfies the passivity condition $\Im\eta\ge0$ almost everywhere on each boundary side~\cite{cakoni2001direct,ivanyshyn2011inverse}.

We require $u^s\in H^1(\mathbf{G}\cap B_r)$ for all sufficiently large $r$, where $B_r(\mathbf{y})=\{\mathbf{x}:|\mathbf{x}-\mathbf{y}|<r\}$ and $B_r=B_r(0)$.
For a point source, $u^s$ satisfies the Helmholtz equation throughout $\mathbf{G}$ and is therefore regular at $\mathbf{z}$.

The far-field pattern $u_\infty$ is defined by the asymptotic expansion~\cite{colton2000recent,colton2018looking,liu2017stable}
\begin{equation}\label{eq:main-far}
 u^s(r\hat{\mathbf{x}})=
 \frac{\mathrm{e}^{\mathrm{i}kr}}{r^{(n-1)/2}}
 \bigl(u_{\infty}(\hat{\mathbf{x}})+O(r^{-1})\bigr),\qquad r\to\infty.
\end{equation}
The Sommerfeld radiation condition in \eqref{eq:scattering-model} and the expansion \eqref{eq:main-far} hold uniformly in the observation direction $\hat{\mathbf{x}}=\mathbf{x}/|\mathbf{x}|\in\mathbb S^{n-1}$.

Fix the type of boundary condition and a single incident field as in \eqref{eq:main-inc}.
We ask whether the full complex far-field pattern uniquely determines the obstacle and, in the Robin case, its boundary impedance,
\begin{equation}\label{eq:main-map}
 u_{\infty}(\hat{\mathbf{x}}),\quad \hat{\mathbf{x}}\in\mathbb S^{n-1}
 \quad\longmapsto\quad
 \begin{cases}
  \Sigma & \text{(Dirichlet or Neumann)},\\[2pt]
  (\Sigma,\eta) & \text{(Robin)}.
 \end{cases}
\end{equation}
When the spatial impedance is prescribed, only the shape is unknown.
Each candidate boundary carries the restriction of the same function $\eta$.

\subsection{Main results}\label{sec:main-results}

For a fixed incident field, the far-field pattern determines the scattered field in the unbounded component of the common exterior by Rellich's lemma and unique continuation~\cite{colton2000recent,colton2018looking,colton2019inverse,kress2007uniqueness} (see \eqref{eq:pair-rellich}).
Can the resulting total field satisfy $Bu=0$ on two distinct boundaries?
We refer to uniqueness of the shape within a given class as \emph{geometric rigidity} and to nonuniqueness as \emph{geometric flexibility}.
We first study rigidity for polyhedral obstacles and then examine when uniqueness fails and what geometric constraints remain.

\subsubsection{Rigidity and stability for polyhedral obstacles}\label{sec:polyhedral-results}

For $n\ge3$, we consider a \emph{general polyhedral obstacle}~\cite{liu2006uniqueness,rondi2023unique} of the form
\begin{equation}\label{eq:polyhedral-obstacle}
  \Sigma=\left(\bigcup_{j=1}^{M}P_j\right)\cup\left(\bigcup_{\ell=1}^{L}F_\ell\right)\subset\mathbb{R}^n,
\end{equation}
where $P_j$ and $F_\ell$ are closed polytopes of dimensions $n$ and $n-1$, respectively.
Either union may be empty, but $\Sigma$ is nonempty and its exterior is connected.
For polyhedral obstacles we use a single incident plane wave.
In the Robin case, the direct problem \eqref{eq:scattering-model} has a unique solution (see Section~\ref{sec:common-exterior}).

The far-field pattern of a single plane wave uniquely determines a solid polyhedral obstacle in both the Dirichlet and Neumann cases~\cite{alessandrini2005determining,elschner2008uniqueness,rondi2023unique}.
In the Robin case, can we recover both the shape and the impedance of a general polyhedral obstacle from a single far-field pattern?
For $n\ge3$, we recover $\Sigma$ and its piecewise constant impedance ($\Im\eta>0$) without convexity, angle restrictions or nondegeneracy assumptions on the field.

\begin{theorem}\label{thm:single-far-field}
Let $\Sigma,\Sigma'\subset\mathbb{R}^n$, $n\ge3$, be general polyhedral obstacles as in~\eqref{eq:polyhedral-obstacle}, with impedances $\eta$ and $\eta'$, respectively.
Assume that $\Im\eta>0$ and $\Im\eta'>0$ almost everywhere on the respective boundary sides.
On each boundary side, the corresponding impedance is constant on each cell of a finite polyhedral subdivision.
Let $u_\infty$ and $u'_\infty$ be the far-field patterns of~\eqref{eq:scattering-model} for the two configurations and the same single incident plane wave, with fixed wavenumber $k>0$ and direction $\mathbf{p}\in\mathbb{S}^{n-1}$.
If $u_\infty(\hat{\mathbf{x}})=u'_\infty(\hat{\mathbf{x}})$ for all $\hat{\mathbf{x}}\in\mathbb{S}^{n-1}$, then
\[
       \Sigma=\Sigma',\qquad
       \eta=\eta'\quad\text{a.e. on each side of }\partial \Sigma.
\]
\end{theorem}

\begin{remark}\label{rem:polyhedral-uniqueness}
Together with the Dirichlet and Neumann results, Theorem~\ref{thm:single-far-field} settles the single-wave uniqueness problem for the three classes of polyhedral obstacles considered here.
In the sound-soft case, uniqueness holds for general polyhedral obstacles, including those consisting entirely of thin faces~\cite{alessandrini2005determining,liu2006uniqueness}.
For solid sound-soft polyhedra, near-field data from one point source also suffice~\cite{hu2014unique}.
In the sound-hard case, one plane wave suffices for solid polyhedral obstacles~\cite{elschner2008uniqueness,rondi2023unique}, but a flat screen parallel to the incident direction does not scatter.
The planar results for polygons with constant impedance~\cite{cheng2004global,hu2020uniqueness} extend to connected polygons with a different constant on each side~\cite[Remark~4.1]{hu2020uniqueness}.
Theorem~\ref{thm:single-far-field} allows jumps within a face and recovers the impedances on the two sides of a thin face separately.
\end{remark}

Under the a priori assumptions of the artificial test domain (ATD) method~\cite[Sections~2 and~7]{diao2026stably}, the rigidity argument in Theorem~\ref{thm:single-far-field} also yields conditional shape stability in three dimensions.

\begin{theorem}\label{cor:atd-shape-stability}
Let $\mathcal A$ be a compact admissible class of configurations $(\Sigma,\eta)$ satisfying these assumptions.
Here $\Sigma\subset\mathbb R^3$ is the closure of a bounded Lipschitz polyhedral domain with connected exterior, and $\eta$ is piecewise constant with $\Re\eta=0$ and $0<\eta_0\le\Im\eta\le M_0$ for fixed constants $\eta_0,M_0$.
For two configurations $(\Sigma,\eta),(\Sigma',\eta')\in\mathcal A$, let $u_\infty,u'_\infty$ be their far-field patterns for the same incident plane wave with wavenumber $k>0$ and direction $\mathbf{p}\in\mathbb S^2$.
Set
\[
 \varepsilon=\|u_\infty-u'_\infty\|_{L^2(\mathbb S^2)}.
\]
Then there exist constants $C,\gamma>0$ and $\varepsilon_0\in(0,\mathrm{e}^{-1})$, depending only on the a priori parameters of $\mathcal A$ and on $k,\mathbf{p}$, such that
\[
 d_H(\Sigma,\Sigma')
       \le C\bigl[\log\log(1/\varepsilon)\bigr]^{-\gamma},
 \qquad
 0<\varepsilon<\varepsilon_0,
\]
where $d_H$ denotes the Hausdorff distance.
\end{theorem}

\begin{remark}\label{rem:polyhedral-stability}
Under suitable a priori assumptions, a single far-field pattern yields shape stability for sound-soft polyhedral obstacles and solid sound-hard polyhedra~\cite{rondi2008stable,liu2017stable}, as well as for convex impedance polygons~\cite{diao2024stable}.
Theorem~\ref{cor:atd-shape-stability} extends the double-logarithmic ATD estimate~\cite[Theorem~2.3(v)]{diao2026stably} from polygons with constant impedance to three-dimensional polyhedra with piecewise constant impedance.
As anticipated in~\cite[Remark~2.5]{diao2026stably}, the key to both uniqueness and stability is the exclusion of exterior Robin patches (Proposition~\ref{prop:exterior-robin-exclusion}).
For each of the three classical boundary conditions, both uniqueness and conditional shape stability from a single far-field pattern are thus settled for the corresponding class of polyhedral obstacles.
\end{remark}

Theorems~\ref{thm:single-far-field} and~\ref{cor:atd-shape-stability} both assume that the impedance is piecewise constant.
For bounded measurable impedances taking values on the positive imaginary axis, a single far-field pattern still uniquely determines the convex hull of a polyhedral obstacle.

\begin{theorem}\label{thm:real-impedance-hull}
Let $\Sigma,\Sigma'\subset\mathbb{R}^n$, $n\ge3$, be general polyhedral obstacles as in~\eqref{eq:polyhedral-obstacle}, with bounded purely imaginary impedances $\eta,\eta'$, respectively.
Assume that $\Im\eta>0$ and $\Im\eta'>0$ almost everywhere on the respective boundary sides.
No equality between $\eta$ and $\eta'$ is assumed.
Let $u_\infty$ and $u'_\infty$ be the far-field patterns of~\eqref{eq:scattering-model} for the two configurations and the same single incident plane wave, with fixed wavenumber $k>0$ and direction $\mathbf{p}\in\mathbb{S}^{n-1}$.
If $u_\infty(\hat{\mathbf{x}})=u'_\infty(\hat{\mathbf{x}})$ for all $\hat{\mathbf{x}}\in\mathbb{S}^{n-1}$, then
\begin{enumerate}
\item[(i)] The convex hulls satisfy
\[
       \operatorname{conv}(\Sigma)=\operatorname{conv}(\Sigma').
\]
\item[(ii)] If both obstacles are convex, then
\[
       \Sigma=\Sigma'.
\]
If, moreover, $\eta|_{\mathcal{C}},\eta'|_{\mathcal{C}}\in C(\mathcal{C})$ on each side of every open face $\mathcal{C}$ of a common finite polyhedral subdivision of $\partial\Sigma$, then
\[
       \Sigma=\Sigma',\qquad
       \eta=\eta'\quad\text{a.e. on each boundary side}.
\]
\end{enumerate}
\end{theorem}

\subsubsection{Nonuniqueness for sound-soft and sound-hard obstacles}\label{sec:cavity-results}

For sound-soft and sound-hard obstacles, uniqueness can fail once curved boundary patches are allowed.
Even if the convex hull is known, the far-field pattern of a prescribed plane wave need not determine the depth of a cavity.

\begin{theorem}\label{thm:cavity}
Fix $n\ge2$, $k>0$ and $u^i(\mathbf{x})=\mathrm{e}^{\mathrm{i}k\mathbf{p}\cdot\mathbf{x}}$ with $\mathbf{p}\in\mathbb S^{n-1}$.
For each of the Dirichlet and Neumann boundary conditions there exist two compact obstacles $\Sigma\subsetneq\Sigma'$ in $\mathbb R^n$ with connected exteriors and piecewise smooth Lipschitz boundaries such that
\begin{equation}\label{eq:cavity-data}
 \begin{gathered}
 |\Sigma|<|\Sigma'|,\qquad
 \operatorname{conv}(\Sigma)=\operatorname{conv}(\Sigma'),\\
 u=u'\quad\text{in }\mathbf{G}',\qquad
 u_\infty=u'_\infty\not\equiv0\quad\text{on }\mathbb S^{n-1}.
 \end{gathered}
\end{equation}
The pairs $(\Sigma,\operatorname{int}\Sigma)$ and $(\Sigma',\operatorname{int}\Sigma')$ are both homeomorphic to $(\overline B_1,B_1)$.
The open set $\Omega=\operatorname{int}\Sigma'\setminus\Sigma$ is connected, and $k^2$ is an eigenvalue of $-\Delta$ on $\Omega$ of multiplicity exactly two for the chosen boundary condition.
\end{theorem}

\begin{remark}\label{rem:cavity}
Theorem~\ref{thm:cavity} gives negative answers to both the sound-soft and the sound-hard Schiffer problems in every dimension $n\ge2$.
In both cases, a priori geometric restrictions are necessary to guarantee uniqueness from the far-field pattern of a single plane wave.
Even among obstacles homeomorphic to a closed ball, knowledge of the convex hull does not suffice.

We construct a separate pair for each boundary condition.
Both obstacles are nonconvex and have reentrant corners in a planar or meridian section.
Their boundaries coincide outside the cavity.
In the plane one can arrange $|\Sigma'|-|\Sigma|\to5\pi^2/k^2$ along a sequence of pairs.
For $n\ge3$ the volume difference can be arbitrarily large, and both obstacles can be taken invariant under rotations about a common axis parallel to $\mathbf{p}$.
The common far-field pattern may vary along these sequences.
\end{remark}

\subsubsection{Smooth strictly convex obstacles with a common impedance}\label{sec:smooth-results}

Can nonuniqueness persist if the obstacle is smooth and strictly convex?
In dimensions $n\ge3$, Theorem~\ref{thm:real-impedance-hull}(ii) gives uniqueness among convex polyhedra even when the impedance is unknown and takes values on the positive imaginary axis.
For smooth strictly convex obstacles, uniqueness can fail even when the spatial impedance is known and smooth with uniformly positive imaginary part.

For the remaining main results, let $\Sigma\subset\mathbb R^n$, $n\in\{2,3\}$, be a \emph{Lipschitz obstacle}, that is, the closure of a nonempty bounded open set with Lipschitz boundary and connected exterior.
We assume $\Im\eta>0$ almost everywhere on $\partial\Sigma$, so that the direct problem \eqref{eq:scattering-model} is uniquely solvable for either incident field in \eqref{eq:main-inc}~\cite{colton2019inverse,chandler2012numerical}.

For purely imaginary impedance, the Robin condition requires
\[
  \partial_\nu |u|^2=0
\]
wherever $u$ is $C^1$ up to the boundary (see \eqref{eq:common-intensity}).
If two polyhedral obstacles have different convex hulls, one has an exposed vertex outside the convex hull of the other.
The field of the other obstacle is analytic across the faces near this vertex.
If the patterns agreed, this field would satisfy the tangency condition on the exposed faces and hence, by analyticity, along their planes out to infinity.

On an unknown curved boundary, the same condition becomes a differential equation for the surface.
Where $u\ne0$, the normal derivative of its phase determines the impedance trace through \eqref{eq:prelim-phase-robin}.
We seek two distinct surfaces whose impedance traces extend to a single smooth spatial impedance.

\begin{theorem}\label{thm:pair}
Fix $n\in\{2,3\}$, a wavenumber $k>0$, and an incident field $u^i$ as in \eqref{eq:main-inc}.
There exist a bounded purely imaginary spatial impedance $\eta\in C^\infty(\mathbb R^n;\mathbb C)$ with $\inf_{\mathbb R^n}\Im\eta>0$ and two bounded smooth strictly convex obstacles $\Sigma,\Sigma'\subset\mathbb R^n$ with $|\Sigma|\ne|\Sigma'|$.
For the same incident field $u^i$ and impedance $\eta$, their far-field patterns satisfy
\begin{equation}\label{eq:main-pair}
 u_\infty=u'_\infty\not\equiv0
 \qquad\text{on }\mathbb S^{n-1}.
\end{equation}
In the point-source case, $\mathbf{z}$ lies outside both closed obstacles.
\end{theorem}

Section~\ref{sec:numerical} illustrates this result numerically for a ball and a larger nonspherical obstacle under the same incident plane wave and spatial impedance.

\begin{remark}\label{rem:pair-configurations}
Theorem~\ref{thm:pair} also gives a negative answer to the Schiffer problem for impedance obstacles in two and three dimensions.
Even when the spatial impedance $\eta$ is prescribed, smoothness and strict convexity of the obstacle do not suffice for uniqueness from a single far-field pattern.

The counterexamples can be realized in each of the following configurations.
\begin{enumerate}
\item[(i)] $\Sigma$ is a closed disk or ball, $\Sigma\subsetneq\Sigma'$, and the two boundaries are tangent at exactly two points.
When $n=3$, $\Sigma'$ is invariant under rotations about the axis through these points.
For a suitable fixed $\Sigma$, the radial function of $\Sigma'$ about the centre of $\Sigma$ can be chosen arbitrarily close to the radius of $\Sigma$ in any prescribed $C^j(\mathbb S^{n-1})$ norm with integer $j\ge0$.
The common impedance may depend on this choice.
\item[(ii)] When $n=3$, the interiors intersect and neither obstacle contains the other.
The boundaries are tangent at two points and intersect transversely along four open meridional arcs joining them.
\end{enumerate}
In both cases, the exteriors are connected and, when $n=3$, simply connected.
On each boundary, $\Im\eta$ takes values both below and above $k$.
\end{remark}

\medskip

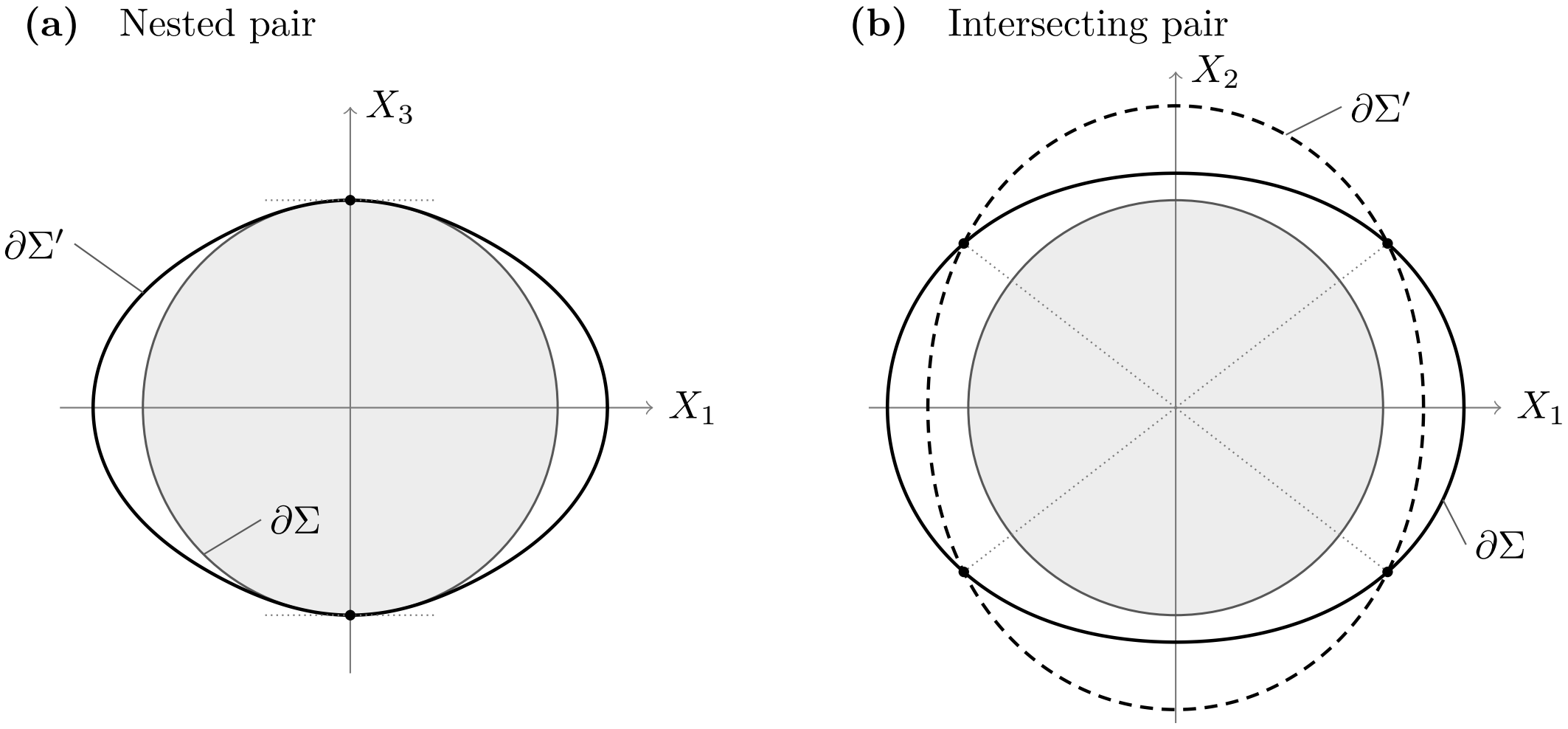
\begin{figure}[H]
\centering
\begin{tikzpicture}[
  x=1.86cm, y=1.86cm, font=\small,
  reference boundary/.style={draw=black!66, line width=.57pt},
  first graph/.style={line width=.86pt, line join=round},
  second graph/.style={line width=.84pt, line join=round,
    dash pattern=on 3.3pt off 2.2pt},
  coordinate axis/.style={->, draw=black!52, line width=.4pt},
  guide/.style={draw=black!52, line width=.42pt, densely dotted},
  callout/.style={draw=black!64, line width=.42pt},
]
\path[use as bounding box] (-1.76,-1.59) rectangle (5.90,1.98);

\node[anchor=west] at (-1.65,1.84) {\textbf{(a)}\quad Nested pair};
\fill[black!7] (0,0) circle[radius=1];
\draw[coordinate axis] (-1.40,0) -- (1.46,0) node[right] {$X_1$};
\draw[coordinate axis] (0,-1.28) -- (0,1.45) node[right] {$X_3$};
\draw[reference boundary] (0,0) circle[radius=1];
\draw[first graph]
  plot[domain=0:360, samples=201, variable=\angle, smooth]
    (\angle:{1+.24*(cos(\angle))^4}) -- cycle;

\draw[callout] (151:{1+.24*(cos(151))^4}) -- (-1.33,.79)
  node[left, inner sep=2pt] {$\partial\Sigma'$};
\draw[callout] (225:1) -- (-.43,-.54)
  node[right, inner sep=2pt] {$\partial\Sigma$};
\foreach \pole in {-1,1}{
  \draw[guide] (-.41,\pole) -- (.41,\pole);
  \fill (0,\pole) circle[radius=1.35pt];
}

\begin{scope}[shift={(3.98,0)}]
  \node[anchor=west] at (-1.65,1.84) {\textbf{(b)}\quad Intersecting pair};
  \fill[black!7] (0,0) circle[radius=1];
  \draw[coordinate axis] (-1.48,0) -- (1.57,0) node[right] {$X_1$};
  \draw[coordinate axis] (0,-1.52) -- (0,1.62) node[right] {$X_2$};
  \draw[reference boundary] (0,0) circle[radius=1];

  % The display radius is 1+.13*c/epsilon, a monotone surrogate for
  % the equatorial ODE radius. The common value of c/epsilon is 9/4.
  \pgfmathsetmacro{\crossangle}{acos(.25)/2}
  \pgfmathsetmacro{\crossradius}{1+.13*2.25}
  \foreach \ray in {\crossangle, {180-\crossangle},
                              {180+\crossangle}, {360-\crossangle}}{
    \draw[guide] (0,0) -- (\ray:\crossradius);
  }
  \draw[first graph]
    plot[domain=0:360, samples=241, variable=\angle, smooth]
      (\angle:{1+.13*(2+cos(2*\angle))}) -- cycle;
  \draw[second graph]
    plot[domain=0:360, samples=241, variable=\angle, smooth]
      (\angle:{1+.13*(2.5-cos(2*\angle))}) -- cycle;
  \foreach \ray in {\crossangle, {180-\crossangle},
                              {180+\crossangle}, {360-\crossangle}}{
    \fill (\ray:\crossradius) circle[radius=1.35pt];
  }
  \draw[callout] (68:{1+.13*(2.5-cos(136))}) -- (.80,1.45)
    node[right, inner sep=2pt] {$\partial\Sigma'$};
  \draw[callout] (-19:{1+.13*(2+cos(38))}) -- (1.40,-.66)
    node[right, inner sep=2pt] {$\partial\Sigma$};
\end{scope}
\end{tikzpicture}
\caption{Schematic sections of the configurations in Remark~\ref{rem:pair-configurations}.
(a) The nested pair in (i), shown in a meridional section with the two tangency points marked.
(b) The intersecting pair in (ii), shown in an equatorial section with $\partial\Sigma$ solid, $\partial\Sigma'$ dashed, and the four intersection rays marked.
The shaded disks are sections of the reference balls.}
\label{fig:nested-crossing}
\end{figure}

Fix a plane wave in three dimensions and the smooth purely imaginary spatial impedance of Remark~\ref{rem:pair-configurations}(i).
Then distinct convex polyhedra produce distinct far-field patterns by Theorem~\ref{thm:real-impedance-hull}(ii), yet the ball and the larger obstacle in Figure~\ref{fig:nested-crossing}(a) produce the same nonzero pattern.

The impedance in Remark~\ref{rem:pair-configurations}(i) may depend on the outer boundary.
Can one spatial impedance accommodate a continuous deformation with unchanged far-field pattern?
In three dimensions we construct such an impedance in $C^{1,\alpha}(\mathbb R^3;\mathbb C)$.

\begin{theorem}\label{thm:family}
Fix a wavenumber $k>0$ and an incident field $u^i$ as in \eqref{eq:main-inc} with $n=3$.
For some $0<\alpha<1$ and $c_0>0$, there exist a bounded purely imaginary spatial impedance $\eta\in C^{1,\alpha}(\mathbb R^3;\mathbb C)$ with $\inf_{\mathbb R^3}\Im\eta>0$ and a smooth family $\{\Sigma_c\}_{0\le c<c_0}$ of pairwise distinct bounded smooth strictly convex obstacles in $\mathbb R^3$.
For the same incident field $u^i$ and impedance $\eta$, their far-field patterns satisfy
\begin{equation}\label{eq:main-family}
 u_{c,\infty}=u_{0,\infty}\not\equiv0
 \qquad\text{on }\mathbb S^2,\quad 0\le c<c_0.
\end{equation}
In the point-source case, a neighbourhood of $\mathbf{z}$ lies in the exterior of every member.
\end{theorem}

\begin{remark}\label{rem:family-configurations}
Theorem~\ref{thm:family} extends the nonuniqueness in Theorem~\ref{thm:pair} to the following two families, each with a fixed spatial impedance.
\begin{enumerate}
\item[(i)] There is a smooth family of axisymmetric obstacles $\Sigma_c$, $0\le c<c_0$, with a common axis through the centre of the closed ball $\Sigma_0$ of radius $a$.
If $0\le c_1<c_2<c_0$, then $\Sigma_{c_1}\subsetneq\Sigma_{c_2}$.
As $c\downarrow0$, the radius about the centre of $\Sigma_0$ converges to $a$ in every $C^j(\mathbb S^2)$ norm, for every integer $j\ge0$.
The coefficient $\eta$ belongs to $C^{1,3/4}(\mathbb R^3;\mathbb C)$ for a plane wave, and can be chosen in $C^{1,\alpha}(\mathbb R^3;\mathbb C)$ for any prescribed $0<\alpha<1$ for a point source.
\item[(ii)] There is a smooth family $\Sigma_\theta^\times$, $\theta\in\mathbb R/\pi\mathbb Z$, of distinct rotated copies of one obstacle about a fixed axis through the centre of a closed reference ball.
Every member contains this ball, and neither of any two distinct members contains the other.
The common impedance $\eta$ is invariant under all rotations about that axis, belongs to $C^{1,5/6}(\mathbb R^3;\mathbb C)$ for either incident field, and gives the same nonzero pattern for the reference ball.
\end{enumerate}
\end{remark}

\subsubsection{Geometric constraints on flexibility}\label{sec:geometric-restrictions}

Even when a single far-field pattern leaves the volume undetermined, it can constrain the relative positions of two obstacles.
In the three-dimensional Robin problem, two smooth strictly convex obstacles with the same pattern must have intersecting interiors, even if their impedances are chosen independently with positive imaginary parts.
For some overlapping pairs, the geometry of an exposed boundary patch rules out a common pattern if the impedance there is purely imaginary on a set of positive area.

\begin{theorem}\label{thm:geometry}
Fix a wavenumber $k>0$ and an incident field $u^i$ as in \eqref{eq:main-inc} with $n=3$.
In the point-source case, assume that $\mathbf{z}$ lies in the exterior of each obstacle.
\begin{enumerate}
\item[(i)] Let $\Sigma,\Sigma'\subset\mathbb R^3$ be bounded smooth obstacles with connected exteriors.
If $\Sigma\cap\Sigma'$ is at most countable, then $u_\infty\not\equiv u'_\infty$ on $\mathbb S^2$ for every pair of boundary impedances
\[
 \eta\in L^\infty(\partial\Sigma;\mathbb C),\qquad
 \eta'\in L^\infty(\partial\Sigma';\mathbb C)
\]
with $\Im\eta>0$ and $\Im\eta'>0$ almost everywhere on the respective boundaries.
In particular, if $\Sigma$ and $\Sigma'$ are strictly convex, then
\[
 u_\infty=u'_\infty\ \text{on }\mathbb S^2
 \quad\Longrightarrow\quad \operatorname{int}\Sigma\cap\operatorname{int}\Sigma'\ne\varnothing.
\]
\item[(ii)] There exist bounded smooth strictly convex obstacles $\Sigma,\Sigma'\subset\mathbb R^3$ with intersecting interiors, neither containing the other, and a nonempty relatively open patch $\Gamma\subset\partial\Sigma\setminus\Sigma'$ such that
\[
 u_\infty\not\equiv u'_\infty
 \qquad\text{on }\mathbb S^2
\]
for every pair of boundary impedances as in~(i) with $\Re\eta=0$ almost everywhere on some measurable subset of $\Gamma$ of positive surface measure.
\end{enumerate}
\end{theorem}

\subsection{Discussion}\label{sec:discussion}

For a fixed incident field, equality of the far-field patterns implies equality of the scattered fields in the unbounded component of the common exterior.
In all three cases, the question is whether more than one admissible boundary is compatible with the resulting total field.

Suppose that the total field $u$ is $C^1$ up to a smooth boundary patch.
In the Dirichlet case, the patch must lie in the zero set of $u$.
In the Neumann case, the gradients of both $\Re u$ and $\Im u$ must be tangent to the patch.
In the Robin case with purely imaginary impedance, $\nabla|u|^2$ must be tangent to the patch, and $\eta$ prescribes the normal derivative of the phase wherever $u\ne0$.

In each example of Theorem~\ref{thm:cavity}, the same total field satisfies the chosen Dirichlet or Neumann condition on two different end walls of a cavity.
The obstacles differ in volume yet have the same convex hull and far-field pattern.
In the Robin examples of Theorems~\ref{thm:pair} and~\ref{thm:family}, distinct smooth strictly convex boundaries are compatible with the same total field and the same spatial impedance.
Here even the convex hull remains undetermined.

To isolate the effect of geometry, fix a plane wave in three dimensions and the $C^{1,3/4}$ spatial impedance of Remark~\ref{rem:family-configurations}(i).
Since this impedance takes values on the positive imaginary axis, a single far-field pattern uniquely determines the shape among convex polyhedra by Theorem~\ref{thm:real-impedance-hull}(ii).
With the same wave and impedance, the total field of the ball satisfies the Robin condition on every boundary of the nested family.
The obstacles grow in volume while their far-field pattern stays fixed.

The spatial impedance $\eta$ is fixed, but its values on the boundary can change as the boundary moves.
For the nested pair in Corollary~\ref{cor:distinct-traces}, the two traces differ on an open set of radial directions.
The normal derivative of the phase $\phi$ of the common total field $u$ can also change with the boundary.
In the nested family, these changes preserve the identity $\eta=-\mathrm{i}\partial_\nu\phi$ on every boundary (see~\eqref{eq:prelim-phase-robin}).

In our planar example, the total field $u$ satisfies the Robin condition on two smooth curves in a thin annulus.
For purely imaginary impedance, every polygonal vertex would have to be a critical point of $|u|^2$.
The annulus contains only two such points, which rules out every polygonal boundary there (Proposition~\ref{prop:discussion-polygon-exclusion}).
This argument requires no analytic extension of the impedance along the sides (cf.~\cite{hu2020uniqueness}).
In three dimensions, two strictly convex obstacles with edges can share a smooth impedance and produce the same pattern (Corollary~\ref{cor:lipschitz-pair}).
Neither convexity nor the presence of edges alone explains geometric rigidity.

Geometry also affects whether an incident wave scatters at all.
In penetrable media, corners, edges and circular conic points can force scattering~\cite{blasten2014corners,paivarinta2017strictly,elschner2018acoustic}.
High curvature can do so under quantitative conditions on the contrast and the incident field~\cite{blasten2021scattering}.
For suitable contrasts, domains with real analytic boundaries can admit non-scattering waves~\cite{salo2021free}.
In our impedance problem, $\Im\eta>0$ rules out a zero far-field pattern for the prescribed incident wave (see \eqref{eq:end-flux}).
In Theorems~\ref{thm:cavity} and~\ref{thm:pair}, the nonzero far-field pattern reveals the presence of an obstacle without determining its shape.

The order of contact between boundaries can limit the regularity of a common impedance.
For the reference field of the nested family, the sphere and any one outer boundary can share a smooth spatial impedance (Proposition~\ref{prop:pair}).
No smooth impedance works for this same field on the sphere and two distinct outer boundaries (Proposition~\ref{prop:sharp}(i)).
The relative position of the obstacles also matters.
For smooth strictly convex obstacles in three dimensions with impedances on the positive imaginary axis, interior overlap is necessary but insufficient for a common far-field pattern (Remark~\ref{rem:pair-configurations}(ii) and Theorem~\ref{thm:geometry}).

A single pattern can exclude an entire class of shapes without revealing whether the obstacle shares its symmetry.
The axisymmetric pattern in Corollary~\ref{cor:axisymmetric-pattern} rules out all polyhedral obstacles under the impedance assumptions of Theorem~\ref{thm:single-far-field} or~\ref{thm:real-impedance-hull}.
Yet a ball and obstacles without this axial symmetry produce that pattern with the same axisymmetric impedance.

Geometric restrictions are essential for uniqueness under all three boundary conditions.
Even when uniqueness fails, geometry still limits which obstacles can produce the same far-field pattern.

\subsection{Related work}

The classical Schiffer problem asks whether the far-field pattern of a single plane wave uniquely determines a sound-soft obstacle~\cite{colton2000recent,colton2018looking,kress2007uniqueness}.
Replacing the Dirichlet condition by a Neumann or Robin condition leads to the corresponding problems for sound-hard or impedance obstacles~\cite{liu2024solving}.
Geometric hypotheses for uniqueness include restrictions on size or location~\cite{colton2018looking,colton1983uniqueness,gintides2005local,ikehata2012uniqueness}, proximity to a reference obstacle~\cite{stefanov2004local} or nonanalyticity of the boundary~\cite{honda2013analytic}.
Other results exploit spherical geometry~\cite{liu2007zeros} or treat a probabilistic version of the problem~\cite{liu2024solving}.

Nonuniqueness is known for concentric sound-soft balls under a specially chosen radial Herglotz wave~\cite{kress2007uniqueness} and for unbounded periodic gratings under a single plane wave~\cite{elschner2010global,xu2023uniqueness}.

For polygonal and polyhedral obstacles~\cite{rondi2023unique}, the number of incident waves needed for uniqueness depends on the boundary condition~\cite{colton2000recent,colton2018looking,colton2019inverse}.
Results for sound-soft polyhedra cover both plane waves~\cite{rondi2003unique,cheng2003uniqueness,alessandrini2005determining} and point sources~\cite{hu2014unique}.
In the sound-hard case, the number of waves also depends on whether thin faces are allowed~\cite{liu2006uniqueness,liu2009recovering,elschner2006uniqueness,elschner2008uniqueness}.
Finitely many waves suffice in certain mixed~\cite{liu2008uniqueness} and impedance problems~\cite{cao2020nodal,cao2022two}.

Joint recovery of shape and impedance has been studied with all incident directions~\cite{cheng2003recovery} and with finitely many waves~\cite{liu2017uniqueness,cheng2004global,hu2020uniqueness,liu2007unique}.
Under angle restrictions, two plane waves determine the convex hull of a polygon~\cite{cao2021some,cao2020nodal} or a convex polyhedron and its impedance~\cite{cao2021novel}.
Earlier single-wave results distinguish rational from irrational dihedral angles~\cite{cao2022two}.
Theorem~\ref{thm:single-far-field} imposes no angle restrictions.

For constant impedance on the positive imaginary axis, two plane waves suffice for convex polygons~\cite{cheng2004global} and one for connected polygons and three-dimensional balls~\cite{liu2017uniqueness,hu2020uniqueness}.
The result for connected polygons also allows impedances admitting entire holomorphic extensions from each side~\cite[Remark~4.1]{hu2020uniqueness}.
The result for balls assumes that both candidates are spherical.
In Figure~\ref{fig:nested-crossing}(a), one boundary is nonspherical and the common impedance varies in space.

Shape stability is known locally for smooth sound-soft obstacles~\cite{sincich2008local} and globally for prescribed classes of sound-soft~\cite{rondi2008stable,liu2017stable} and sound-hard polyhedra~\cite{liu2017stable}.
The ATD method~\cite{diao2026stably} treats shape stability under generalized impedance conditions.
For convex impedance polygons, separate estimates control the shape~\cite[Theorem~1.1]{diao2024stable} and the coefficient~\cite[Theorem~1.2]{diao2024stable}.
On a known boundary, stability for the Robin impedance~\cite{sincich2006stable,alessandrini2013stable} contrasts with possible nonuniqueness for generalized impedance parameters~\cite{bourgeois2010identification}.

With prescribed impedance, different boundaries may support the same field (Section~\ref{sec:discussion}).
The tangency condition in Section~\ref{sec:smooth-results} has an analogue in reactive reflector design, where the surface is tangent to the acoustic intensity field~\cite{diaz2019power}.
In corrosion detection, infinitely many domains can yield the same partial Cauchy data for a harmonic field even with a fixed constant Robin coefficient~\cite[Example~2.1]{cakoni2007integral}.
For planar scattering, the linearized Robin condition excludes nonzero normal displacements when the impedance is purely imaginary and $\Im\eta>k$~\cite[Theorem~5]{serranho2006hybrid}.
The planar pair in Remark~\ref{rem:pair-configurations}(i) lies outside this regime, since $\Im\eta$ takes values on both sides of $k$.

\subsection{Organization of the paper}

Section~\ref{sec:common-fields} derives the constraints that the Robin condition imposes on a boundary for a given exterior field.
In Section~\ref{sec:robin-exclusion} we prove Theorem~\ref{thm:single-far-field} by a finite sequence of reflections and derive Theorem~\ref{cor:atd-shape-stability} by the ATD method~\cite{diao2026stably}.
Section~\ref{sec:hull} proves Theorem~\ref{thm:real-impedance-hull} by extending the tangency condition along face planes.
Section~\ref{sec:cavities} proves Theorem~\ref{thm:cavity} by connecting a cavity with two possible end walls to the exterior through a narrow channel.
In Sections~\ref{sec:proofs} and~\ref{sec:family} we solve the tangency equation along meridians and extend the impedance traces for each pair or family to a single spatial impedance (Theorems~\ref{thm:pair} and~\ref{thm:family}).
Section~\ref{sec:obstructions} proves the geometric restrictions in Theorem~\ref{thm:geometry}, and Section~\ref{sec:numerical} illustrates the nested case numerically.
Appendix~\ref{app:reference-fields} constructs the reference fields, and Appendix~\ref{app:rational-bounds} verifies the polynomial bounds needed for plane waves in three dimensions.
Appendices~\ref{app:selection} and~\ref{app:channel} give the wall selection and channel estimates used in Section~\ref{sec:cavities}.

\section{Common exterior fields and impedance boundary conditions}\label{sec:common-fields}

\subsection{The scattering problem and the common exterior}\label{sec:common-exterior}

For a general polyhedral obstacle \eqref{eq:polyhedral-obstacle}, the passivity condition $\Im\eta\ge0$ on each boundary side ensures that the direct problem \eqref{eq:scattering-model} has a unique solution.
To treat the traces on opposite sides of a face separately, we partition the truncated exterior into finitely many Lipschitz cells.
This gives a compact embedding of $H^1$ into $L^2$ and compact trace maps into $L^2$ on the individual sides.
Together with the G{\aa}rding inequality for the negative outgoing Dirichlet-to-Neumann map on the enclosing sphere, these compactness properties give a Fredholm formulation of index zero.
For the homogeneous problem, the imaginary part of Green's identity shows that the outgoing flux and the integrals of $(\Im\eta)|u|^2$ over all boundary sides sum to zero.
Each term is nonnegative and hence vanishes.
Rellich's lemma and unique continuation give uniqueness and hence existence.

We now compare two obstacles $\Sigma,\Sigma'$ with the same type of boundary condition at a fixed wavenumber and for the same incident field.
In the Robin case we allow the boundary impedances $\eta,\eta'$ to differ.
Denote their exteriors by $\mathbf{G},\mathbf{G}'$, their total fields by $u=u^i+u^s$ and $u'=u^i+(u')^s$, and their far-field patterns by $u_\infty,u'_\infty$, respectively.
Let $\mathbf{G}_\infty$ be the unbounded component of $\mathbf{G}\cap\mathbf{G}'$.
By Rellich's lemma and unique continuation~\cite{colton2019inverse},
\begin{equation}\label{eq:pair-rellich}
 u_\infty=u'_\infty\quad\text{on }\mathbb{S}^{n-1}
 \quad\Longrightarrow\quad
 u^s=(u')^s\quad\text{in }\mathbf{G}_\infty.
\end{equation}
The total fields agree there wherever $u^i$ is defined, and both scattered fields are regular at the source in the point-source case.
If two polyhedral obstacles have the same far-field pattern and an open face of $\Sigma$ lies in $\mathbf{G}'$, then $u'$ inherits the boundary condition of $u$ on each side of the face adjacent to $\mathbf{G}_\infty$.

\subsection{Nonvanishing of the scattered field}\label{sec:nonvanishing}

For either incident field in \eqref{eq:main-inc}, a Lipschitz obstacle $\Sigma$ with $\Im\eta>0$ almost everywhere has a nonzero far-field pattern.
Indeed, if $u_\infty\equiv0$, Rellich's lemma and unique continuation would give $u^s=0$ in the exterior.
The incident field is nonvanishing and solves the Helmholtz equation near $\Sigma$, so Green's identity on $\operatorname{int}\Sigma$ would give
\begin{equation}\label{eq:end-flux}
 0=\Im\int_{\partial\Sigma}
       \overline{u^i}\,\partial_\nu u^i\,\mathrm{d}S
   =-\int_{\partial\Sigma}(\Im\eta)|u^i|^2\,\mathrm{d}S<0 .
\end{equation}

For polyhedral obstacles the same conclusion holds under a weaker sign condition.

\begin{lemma}\label{lem:nonzero-scattered-field}
Let $\Sigma$ be a general polyhedral obstacle as in~\eqref{eq:polyhedral-obstacle}, and let $u=u^i+u^s$ solve~\eqref{eq:scattering-model}.
Assume that $\Im\eta\ge0$ almost everywhere on each boundary side and that on every face with two exterior sides the two impedances have nonzero sum almost everywhere.
Then $u^s\not\equiv0$ in $\mathbf{G}$ and $u_\infty\not\equiv0$ on $\mathbb S^{n-1}$.
\end{lemma}

\begin{proof}
If $u^s\equiv0$, the plane wave satisfies the Robin condition, so $\eta=-\mathrm{i} k\,\mathbf{p}\cdot\nu$ almost everywhere on each side.
The impedances on opposite sides of a thin face would sum to zero.
Thus $\Sigma$ is a union of solid polytopes and has positive volume.
On every open face, $\Im\eta\ge0$ gives $\mathbf{p}\cdot\nu\le0$.
Since the flux of the constant vector $\mathbf{p}$ through $\partial\Sigma$ is zero, $\mathbf{p}\cdot\nu=0$ on every face.
Applying the divergence theorem to $(\mathbf{x}\cdot\mathbf{p})\mathbf{p}$ now gives
\begin{equation}\label{eq:solid-normal-span}
        0=\int_{\partial\Sigma}(\mathbf{x}\cdot\mathbf{p})(\mathbf{p}\cdot\nu)\,\mathrm{d}S
        =|\Sigma|>0.
\end{equation}
This contradiction proves the first assertion, and Rellich's lemma gives the second.
\end{proof}

\subsection{The boundary condition for a given field}\label{sec:common-robin}

We first consider a known polyhedral boundary.

\begin{lemma}\label{lem:impedance-on-faces}
Let two configurations have the same polyhedral obstacle \eqref{eq:polyhedral-obstacle} and the same far-field pattern for one fixed incident plane wave.
Suppose that on each side of every open face of a common finite polyhedral subdivision the impedances $\eta,\eta'$ are continuous.
Then $\eta=\eta'$ almost everywhere on each boundary side.
\end{lemma}

\begin{proof}
By \eqref{eq:pair-rellich} the total fields coincide in the connected exterior.
Subtracting the Robin conditions gives $(\eta-\eta')u=0$ on each side in the trace sense.
If the coefficients differed at an interior point of a face, continuity would force $u$ and $\partial_\nu u$ to vanish on a smaller open patch.
Extension by zero across the patch and unique continuation would give $u\equiv0$ in the exterior, contradicting $|u^i|=1$ and $u^s=o(1)$ at infinity.
\end{proof}

On an unknown boundary the field constrains the normal.
If $u$ is $C^1$ up to a smooth patch from the chosen side, the Robin condition gives
\begin{equation}\label{eq:common-intensity}
 \partial_\nu|u|^2=2\Re(\overline u\,\partial_\nu u)
 =-2(\Re\eta)|u|^2\qquad\text{almost everywhere on the patch}.
\end{equation}
If $\Re\eta=0$ almost everywhere, continuity makes $\nabla|u|^2$ tangent to the entire patch, including the zeros of $u$.
Where $u\ne0$, write $u=|u|\mathrm{e}^{\mathrm{i}\phi}$ locally.
For purely imaginary $\eta$, the Robin condition then splits into two real conditions,
\begin{equation}\label{eq:prelim-phase-robin}
 \begin{gathered}
 \frac{\partial_\nu u}{u}
 =\frac{\partial_\nu|u|^2}{2|u|^2}
   +\mathrm{i}\partial_\nu\phi,\\
 \partial_\nu u+\eta u=0
 \quad\Longleftrightarrow\quad
 \partial_\nu|u|^2=0,\ \ \eta=-\mathrm{i}\partial_\nu\phi .
 \end{gathered}
\end{equation}
We use \eqref{eq:common-intensity} on exposed faces in Section~\ref{sec:hull} and on curved patches in Section~\ref{sec:overlap}.
In Sections~\ref{sec:proofs} and~\ref{sec:family}, \eqref{eq:prelim-phase-robin} gives the construction in two steps.
We first find a boundary tangent to $\nabla|u|^2$ and then prescribe its impedance by the normal derivative of the phase.

\section{Global uniqueness and stability for polyhedral obstacles}\label{sec:robin-exclusion}

If two distinct polyhedral obstacles have the same far-field pattern, a face of one is exposed in the exterior of the other, as we show in Section~\ref{sec:inverse-proof}.
By \eqref{eq:pair-rellich} the second field satisfies an additional Robin condition on that face.
The main step is to determine when such a condition can hold.

\subsection{Exterior Robin hyperplanes}\label{sec:exterior-patches}

Let $\Pi$ be an affine hyperplane with unit normal $\nu_\Pi$.
We say that $\Pi$ carries an \emph{exterior Robin patch} if there exist a nonempty relatively open patch $\mathcal C_0\subset\Pi\setminus\Sigma$ and a nonzero constant $\eta_\Pi\in\mathbb{C}$ such that the total field $u$ satisfies
\begin{equation}\label{eq:exterior-robin-cell}
        \partial_{\nu_\Pi} u+\eta_\Pi u=0\quad\text{on }\mathcal{C}_0.
\end{equation}

\begin{proposition}\label{prop:exterior-robin-exclusion}
Let $\Sigma\subset\mathbb{R}^n$, $n\ge3$, be a general polyhedral obstacle as in~\eqref{eq:polyhedral-obstacle}, and let $u$ be the total field in~\eqref{eq:scattering-model}.
Let the impedance be constant on each side of each open face of a finite polyhedral subdivision, with $\Im\eta\ge0$.
On a face with two exterior sides assume that the two values have nonzero sum.
If $\Pi$ carries an exterior Robin patch, then
\begin{equation}\label{eq:exterior-robin-normal}
        \eta_\Pi=-\mathrm{i} k\,\mathbf{p}\cdot\nu_\Pi,\qquad
        \nu_\Pi\cdot \nu=0\quad\text{for every unit normal }\nu\text{ to a face of }\partial\Sigma.
\end{equation}
In particular, every exterior Robin patch is excluded if $\Sigma$ has nonempty interior.
\end{proposition}

Let $\mathcal S_\Pi$ denote reflection in $\Pi$.
An exterior Robin patch couples $u$ to $u\circ\mathcal S_\Pi$.
We first derive the local identities needed to propagate this relation across a finite sequence of faces.
If the component of $\mathbf{G}\cap\mathcal S_\Pi\mathbf{G}$ containing the patch were bounded, propagation to infinity would force $u^s$ to vanish, contradicting Lemma~\ref{lem:nonzero-scattered-field}.

\subsection{Reflection at one face}

Odd and even reflection apply to Dirichlet and Neumann data, respectively~\cite{cheng2003uniqueness,alessandrini2005determining,liu2006uniqueness,elschner2006uniqueness,elschner2008uniqueness,liu2009recovering}, and can be combined for mixed conditions~\cite{liu2008uniqueness}.
For Robin data, reflection reverses the normal derivative alone.
A nonlocal extension is available in two dimensions~\cite[Section~4.1, Case~(ii)]{hu2020uniqueness}.
We use the local reflection of D\'iaz and Ludford~\cite[Theorem~2]{diaz1955reflection} in a differential form that can be iterated without prescribing data on the other faces of the reflected region.

\begin{definition}\label{def:hyperplane-reflection}
For an affine hyperplane $\Pi$ with unit normal $\nu_\Pi$ and $\mathbf{x}_0\in\Pi$, write
\[
 \mathcal S_\Pi\mathbf{x}
 =\mathbf{x}-2\bigl((\mathbf{x}-\mathbf{x}_0)\cdot\nu_\Pi\bigr)\nu_\Pi .
\]
For a flat face $\mathcal C\subset\Pi$, put $\mathcal S_{\mathcal C}=\mathcal S_\Pi$.
If $\mathcal M$ is a finite composition of face reflections, the copy of $u$ on $\mathcal M\mathbf{G}$ is $u\circ\mathcal M^{-1}$.

For $\mathbf{a}\in\mathbb R^n\setminus\{0\}$ and $\alpha\in\mathbb C$, set
\[
 \mathcal L_{\mathbf{a},\alpha}(\partial)=\mathbf{a}\cdot\nabla+\alpha,
 \qquad
 \mathcal R_{\mathbf{a},\alpha}(\partial)=\mathbf{a}\cdot\nabla-\alpha.
\]
We write $\mathcal L_\Pi,\mathcal R_\Pi$ for the pair with $(\mathbf{a},\alpha)=(\nu_\Pi,\eta_\Pi)$.
On a specified side of a face $\mathcal C$, $\mathcal L_{\mathcal C},\mathcal R_{\mathcal C}$ denote products of such factors, with directions and constants allowed to vary from factor to factor.
The empty product and the empty composition of reflections are both understood as the identity.
\end{definition}

In a ball centred on an oriented hyperplane, let $B_r^+$ and $B_r^-$ denote the half-balls on the positive and negative sides of the chosen normal.

\begin{lemma}\label{lem:flat-robin-continuation}
Let $\mathbf{x}_0\in\Pi$ and let $u\in H^1(B_r^+(\mathbf{x}_0))$ be a Helmholtz solution satisfying $\mathcal L_\Pi(\partial)u=0$ on $B_r(\mathbf{x}_0)\cap\Pi$ in the weak trace sense, with constant $\eta_\Pi\in\mathbb C$, possibly zero.
Then $u$ has an analytic Helmholtz extension $U$ to some $B_\rho(\mathbf{x}_0)$, $0<\rho<r$, satisfying
\begin{equation}\label{eq:single-reflection}
       \mathcal L_\Pi(\partial)U=\mathcal R_\Pi(\partial)(U\circ\mathcal S_\Pi)
       \qquad\text{in }B_\rho(\mathbf{x}_0).
\end{equation}
\end{lemma}

\begin{proof}
We give the local construction of~\cite[Theorem~2]{diaz1955reflection} for weak data and a complex constant.
Use tangential coordinates $y$ and signed distance $t$ along $\nu_\Pi$.
The function $\mathrm{e}^{\eta_\Pi t}u$ has zero weak Neumann data, so local elliptic regularity for its transformed equation gives smoothness up to the flat boundary.
Thus $(\partial_t+\eta_\Pi)u$ is a Helmholtz solution with zero Dirichlet data.
Denote its odd extension by $f$ and set
\[
 U(y,t)=\mathrm{e}^{-\eta_\Pi t}
 \left(u(y,0)+\int_0^t\mathrm{e}^{\eta_\Pi s} f(y,s)\,\mathrm{d}s\right).
\]
Then $U=u$ for $t>0$ and $(\partial_t+\eta_\Pi)(\Delta+k^2)U=(\Delta+k^2)f=0$.
Since $(\Delta+k^2)U$ vanishes for $t>0$, it vanishes throughout the smaller ball by the first-order equation in $t$.
Hence $U$ is analytic, and \eqref{eq:single-reflection} follows from $\mathcal R_\Pi(\partial)(U\circ\mathcal S_\Pi)=-f\circ\mathcal S_\Pi=f$.
\end{proof}

At a mirrored face the Robin condition holds for the reflected field.
The next lemma transfers the differential identity to the original field.

\begin{lemma}\label{lem:reflection-transfer}
Let $\mathcal C$ be a central hyperplane section of $B_r(\mathbf{x}_0)$ with unit normal $\nu$.
Let $u$ and $v$ be Helmholtz solutions in $B_r(\mathbf{x}_0)$ and $B_r^+(\mathbf{x}_0)$, respectively, with $v\in H^1(B_r^+(\mathbf{x}_0))$.
Suppose that, for a constant $\eta_{\mathcal C}\in\mathbb C$,
\[
 \mathcal L_{\nu,\eta_{\mathcal C}}(\partial)v=0
       \quad\text{on }\mathcal C,\qquad
 \mathcal L_\Pi(\partial)u=\mathcal R_\Pi(\partial)v
       \quad\text{in }B_r^+(\mathbf{x}_0),
\]
where the first equality holds in the weak trace sense.

Then there exist $0<\rho<r$ and operators $\mathcal L_{\mathcal C},\mathcal R_{\mathcal C}$, each a product of three first-order factors as in Definition~\ref{def:hyperplane-reflection}, such that
\begin{equation}\label{eq:mirror-face-reflection}
        \mathcal L_{\mathcal C}(\partial)u
        =\mathcal R_{\mathcal C}(\partial)(u\circ\mathcal S_{\mathcal C})
        \qquad\text{in }B_\rho(\mathbf{x}_0).
\end{equation}
\end{lemma}

\begin{proof}
By Lemma~\ref{lem:flat-robin-continuation}, $v$ extends to a Helmholtz solution $V$ in a smaller ball.
There $\mathcal L_\Pi u=\mathcal R_\Pi V$ by analyticity, and \eqref{eq:single-reflection} holds for $V$ across $\mathcal C$.
Reflecting the first relation replaces $\nu_\Pi$ by $\widetilde\nu_\Pi=\nu_\Pi-2(\nu_\Pi\cdot\nu)\nu$.
The constant-coefficient operators commute, so, suppressing $(\partial)$, we obtain
\[
 \begin{aligned}
 &\mathcal R_{\widetilde\nu_\Pi,\eta_\Pi}
       \mathcal L_{\nu,\eta_{\mathcal C}}\mathcal L_\Pi u\\
 &\quad=\mathcal R_{\widetilde\nu_\Pi,\eta_\Pi}\mathcal R_\Pi
       \mathcal L_{\nu,\eta_{\mathcal C}} V\\
 &\quad=\mathcal R_\Pi\mathcal R_{\nu,\eta_{\mathcal C}}
       \mathcal R_{\widetilde\nu_\Pi,\eta_\Pi}(V\circ\mathcal S_{\mathcal C})\\
 &\quad=\mathcal R_\Pi\mathcal R_{\nu,\eta_{\mathcal C}}
       \mathcal L_{\widetilde\nu_\Pi,\eta_\Pi}(u\circ\mathcal S_{\mathcal C}).
 \end{aligned}
\]
The first and last products give \eqref{eq:mirror-face-reflection}.
\end{proof}

\subsection{A finite sequence of reflections}\label{subsec:finite-reflections}

Here $D$ is a connected open polyhedral subdomain of $\mathbf{G}$.
Its boundary consists of finitely many relatively open $(n-1)$-dimensional faces and a skeleton contained in finitely many affine subspaces of codimension at least two.
At an interior point of a face, $D$ occupies one or both half-balls locally.
In the latter case a path selects the side from which it approaches.

Following the path argument of~\cite[proof of Theorem~1]{liu2006uniqueness}, we pass through successive reflected copies of $D$.
Two reflections can generate a rotation through an irrational multiple of $\pi$~\cite{armstrong1988groups}, so we must rule out accumulation of crossings.

\begin{lemma}\label{lem:finite-reflection-path}
Let $\mathbf{G}\subset\mathbb{R}^n$, $n\ge2$, be a connected open set with compact complement, and let $D\subset \mathbf{G}$ be a bounded polyhedral subdomain as above.
Choose $R>0$ with $\bigl(\mathbb{R}^n\setminus\mathbf{G}\bigr)\cup\overline D\subset B_R$.
There is a polygonal path $\gamma$ in $\mathbf{G}$, starting in $D$ and ending at a point $\mathbf{x}_*$ with $|\mathbf{x}_*|>5R$, along which the following reflection procedure terminates after finitely many steps.
Whenever $\gamma$ reaches the boundary of the current copy $\mathcal M D$, it crosses an open face $\mathcal M\mathcal{C}$ transversely and continues in $\mathcal M\mathcal S_{\mathcal{C}}D$.
The endpoint $\mathbf{x}_*$ lies in the interior of the last copy.
\end{lemma}

\begin{proof}
Choose a polygonal path in $\mathbf{G}$ from $D$ to a point outside $\overline B_{5R}$.
There are only countably many copies $\mathcal M D$, since each is specified by a finite sequence of faces.
For each copy the choices of path vertices for which a vertex lies on a face hyperplane, a segment is parallel to a face, or a segment meets the skeleton form a null set.
Indeed, if a segment meets an affine space of codimension at least two, its endpoints project to linearly dependent vectors in the normal space after translation of the origin to that affine space.
We can therefore perturb the vertices to avoid all these events while preserving the endpoint conditions and keeping the path in $\mathbf{G}$.
At each crossing, reflection takes the incoming half-ball to a half-ball in the next copy, even for a face with two incident sides.

It remains to show that the crossings cannot accumulate on a straight segment.
Parametrize that segment by arc length $t$, and suppose infinitely many crossing times increase to a finite $T$.
On each successive copy put $\mathbf{y}(t)=\mathcal M^{-1}\gamma(t)$.
Reflection fixes the crossing point, so $\mathbf{y}$ is continuous and $1$-Lipschitz, with a limit $\mathbf{y}_*\in\overline D$ as $t\uparrow T$.
Only finitely many face hyperplanes occur in $D$.
Hence every sufficiently late crossing in the original coordinates lies on a hyperplane through $\mathbf{y}_*$.
All subsequent reflections fix $\mathbf{y}_*$ in these coordinates, so $\mathcal M\mathbf{y}_*$ is independent of the current copy and equals $\gamma(T)$ by continuity.
Each late crossing hyperplane in the path coordinates thus contains both the crossing point and $\gamma(T)$.
It contains the line of the segment, contrary to transversality.

Each straight segment therefore has finitely many crossings, and so does the whole path.
The endpoint avoids every reflected face hyperplane and hence lies in the interior of the last copy.

The proof is complete.
\end{proof}

\subsection{The differential identity at infinity}

We now propagate the local identities along the path of Lemma~\ref{lem:finite-reflection-path}.
At the endpoint the original obstacle and its reflected copy are far enough apart for the differentiated fields to define an entire solution.

\begin{lemma}\label{lem:reflection-identity-chamber}
Let $\mathbf{G}$ and $D$ be as in Lemma~\ref{lem:finite-reflection-path}.
Let $u=u^i+u^s$ solve the Helmholtz equation in $\mathbf{G}$, where $u^i$ is an entire Helmholtz solution and $u^s$ is outgoing.
For each regular face $\mathcal C$ of $D$ and each side incident to $D$, choose operators $\mathcal L_{\mathcal C},\mathcal R_{\mathcal C}$ of the form specified in Definition~\ref{def:hyperplane-reflection}.
Assume that, near every point of $\mathcal C$, $u$ has a local analytic Helmholtz extension $U_{\mathcal C}$ from that side and that this extension satisfies
\begin{equation}\label{eq:general-reflection-identity}
        \mathcal L_{\mathcal C}(\partial)U_{\mathcal C}
        =\mathcal R_{\mathcal C}(\partial)(U_{\mathcal C}\circ\mathcal S_{\mathcal C})
\end{equation}
in a small ball centred at that point.
Then $u^s=0$ in $\mathbf{G}$.
\end{lemma}

\begin{proof}
\noindent\textit{Step 1.\enspace Propagating the identity along the path.}

Choose $R$, $\gamma$ and $\mathbf{x}_*$ as in Lemma~\ref{lem:finite-reflection-path}.
As in Figure~\ref{fig:reflection-process}, let $\mathcal M_j$ be the composition after $j$ of the $J$ crossings, with $\mathcal M_0$ the identity, and set $u_j=u\circ\mathcal M_j^{-1}$ on $\mathcal M_j\mathbf{G}$.
If the next face is $\mathcal M_j\mathcal C$, then $\mathcal M_{j+1}=\mathcal M_j\mathcal S_{\mathcal C}$.
Write $\mathcal L_j,\mathcal R_j$ for the operators on the incoming side of $\mathcal C$ transported by $\mathcal M_j$, replacing each direction $\mathbf{a}$ by $\mathcal M_j(\mathbf{a})-\mathcal M_j(0)$.
Set
\[
 \mathcal P_0=\mathcal Q_0=1,\qquad
 \mathcal P_{j+1}=\mathcal L_j\mathcal P_j,\qquad
 \mathcal Q_{j+1}=\mathcal R_j\mathcal Q_j
 \quad(0\le j<J).
\]

We prove inductively that
\begin{equation}\label{eq:path-operator}
        \mathcal P_j(\partial)u=\mathcal Q_j(\partial)u_j
\end{equation}
holds near the corresponding portion of $\gamma$ in $\mathbf{G}\cap\mathcal M_jD$.
The case $j=0$ is immediate.
Assume \eqref{eq:path-operator} holds up to the next crossing.
In a small ball about that point contained in $\mathbf{G}$, the extension $U_j=U_{\mathcal C}\circ\mathcal M_j^{-1}$ agrees with $u_j$ on the incoming half-ball.
Hence $\mathcal P_j u=\mathcal Q_j U_j$ throughout the ball by analyticity.
On the outgoing half-ball the reflection of $U_j$ is $u_{j+1}$, so \eqref{eq:general-reflection-identity} and commutativity give
\[
 \mathcal P_{j+1}u
 =\mathcal L_j\mathcal Q_j U_j
 =\mathcal Q_j\mathcal R_j u_{j+1}
 =\mathcal Q_{j+1}u_{j+1}.
\]
Unique continuation carries this identity along the next portion of $\gamma$.

\smallskip
\noindent\textit{Step 2.\enspace Gluing the fields into an entire solution.}

Thus $\mathcal P u=\mathcal Q u_J$ near $\mathbf{x}_*$, where $\mathcal P=\mathcal P_J$ and $\mathcal Q=\mathcal Q_J$.
Set $\mathbf{c}=\mathcal M_J(0)$.
Since $\mathbf{x}_*\in\mathcal M_JD\subset B_R(\mathbf{c})$ and $|\mathbf{x}_*|>5R$, we have $|\mathbf{c}|>4R$.
The complements of $\mathbf{G}$ and $\mathcal M_J\mathbf{G}$ lie in $B_R$ and $B_R(\mathbf{c})$, respectively.
These balls have disjoint closures, and their common exterior
\[
        E=\mathbb{R}^n\setminus\bigl(\overline B_R\cup\overline B_R(\mathbf{c})\bigr)
\]
is connected.

From $\mathbf{x}_*$ follow a path in $\mathcal M_J\mathbf{G}$ until it first exits $B_{2R}(\mathbf{c})$.
This path lies in $\mathbf{G}\cap\mathcal M_J\mathbf{G}$ and ends in $E$, since $B_{2R}(\mathbf{c})\subset\mathbf{G}$.
By unique continuation, $\mathcal P u=\mathcal Q u_J$ throughout $E$.
The exteriors of the two closed balls cover $\mathbb R^n$, so these two fields define an entire Helmholtz solution $V$.
See Figure~\ref{fig:reflection-process}, where $\Sigma=\mathbb R^n\setminus\mathbf{G}$.

\begin{figure}[htbp]
\centering
\includegraphics[width=\textwidth]{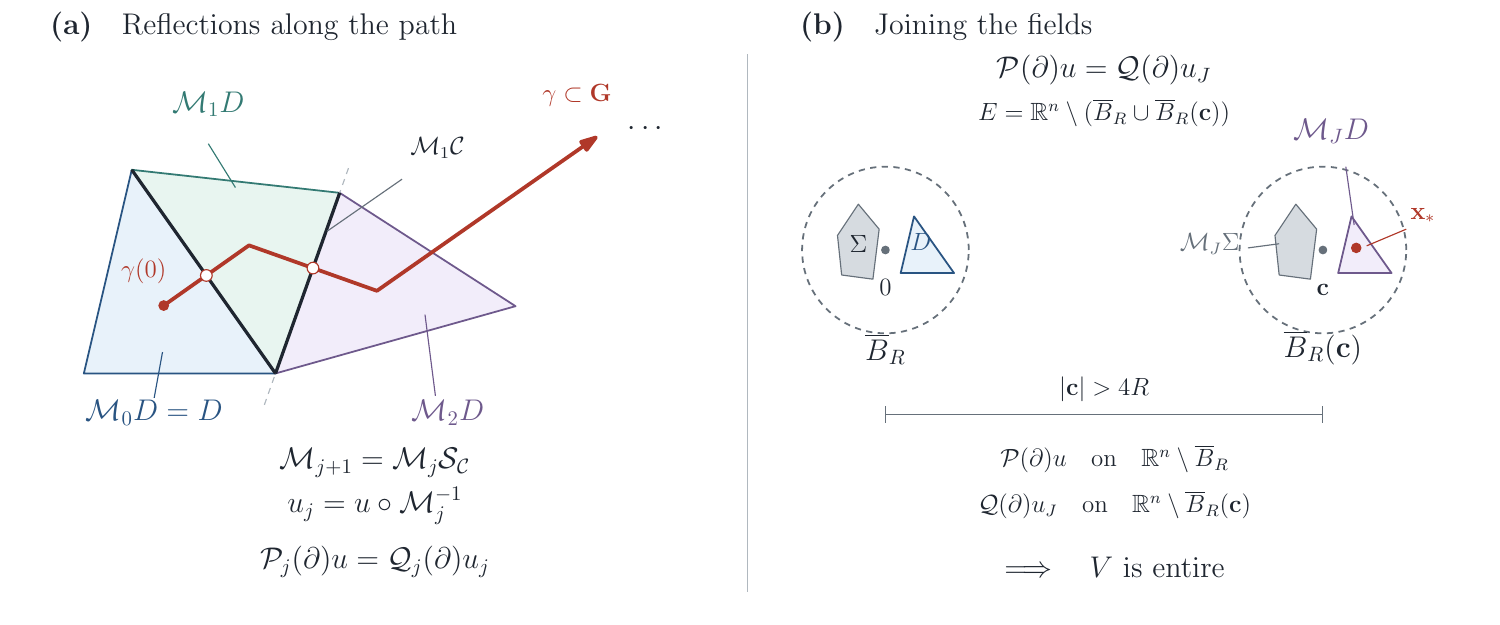}
\caption{Propagation through reflected copies and gluing of the differentiated fields.
(a) The path $\gamma$ crosses successive copies $\mathcal M_jD$, along which the identity~\eqref{eq:path-operator} is propagated.
(b) At the last copy, $\mathcal P(\partial)u$ and $\mathcal Q(\partial)u_J$ agree in the common exterior $E$ of two disjoint closed balls and define the entire solution $V$.
The two panels are drawn at different scales.}
\label{fig:reflection-process}
\end{figure}

\smallskip
\noindent\textit{Step 3.\enspace Vanishing of the scattered field.}

The entire Helmholtz solution $V-\mathcal P(\partial)u^i$ agrees with $\mathcal P(\partial)u^s$ outside $\overline B_R$.
Differentiation of the outgoing Green representation preserves the radiation condition and multiplies the far field by the symbol $\mathcal P(\mathrm{i}k\hat{\mathbf{x}})$.
For the three-dimensional formulas see~\cite[Theorem~1.3, p.~4]{cakoni2023inverse} and~\cite[Expansion Theorem, pp.~272--273]{wilcox1956generalization}.
The same argument using the outgoing fundamental solution applies for all $n\ge2$.
An entire outgoing solution vanishes~\cite[Corollary~1.4, p.~5]{cakoni2023inverse} by Rellich's argument~\cite[pp.~58--59]{rellich1943uber}, so
\begin{equation}\label{eq:far-field-symbol}
        \mathcal P(\mathrm{i} k\hat{\mathbf{x}})\,u_\infty(\hat{\mathbf{x}})=0,\qquad
        \hat{\mathbf{x}}\in\mathbb{S}^{n-1}.
\end{equation}
Each factor $\mathrm{i} k\,\mathbf{a}\cdot\hat{\mathbf{x}}+\alpha$ is nonzero on a dense open subset of the sphere since $\mathbf{a}\ne0$.
The same holds for their finite product, so \eqref{eq:far-field-symbol} and continuity give $u_\infty\equiv0$.
Rellich's lemma~\cite{colton2019inverse} and unique continuation yield $u^s=0$ in $\mathbf{G}$.

The proof is complete.
\end{proof}

\subsection{Exclusion of exterior Robin patches}\label{sec:proof-robin-exclusion}

\begin{proof}[Proof of Proposition~\ref{prop:exterior-robin-exclusion}]
Suppose $\Pi$ carries an exterior Robin patch $\mathcal C_0$ with nonzero coefficient $\eta_\Pi$, as in~\eqref{eq:exterior-robin-cell}.
We prove the two relations in~\eqref{eq:exterior-robin-normal}.

\smallskip
\noindent\textit{Step 1.\enspace Determination of $\eta_\Pi$.}

Shrink $\mathcal C_0$ to a connected patch and let $D_\Pi$ be the component of $\mathbf{G}\cap\mathcal S_\Pi\mathbf{G}$ containing it.
Then $\mathcal S_\Pi D_\Pi=D_\Pi$ since reflection fixes $\mathcal C_0$.
Set $v=u\circ\mathcal S_\Pi$.
As $u$ is analytic across $\mathcal C_0$, Lemma~\ref{lem:flat-robin-continuation} and unique continuation give
\begin{equation}\label{eq:robin-mirror-coupling}
        \mathcal L_\Pi(\partial)u=\mathcal R_\Pi(\partial)v
        \quad\text{in }D_\Pi.
\end{equation}

Figure~\ref{fig:mirrored-face} illustrates the two types of faces that bound $D_\Pi$.

\begin{figure}[htbp]
\centering
\includegraphics[width=\textwidth]{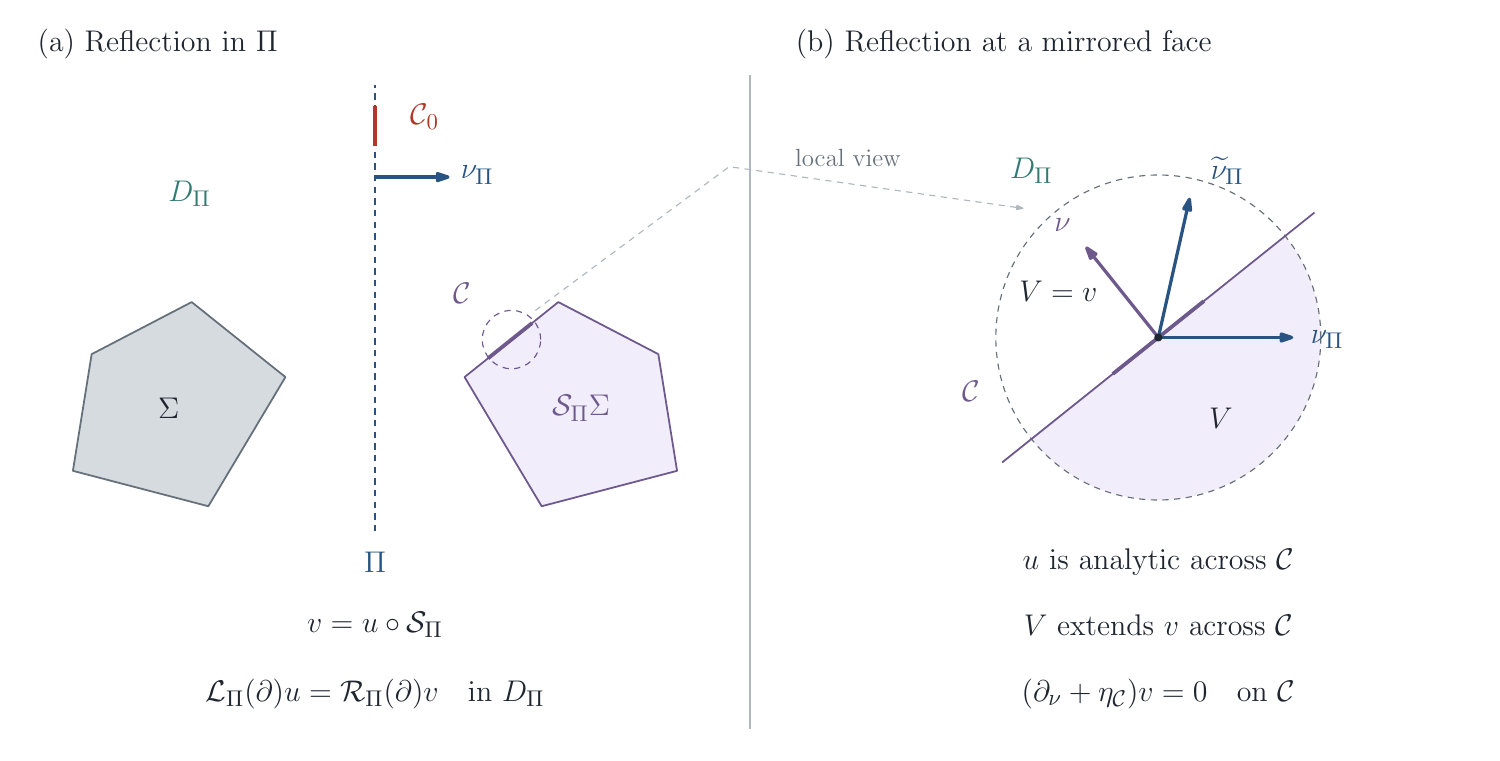}
\caption{Reflected geometry and the application of Lemma~\ref{lem:reflection-transfer} in the proof of Proposition~\ref{prop:exterior-robin-exclusion}.
(a) The obstacle $\Sigma$, its mirror $\mathcal S_\Pi\Sigma$, and the component $D_\Pi$ containing $\mathcal C_0$.
(b) Near a mirrored face $\mathcal C\subset\mathbf{G}$, the original field $u$ is analytic on both sides, while $V$ extends $v$ from the chosen $D_\Pi$ side.
The normal $\nu$ points into that side, and $\widetilde\nu_\Pi$ is the reflection of $\nu_\Pi$ in $\mathcal C$.
The panels use different scales.}
\label{fig:mirrored-face}
\end{figure}

Subdivide the original and reflected faces along their intersections and impedance interfaces.
Suppose that $D_\Pi$ is bounded or that $\mathbf{G}\setminus\overline{D_\Pi}$ has a bounded component.
In either case denote the bounded domain by $D$.
On every regular face of $D$ lying on $\partial\Sigma$, Lemma~\ref{lem:flat-robin-continuation} gives \eqref{eq:general-reflection-identity} from each incident side.
Every other regular face is a mirrored face in $\mathbf{G}\cap\partial D_\Pi$.
There $u$ is analytic across the face, while $v$ satisfies a Robin condition on the side incident to $D_\Pi$.
By \eqref{eq:robin-mirror-coupling} and Lemma~\ref{lem:reflection-transfer}, the identity for $u$ holds in a whole ball and hence from either side incident to $D$.
Lemma~\ref{lem:reflection-identity-chamber} now gives $u^s=0$, contrary to Lemma~\ref{lem:nonzero-scattered-field}.

Thus $D_\Pi$ is unbounded and contains the exterior of a large ball.
Every component of $\mathbf{G}\setminus\overline{D_\Pi}$ would be bounded, so this set is empty.
By reflection,
\[
        \mathbf{G}\subset\overline{D_\Pi},\qquad
        \mathcal S_\Pi\mathbf{G}\subset\overline{D_\Pi}.
\]

On $\Pi$ outside that ball, \eqref{eq:robin-mirror-coupling} reduces to $\mathcal L_\Pi u=0$.
Since $|u^i|=1$ and $u^s,\nabla u^s$ tend to zero at infinity, we obtain $\eta_\Pi=-\mathrm{i} k\,\mathbf{p}\cdot\nu_\Pi$.
In particular, $\eta_\Pi$ is purely imaginary.

\smallskip
\noindent\textit{Step 2.\enspace Orthogonality of the face normals to $\nu_\Pi$.}

Fix a regular face $\mathcal C$ of $\partial\Sigma$ with normal $\nu$ pointing into an exterior side and suppose $a=\nu_\Pi\cdot\nu\ne0$.
By the subdivision and the inclusions in Step~1, a small half-ball on this side at an interior point of $\mathcal C$ lies in $D_\Pi$.
All traces below are taken on a smaller patch where Lemma~\ref{lem:flat-robin-continuation} applies.

No nonzero constant-coefficient tangential differential operator can annihilate the trace of $u$ on this patch.
Indeed, the Robin condition would give zero normal derivative as well, so Cauchy uniqueness and continuation would give the same identity in $\mathbf{G}$.
Decay of the derivatives of $u^s$ at infinity would force the operator to annihilate the plane wave and hence $u^s$ separately.
Its far-field symbol cannot vanish identically, since the tangential projections of the observation directions fill a ball.
As in \eqref{eq:far-field-symbol}, this would give $u_\infty\equiv0$, contrary to Lemma~\ref{lem:nonzero-scattered-field}.

Write $T=\nu_\Pi\cdot\nabla_{\mathcal C}$ and $H=\Delta_{\mathcal C}+k^2$.
For any Helmholtz solution $w$ with $\partial_\nu w=-\lambda w$ on the patch and constants $\lambda,b$, the Cauchy data of $(\partial_{\nu_\Pi}+b)w$ satisfy
\[
 \begin{pmatrix}
  (\partial_{\nu_\Pi}+b)w\\
  -\partial_\nu(\partial_{\nu_\Pi}+b)w
 \end{pmatrix}
 =
 \begin{pmatrix}
  T+b-a\lambda\\
  \lambda(T+b)+aH
 \end{pmatrix}w ,
\]
since $\partial_\nu^2w=-Hw$.
When the left sides agree for two fields, commutativity implies that the determinant of the two operator columns annihilates each trace.
If one field is $u$, this determinant must therefore be the zero operator.

First suppose $\mathcal C$ is also a face of $\mathcal S_\Pi\Sigma$.
Let $\widetilde\eta$ be the impedance of $v$ relative to $\nu$, that is, the value of $\eta$ at the reflected point on the side with normal $\nu-2a\nu_\Pi$.
By \eqref{eq:robin-mirror-coupling}, the columns for $(\lambda,b)=(\eta,\eta_\Pi)$ and $(\widetilde\eta,-\eta_\Pi)$ give
\begin{equation}\label{eq:mirror-tangential-polynomial}
 (\eta-\widetilde\eta)(T^2+a^2 H-\eta_\Pi^2)
 =2a\eta_\Pi(H+\eta\widetilde\eta).
\end{equation}
Since $n\ge3$, we can compare the second-order coefficients in \eqref{eq:mirror-tangential-polynomial} along a tangential direction orthogonal to $\nu_\Pi$.
This gives $a(\eta-\widetilde\eta)=2\eta_\Pi$.
After cancellation of the $k^2$ terms, the constant coefficients give $\eta_\Pi(\eta-\widetilde\eta)=-2a\eta\widetilde\eta$.
Eliminating $\eta_\Pi$ yields $(\eta+\widetilde\eta)^2=0$.
Since both imaginary parts are nonnegative, both impedances are real, contradicting $\eta_\Pi\in\mathrm{i}\mathbb R\setminus\{0\}$.

Otherwise $v$ is analytic across $\mathcal C$.
The inclusion $\mathcal S_\Pi\mathbf{G}\subset\overline{D_\Pi}$ puts both open half-balls in $D_\Pi$, so $\mathcal C$ has two exterior sides.
Let $\eta_+,\eta_-$ be the respective impedances for the normals $\nu,-\nu$.
By \eqref{eq:robin-mirror-coupling}, $\mathcal L_\Pi u$ agrees on both sides with the same analytic field $\mathcal R_\Pi v$.
The columns for $(\eta_+,\eta_\Pi)$ and $(-\eta_-,\eta_\Pi)$ now give
\[
 (\eta_++\eta_-)\bigl[(T+\eta_\Pi)^2+a^2 H\bigr]=0.
\]
This is impossible since $\eta_++\eta_-\ne0$ and the second-order coefficient in the same tangential direction is $(\eta_++\eta_-)a^2$.

Thus $a=0$ on every face, proving \eqref{eq:exterior-robin-normal}.
If $\Sigma$ has nonempty interior, \eqref{eq:solid-normal-span} applied to its solid part with $\mathbf{p}$ replaced by $\nu_\Pi$ contradicts its positive volume.
\end{proof}

\subsection{Joint recovery of the obstacle and the impedance}\label{sec:inverse-proof}

As in the sound-soft problem~\cite{rondi2003unique,alessandrini2005determining}, we allow both solid and thin components.
Here the subdivision of each side into cells of constant impedance is unknown (cf.~\cite{liu2007unique} for partial coatings).

\begin{proof}[Proof of Theorem~\ref{thm:single-far-field}]
By \eqref{eq:pair-rellich}, $u=u'$ in $\mathbf{G}_\infty$.

Suppose $\Sigma\ne\Sigma'$ and, after interchanging the obstacles if necessary, $\Sigma'\cap\mathbf{G}\ne\varnothing$.
We find an exposed face as in~\cite[proof of Theorem~7.1, Part~2]{diao2026stably}.
Refine both geometry and impedance subdivisions by a common finite hyperplane arrangement.
Since $\mathbf{G}$ is open, $\Sigma'\cap\mathbf{G}$ contains a cell of dimension $n$ or $n-1$.
Choose a polygonal path in $\mathbf{G}$ from a distant point into that cell, crossing it transversely if it has dimension $n-1$.
As in Lemma~\ref{lem:finite-reflection-path}, we may avoid the skeleton and make all crossings transverse.
The first contact with $\Sigma'$ occurs at an open face in $\mathbf{G}$, with the incoming half-ball in $\mathbf{G}_\infty$.

Let $W$ be the orthogonal complement of the span of the unit normals to the faces of $\partial\Sigma$, and let $\mathbf{p}_W$ be the orthogonal projection of $\mathbf{p}$ onto $W$.
Let $\mathcal F_\infty$ be the regular faces of $\partial \mathbf{G}_\infty$ in the arrangement, with one copy for each side incident to $\mathbf{G}_\infty$.
For each such face $\mathcal{C}$, let $\nu_{\mathcal{C}}$ point into that side.
If $\mathcal{C}$ lies on $\Sigma$, then $\mathbf{p}_W\cdot\nu_{\mathcal{C}}=0$.
Otherwise $\mathcal{C}\subset\partial\Sigma'\cap \mathbf{G}$, and by~\eqref{eq:pair-rellich} and analyticity in $\mathbf{G}$, $u$ inherits the Robin condition with the constant impedance $\eta'_{\mathcal{C}}$ from that side of $\Sigma'$.
Proposition~\ref{prop:exterior-robin-exclusion} yields $\nu_{\mathcal{C}}\in W$ and $\eta'_{\mathcal{C}}=-\mathrm{i} k\,\mathbf{p}\cdot\nu_{\mathcal{C}}$.
Consequently
\[
        \mathbf{p}_W\cdot\nu_{\mathcal{C}}=\mathbf{p}\cdot\nu_{\mathcal{C}}=-\frac{\Im\eta'_{\mathcal{C}}}{k}<0.
\]

Choose $R$ large enough that all of $\partial \mathbf{G}_\infty$ lies in $B_R$.
Apply the divergence theorem to the constant vector $\mathbf{p}_W$ on the cells of $\mathbf{G}_\infty\cap B_R$ and sum.
The internal faces cancel, giving
\[
        \sum_{\mathcal{C}\in\mathcal F_\infty}|\mathcal{C}|\,\mathbf{p}_W\cdot\nu_{\mathcal{C}}
         =\int_{\partial B_R}\mathbf{p}_W\cdot\frac{\mathbf{x}}{R}\,\mathrm{d}S=0.
\]
Every summand is nonpositive, and the face lying in $\mathbf{G}$ gives a strictly negative term.
This contradiction gives $\Sigma=\Sigma'$.
Applying Lemma~\ref{lem:impedance-on-faces} on the common refinement gives $\eta=\eta'$ almost everywhere on each boundary side.
\end{proof}

\subsection{Shape stability}\label{sec:shape-stability}

Related estimates concern impedance on a known boundary~\cite{sincich2006stable,alessandrini2013stable} and shape recovery for smooth sound-soft obstacles~\cite{sincich2008local}, sound-soft and sound-hard polyhedra~\cite{rondi2008stable,liu2017stable} and convex impedance polygons~\cite[Theorem~1.1]{diao2024stable}.
For solid impedance polyhedra we use the ATD method~\cite{diao2026stably}.

\begin{proof}[Proof of Theorem~\ref{cor:atd-shape-stability}]
Under the a priori assumptions on $\mathcal A$, we invoke the ATD estimate~\cite[Theorem~2.1 and Section~7]{diao2026stably} in the form described in~\cite[Remark~2.5]{diao2026stably}.
It remains to exclude an exterior Robin patch carrying the impedance of a boundary face, which would arise if the leading coefficient vanished at every stage~\cite[Proposition~7.1]{diao2026stably}.
Since every $\Sigma$ in $\mathcal A$ has nonempty interior and each face impedance satisfies $|\eta|\ge\eta_0>0$, Proposition~\ref{prop:exterior-robin-exclusion} excludes such a patch.
The ATD estimate therefore gives the stated bound, with no requirement that the two impedances agree.
\end{proof}

\section{Convex hull recovery for variable impedances}\label{sec:hull}

Theorem~\ref{thm:single-far-field} treats piecewise constant impedances with possibly nonzero real part.
In Theorem~\ref{thm:real-impedance-hull} the impedance may vary measurably along each face, provided it takes values on the positive imaginary axis almost everywhere.
We eliminate it by \eqref{eq:common-intensity} and recover the convex hull.

\subsection{An identity on an unbounded hyperplane component}\label{subsec:variable-impedance}

Local arguments at intersecting Robin planes use vanishing properties of eigenfunctions~\cite{cao2021some,cao2020nodal,cao2021novel,cao2022two}.
Here a separating half-space at an exposed vertex allows us to continue $\partial_\nu|u|^2=0$ to infinity in each visible face plane.
The radiation condition then recovers a first-order identity for $u$.

\begin{lemma}\label{lem:intensity-plane}
Let $n\ge3$, let $\mathbf{G}\subset\mathbb{R}^n$ be a connected open set with compact complement, and let $u=u^i+w$ solve the Helmholtz equation in $\mathbf{G}$, where $u^i(\mathbf{x})=\exp(\mathrm{i} k \mathbf{p}\cdot \mathbf{x})$ and $w$ is outgoing.
Let $\Pi$ be an affine hyperplane with unit normal $\nu_\Pi$ and $C$ the unbounded component of $\Pi\cap \mathbf{G}$.
If $\partial_{\nu_\Pi}|u|^2=0$ on a nonempty relatively open subset of $C$, then
\[
                 (\partial_{\nu_\Pi}-\mathrm{i} k\,\mathbf{p}\cdot\nu_\Pi)u=0\quad\text{on }C .
\]
\end{lemma}

\begin{proof}
The function $\partial_{\nu_\Pi}|u|^2$ is real analytic on $C$, so it vanishes throughout $C$.
For any unit normal $\nu$, put $w_\nu=(\partial_\nu-\mathrm{i}k\,\mathbf{p}\cdot\nu)w$.
The same operator annihilates $u^i$, so $\Re(\overline u\,w_\nu)=\tfrac12\partial_\nu|u|^2$.
Thus wherever $\partial_\nu|u|^2=0$ we have the pointwise estimate
\begin{equation}\label{eq:phase-estimate}
 \big|\Re\big(\mathrm{e}^{-\mathrm{i}k\mathbf{p}\cdot\mathbf{x}}w_\nu\big)\big|
 =\big|\Re(\overline w\,w_\nu)\big|\le |w|\,|w_\nu|.
\end{equation}

Fix $\mathbf{x}_0\in\Pi$ and choose $R$ with $\mathbb R^n\setminus\mathbf{G}\subset B_R(\mathbf{x}_0)$.
Outside this ball the even part
\[
 z=\tfrac12\bigl(w_{\nu_\Pi}+w_{\nu_\Pi}\circ\mathcal S_\Pi\bigr)
\]
is an outgoing Helmholtz solution and agrees with $w_{\nu_\Pi}$ on $\Pi$.
The outgoing Green representation and the Hankel expansions~\cite[Section~10.17]{olver2010nist} give, to arbitrary order with derivatives,
\[
 z(\mathbf{x}_0+r\hat{\mathbf{x}})
 \sim\frac{\mathrm{e}^{\mathrm{i} kr}}{r^a}
       \sum_{j=0}^{\infty}\frac{c_j(\hat{\mathbf{x}})}{r^j},
 \qquad a=\frac{n-1}{2}.
\]
Each $c_j$ is smooth and even across the equator $\mathcal E=\mathbb S^{n-1}\cap\nu_\Pi^\perp$.

Fix $\mathbf{e}\in\mathcal E\setminus\{\mathbf{p}\}$.
Along $\mathbf{x}=\mathbf{x}_0+r\mathbf{e}$, $r>R$, the phase $k(r-\mathbf{p}\cdot\mathbf{x})$ increases linearly to infinity.
If $c_j(\mathbf{e})$ were the first nonzero coefficient, multiplying \eqref{eq:phase-estimate} by $r^{a+j}$ would give
\[
 \Re\bigl(\mathrm{e}^{\mathrm{i} k(r-\mathbf{p}\cdot\mathbf{x})}c_j(\mathbf{e})\bigr)=o(1),
\]
since $w=o(1)$ and $w_{\nu_\Pi}=z$ on the ray.
Taking sequences with phase $0$ and $\pi/2$ modulo $2\pi$ forces both parts of $c_j(\mathbf{e})$ to vanish.
Thus every $c_j$ vanishes on $\mathcal E$, by continuity and $\dim\mathcal E=n-2\ge1$.

Substitution into the Helmholtz equation gives
\[
  2\mathrm{i} k(j+1)c_{j+1}
     =\bigl(\Delta_{\mathbb{S}^{n-1}}+j(j+1)-a(a-1)\bigr)c_j,
     \qquad j\ge0 .
\]
The recurrence and the vanishing of all $c_j$ on $\mathcal E$ imply $\Delta_{\mathbb{S}^{n-1}}^j c_0=0$ there for every $j\ge0$.
In geodesic normal coordinates $\hat{\mathbf{x}}=\cos t\,\mathbf{e}+\sin t\,\nu_\Pi$ about $\mathcal E$,
\[
 \Delta_{\mathbb{S}^{n-1}}
    =\partial_t^2-(n-2)\tan t\,\partial_t
                   +(\cos t)^{-2}\Delta_{\mathcal E} .
\]
By evenness, all odd normal derivatives of $c_0$ vanish at $t=0$.
The identities $\Delta_{\mathbb S^{n-1}}^j c_0=0$ there give the even derivatives inductively, since the leading normal derivative is $\partial_t^{2j}$ and the lower normal derivatives vanish along the entire equator.
The far-field coefficient $c_0$ is real analytic, so it vanishes on the sphere.
Rellich's lemma gives $z=0$ outside $\overline B_R(\mathbf{x}_0)$.
Hence $w_{\nu_\Pi}=0$ there on $\Pi$ and, by real analyticity, throughout $C$.
The same first-order operator annihilates $u^i$.

The proof is complete.
\end{proof}

\subsection{Proof of Theorem~\ref{thm:real-impedance-hull}}\label{sec:hull-proof}

\begin{proof}
By \eqref{eq:pair-rellich}, $u=u'$ in $\mathbf{G}_\infty$.
If the convex hulls differ, their support functions differ on an open set of directions.
Choose a unit vector $\mathbf{q}$ there exposing a single vertex $\mathbf{x}_0$ of $\operatorname{conv}(\Sigma\cup\Sigma')$, avoiding the finitely many ties between vertices.
After interchanging the obstacles, $\mathbf{x}_0\in\Sigma$ and, for some $\delta>0$ and $0<a<1$,
\[
 \mathbf{q}\cdot(\mathbf{x}-\mathbf{x}_0)<-\delta\quad(\mathbf{x}\in\Sigma'),
 \qquad
 \mathbf{q}\cdot(\mathbf{x}-\mathbf{x}_0)\le-a|\mathbf{x}-\mathbf{x}_0|
       \quad(\mathbf{x}\in\Sigma).
\]
The second inequality follows by convex combination from the strict separation of the other vertices.

For sufficiently small $0<r_*<\delta$, the ball $B_{r_*}(\mathbf{x}_0)$ misses $\Sigma'$ and $\Sigma$ is locally conical there.
Thus $\mathbf{G}_\infty$ agrees in this ball with $\mathbf{x}_0+V$ for a possibly disconnected open polyhedral cone $V$.
The directions satisfying $\mathbf{q}\cdot\mathbf{y}>-a|\mathbf{y}|$ form a connected cone disjoint from the local obstacle and containing the ray in direction $\mathbf{q}$ to infinity.
Hence $\mathbb R^n\setminus V\subset\{\mathbf{y}:\mathbf{q}\cdot\mathbf{y}\le-a|\mathbf{y}|\}$.

Let $\mathcal C$ be a regular face of $\mathbf{x}_0+\partial V$ with normal $\nu$ pointing into an incident side of $\mathbf{x}_0+V$.
Near the vertex, $u'$ is analytic across $\mathcal C$ and inherits the Robin condition of $u$ on this side.
By \eqref{eq:common-intensity} and continuity, $\partial_\nu|u'|^2=0$ on the patch.
The hyperplane of $\mathcal C$ meets $\{\mathbf{x}:\mathbf{q}\cdot(\mathbf{x}-\mathbf{x}_0)>-\delta\}$ in a connected unbounded subset of $\mathbf{G}'$ containing both the patch and the entire face reflected about $\mathbf{x}_0$.
Lemma~\ref{lem:intensity-plane} gives $\partial_\nu u'=\mathrm{i} k(\mathbf{p}\cdot\nu)u'$ on both.
On the original patch this yields $(\eta+\mathrm{i} k\,\mathbf{p}\cdot\nu)u'=0$ almost everywhere.
If the trace vanished identically, so would its Cauchy data, contradicting the incident plane wave at infinity.
Hence $\Im\eta>0$ almost everywhere implies $\alpha_{\mathcal C}:=-k\mathbf{p}\cdot\nu>0$.

The opposite normal cannot have the same strict sign, so every regular face of $\partial V$ has exactly one incident side in $V$.
At least one such face exists, as a path in the ball from the forward ray to $\Sigma$ can be chosen to avoid the skeleton.
It follows that $T=\operatorname{int}(\mathbb R^n\setminus V)$ is nonempty.
By separation, the reflected cone $C=\mathbf{x}_0-T$ has closure in $\mathbf{G}'$.
Its side $S_{\mathcal C}$ corresponding to $\mathcal C$ has outward normal $\nu_C=-\nu$.

Let $w=u'-u^i$.
The first-order identity on each reflected side gives $\partial_{\nu_C}w=\mathrm{i}\alpha_{\mathcal{C}} w$.
Sum the imaginary part of Green's identity over the cells of $C\cap B_r(\mathbf{x}_0)$.
The internal faces cancel, giving
\[
    0=\sum_{\mathcal{C}}\alpha_{\mathcal{C}}\int_{S_{\mathcal{C}}\cap B_r(\mathbf{x}_0)}|w|^2\,\mathrm{d}S
        +\Im\int_{C\cap\partial B_r(\mathbf{x}_0)}
                       \overline w\,\partial_r w\,\mathrm{d}S .
\]
Since $C$ is open and nonempty, $E=\{\hat{\mathbf{x}}\in\mathbb{S}^{n-1}:\mathbf{x}_0+\hat{\mathbf{x}}\in C\}$ is a nonempty open set.
Write $\mathbf{x}=\mathbf{x}_0+r\omega$ with $\omega\in E$.
Interior gradient estimates on balls of fixed radius and \eqref{eq:main-far} give $\nabla w=O(r^{-(n-1)/2})$.
Since $\omega-\hat{\mathbf{x}}=O(r^{-1})$, the radiation condition in \eqref{eq:scattering-model} gives $\partial_r w=\mathrm{i}kw+o(r^{-(n-1)/2})$ uniformly in $\omega$.
Translation multiplies the far-field coefficient by $\mathrm{e}^{\mathrm{i}k\omega\cdot\mathbf{x}_0}$, so the spherical flux tends to $k\int_E|u'_\infty|^2\,\mathrm{d}S$.
The side terms are nonnegative, so $u'_\infty=0$ on $E$.
Analyticity of the far field and Rellich's lemma yield $w=0$ in $\mathbf{G}'$.
This contradicts Lemma~\ref{lem:nonzero-scattered-field}, whose sign and sum conditions follow from $\Im\eta'>0$ almost everywhere on each side.

This proves equality of the convex hulls and hence equality of the obstacles within the convex class.
Under the additional continuity assumption in part~(ii), Lemma~\ref{lem:impedance-on-faces} gives equality of the impedances almost everywhere on each boundary side.
\end{proof}

For nonconvex obstacles with the same convex hull, a face may lie in a bounded component of its hyperplane in the other exterior.
Lemma~\ref{lem:intensity-plane} leaves this case open for general bounded impedances on the positive imaginary axis.

\section{Nonuniqueness for sound-soft and sound-hard obstacles}\label{sec:cavities}

\begin{figure}[ht]
\centering
\begin{tikzpicture}[x=1.05cm,y=1cm,>=stealth,font=\small]
 \filldraw[fill=black!12,draw=black,rounded corners=7pt]
   (0,0) rectangle (11,3.7);
 \fill[white] (1.3,.85) rectangle (9.3,2.85);
 \fill[white] (9.29,1.64) rectangle (11.06,2.06);
 \draw[thick] (1.3,.85)--(9.3,.85)--(9.3,1.64)--(11,1.64);
 \draw[thick] (1.3,2.85)--(9.3,2.85)--(9.3,2.06)--(11,2.06);
 \draw[densely dashed] (1.3,.85)--(1.3,2.85);
 \draw[very thick,blue!65!black] (2.15,.85)
    .. controls (2.15,1.45) and (2.45,2.1) .. (2.45,2.85);
 \draw[very thick,blue!65!black] (4.52,.85)
    .. controls (4.52,1.45) and (4.27,2.1) .. (4.27,2.85);
 \node at (3.36,1.85) {$\Omega$};
 \node at (6.9,1.85) {cavity};
 \node at (1.3,.48) {$-\delta$};
 \node at (2.18,.48) {$\Gamma_0$};
 \node at (4.52,.48) {$\Gamma_1$};
 \node at (9.3,.48) {$C$};
 \node at (10.13,2.42) {$T_\varepsilon$};
 \node at (6.3,3.28) {body $P$};
 \draw[->] (10.34,1.85)--(11.7,1.85);
\end{tikzpicture}
\caption{The two possible end walls of the cavity, shown in the plane or in a meridian section.
The part to the left of the chosen wall is filled in.
The dashed auxiliary section lies inside both obstacles.}
\label{fig:cav-geometry}
\end{figure}
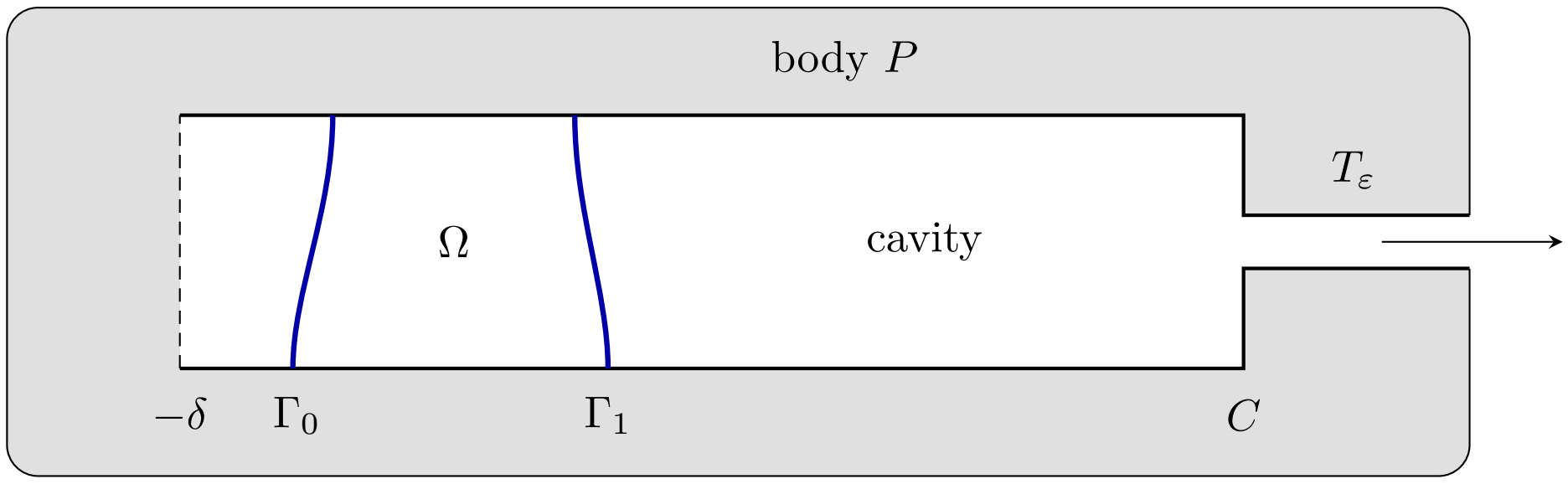

We prove Theorem~\ref{thm:cavity} by constructing a total field in a cavity connected to the exterior by a narrow channel.
Two cross-sections of the cavity will serve as alternative end walls (Figure~\ref{fig:cav-geometry}).
We first prescribe auxiliary data behind both sections.
After coupling the cavity to the exterior, we adjust these data and a remote part of the wall so that either section can close the cavity.
The auxiliary data then lie inside both obstacles.

\subsection{The two reference fields}\label{sec:cav-geometry}

Work at $k_0=\sqrt5$ and take the $y$-axis along $\mathbf{p}$.
In the plane we use Cartesian coordinates $(x,y)$.
For $n\ge3$ write $\mathbf{x}=(\mathbf{x}',y)$ and set $x=|\mathbf{x}'|-R$, where $R$ is large.
For a planar field or a rotationally invariant field in higher dimensions the Helmholtz equation becomes
\begin{equation}\label{eq:cav-weighted}
 U_{xx}+U_{yy}+\frac{d\alpha}{1+\alpha x}U_x+5U=0,\qquad
 w_\alpha(x)=(1+\alpha x)^d,\qquad d=n-2,
\end{equation}
where $\alpha=1/R$ for $n\ge3$ and $\alpha=0$ for $n=2$.
Multiplication by $w_\alpha$ gives $\operatorname{div}(w_\alpha\nabla U)+5w_\alpha U=0$.
In the plane set $\mathcal V_0(S)=S$.
For $n\ge3$ define the solid of revolution of a meridian set $S$ away from the axis by
\begin{equation}\label{eq:cav-lift}
 \mathcal V_\alpha(S)=
 \{((R+x)\omega,y):(x,y)\in S,\ \omega\in\mathbb S^d\}.
\end{equation}
The meridian normal $(\nu_x,\nu_y)$ lifts to $(\nu_x\omega,\nu_y)$, so both the value and the normal derivative are preserved.
On bounded rectangles we first allow small signed $\alpha$, with the same reference problem at $\alpha=0$ in every dimension.

Set $b_0=0$, $b_1=\pi$, $\sigma_j=(-1)^j$, $M=6$, $C=M\pi$ and $\ell=\pi/(2k_0)$.
At $\alpha=0$ take
\begin{equation}\label{eq:cav-reference}
 U_*=
 \begin{cases}
 \sin(2x)\sin y+\mathrm{i}\sin x\sin(2y) &\text{(Dirichlet)},\\
 \cos(2x)\cos y+\mathrm{i}\cos x\cos(2y) &\text{(Neumann)}.
 \end{cases}
\end{equation}
Both fields satisfy their respective homogeneous conditions on $y=0,\pi$ and $x=0,\pi,C$.
In either case the two real components span the eigenspace at $5$ on $(0,\pi)^2$.
We will deform the two sections near $x=b_0,b_1$ into end walls of a cavity for a scattering solution.

Let $\rho=\operatorname{arsinh}(1/\sqrt{14})$.
Choose $0<\delta<\rho/2$ such that
\begin{equation}\label{eq:cav-nonres}
 \sin\big(\sqrt{5-m^2}\,(C+\delta)\big)\ne0\qquad (m=0,1,2).
\end{equation}
These are the only possible oscillatory transverse modes, with $m=0$ present only for Neumann data.
Thus $5$ is outside both spectra of the auxiliary rectangle $(-\delta,C)\times(0,\pi)$.
Take open intervals $I,I_{\mathrm{o}}\Subset(0,\pi)$ with disjoint closures, chosen as in Appendix~\ref{app:selection}.
For a small real $g\in C_c^\infty(I)$ set
\[
 Q_g=\{(x,y):0<y<\pi,\ -\delta<x<C+g(y)\}.
\]
We vary the wall at $x=C+g(y)$ and reserve $I_{\mathrm{o}}$ for the opening.
Write $\mathbb T=\mathbb R/(2\pi\mathbb Z)$, and denote the real odd and even subspaces of $H^s(\mathbb T)$ by $H^s_{\mathrm{odd}}$ and $H^s_{\mathrm{even}}$.
Fix an integer $s\ge6$.
On the auxiliary section prescribe $f=(f_A,f_V)\in\mathcal X$ by
\begin{equation}\label{eq:cav-virtual}
 \begin{cases}
 U(-\delta,y)=f_A(y)+\mathrm{i}f_V(y),&
 \mathcal X=(H^s_{\mathrm{odd}})^2
       \quad\text{(Dirichlet)},\\
 U_x(-\delta,y)=f_A(y)+\mathrm{i}f_V(y),&
 \mathcal X=(H^s_{\mathrm{even}})^2
       \quad\text{(Neumann)}.
 \end{cases}
\end{equation}
Impose the chosen homogeneous condition on the other walls.
Let $f_*$ be the corresponding data of $U_*$.
For $g$ in any fixed finite-dimensional space of variations, the closed solution $U_{\alpha,0}(f,g)$ depends real analytically on $(\alpha,f,g)$ near $(0,f_*,0)$ after pullback to $H^1(Q_0;\mathbb C)$.
Indeed, use $(x,y)\mapsto(x+\chi(x)g(y),y)$, where $\chi=1$ near $C$ and $\chi=0$ for $x<C-1$.
The weighted form with integrand $w_\alpha(\nabla U\cdot\nabla\overline{\psi}-5U\overline{\psi})$ depends analytically on the parameters.
Use a fixed lifting of the Dirichlet data or the Neumann load $-w_\alpha(-\delta)\int_0^\pi(f_A+\mathrm{i}f_V)\overline{\psi(-\delta,y)}\,\mathrm{d}y$.
Invertibility at the reference point follows from \eqref{eq:cav-nonres}.

\subsection{Selection of the end walls}

Write $U=A+\mathrm{i}V$ and $\mathbf{j}(U)=A\nabla V-V\nabla A$.
Then $\operatorname{div}(w_\alpha\mathbf{j}(U))=0$.
For a graph $x=r_j(y)$ near $b_j$ define the rightward flux
\begin{equation}\label{eq:cav-wallflux}
 \Phi_j=\int_0^\pi w_\alpha(r_j(y))
   \Im\big(\overline U(U_x-r_j'U_y)\big)(r_j(y),y)\,\mathrm{d}y.
\end{equation}
The horizontal walls give $\Phi_0=\Phi_1$.
In the closed cavity both fluxes vanish by Green's identity to the right of either graph.

In the Dirichlet case we choose each wall on $A=0$ and reduce the remaining trace to $V=c_j\sin y$.
In the Neumann case both gradients must be tangent to the wall.
We use the vanishing of their determinant to select the wall and reduce the residual $A_x-r_j'A_y$ to a constant $c_j$.
In each case the single flux condition forces both constants to vanish.

\begin{proposition}\label{prop:cav-selection}
Consider solutions of \eqref{eq:cav-weighted} on $(-\delta,3\pi)\times(0,\pi)$ with the prescribed horizontal wall condition and data \eqref{eq:cav-virtual}.
For small $\alpha$ and $(f,U)$ near $(f_*,U_*)$ in $\mathcal X\times H^1$, there are two graphs $\Gamma_j=\{(r_j(y),y):0\le y\le\pi\}$ and a map $\mathcal B_\alpha(U)$ with values in
\[
 \mathcal Y=
 \begin{cases}
 (H^{s}_{\mathrm{odd}})^2 &\text{(Dirichlet)},\\
 (H^{s-1}_{\mathrm{odd}})^2\times\mathbb R^2 &\text{(Neumann)}.
 \end{cases}
\]
They depend real analytically on the local data, with the graphs taken in $C^2([0,\pi])$.
The graphs are real analytic, meet the horizontal walls orthogonally and equal $x=b_j$ at the reference point.
If $\mathcal B_\alpha(U)=0$ and $\Phi_0=0$, the chosen homogeneous condition holds on both graphs.

There are a finite-dimensional real space $G\subset C_c^\infty(I)$ and a closed subspace $Z\subset\mathcal X\times G$ such that, for $z\in Z$ and $(f,g)=(f_*,0)+z$,
\[
 \begin{gathered}
 F^{\mathrm{cl}}(\alpha,z):=\mathcal B_\alpha(U_{\alpha,0}(f,g)),\qquad F^{\mathrm{cl}}(0,0)=0,\\
 D_z F^{\mathrm{cl}}(0,0):Z\longrightarrow\mathcal Y
 \quad\text{is an isomorphism}.
 \end{gathered}
\]
\end{proposition}

We prove Proposition~\ref{prop:cav-selection} in Appendix~\ref{app:selection}.
The implicit function theorem gives a real analytic branch
\begin{equation}\label{eq:cav-branch}
 z(0)=0,\qquad F^{\mathrm{cl}}(\alpha,z(\alpha))=0,\qquad
 D_zF^{\mathrm{cl}}(\alpha,z(\alpha))\ \text{invertible}.
\end{equation}
Write $U_\alpha,r_j^\alpha$ for its field and graphs and set
\[
 S_\alpha=\{(x,y):0<y<\pi,\ r_0^\alpha(y)<x<r_1^\alpha(y)\}.
\]
The real and imaginary parts of $U_\alpha$ satisfy the chosen condition on $\partial S_\alpha$.
Their Gram determinant after pullback to the square remains positive by \eqref{eq:cav-reference}.

\subsection{Multiplicity in the intervening region}

\begin{proposition}\label{prop:cav-spectrum}
For the chosen boundary condition, $5$ is an eigenvalue of multiplicity exactly two on $\mathcal V_\alpha(S_\alpha)$ for $\alpha=0$ in dimension two and for all sufficiently small $\alpha>0$ outside a countable set in each dimension $n\ge3$.
\end{proposition}

\begin{proof}
Pull the meridian forms back to $S_0=(0,\pi)^2$ by
\begin{equation}\label{eq:cav-squaremap}
 \Psi_\alpha(t,y)=
 \left(r_0^\alpha(y)+\frac{t}{\pi}
       (r_1^\alpha(y)-r_0^\alpha(y)),\,y\right).
\end{equation}
The form domain on the square is $H^1_0(S_0)$ in the Dirichlet case and $H^1(S_0)$ in the Neumann case.
These maps depend real analytically on $\alpha$ in $C^1$ and converge to the identity.
Thus the energy and mass forms
\[
 \int_{S_\alpha}w_\alpha|\nabla v|^2,\qquad
 \int_{S_\alpha}w_\alpha |v|^2
\]
have uniformly convergent coefficients after pullback.
The min--max principle gives convergence of each eigenvalue.
At zero the square has eigenvalues $i^2+j^2$, with $i,j\ge1$ for Dirichlet data and $i,j\ge0$ for Neumann data, and precisely the pairs $(1,2),(2,1)$ give $5$.
In a fixed open interval about $5$ with endpoints in the resolvent and no other reference eigenvalues, exactly two eigenvalues counted with multiplicity persist for small $\alpha$.
The real and imaginary parts of $U_\alpha$ keep both eigenvalues equal to $5$.
This proves the assertion in the plane and in the invariant sector in higher dimensions.

For $n\ge3$ the lifted region in \eqref{eq:cav-lift} stays away from the axis.
Expansion in spherical harmonics on $\mathbb S^d$ splits the energy form orthogonally.
In degree $l$ the mass form is unchanged after removal of a common normalization and the energy has the additional term
\begin{equation}\label{eq:cav-angular}
 \int_{S_\alpha}w_\alpha V_{l,\alpha}|v|^2,\qquad
 V_{l,\alpha}(x)=\frac{l(l+d-1)\alpha^2}{(1+\alpha x)^2}.
\end{equation}
This follows from the metric $\mathrm{d}x^2+\mathrm{d}y^2+(R+x)^2\mathrm{d}\omega^2$ and the eigenvalues of $-\Delta_{\mathbb S^d}$.
In particular the degree-zero angular space has dimension one.

Fix $l\ge1$.
Each ordered meridian eigenvalue in degree $l$ exceeds its degree-zero counterpart by a quantity between $\inf_{S_\alpha} V_{l,\alpha}$ and $\sup_{S_\alpha} V_{l,\alpha}$, by min--max.
For each sufficiently small positive $\alpha$ the lower bound is strictly positive.
The upper bound tends to zero for this fixed $l$.
Consequently the two eigenvalues at $5$ move above $5$, while the finitely many lower eigenvalues remain below it for sufficiently small $\alpha$ depending on $l$.

To make a simultaneous choice, use \eqref{eq:cav-squaremap} to regard the degree-$l$ form minus five times the mass as an operator $T_l(\alpha)$ from the corresponding form domain to its dual.
Its coefficients are real analytic in $\alpha$ on a common interval $(0,\alpha_0)$.
Each operator is Fredholm of index zero by uniform ellipticity and compactness of the mass term.
Locally, splitting off its kernel and a complement of its range reduces invertibility to the nonvanishing of a finite-dimensional analytic determinant.
Indeed the block between the two complementary infinite-dimensional spaces remains invertible nearby and can be eliminated.
If singular parameters accumulated at an interior point, the local determinant would vanish identically.
The set of points with a singular neighborhood would then be nonempty, open and relatively closed by the same argument.
This contradicts invertibility near zero for the fixed $l$.
The exceptional set for each $l$ is therefore discrete.
Avoiding their countable union proves the proposition.
\end{proof}

\subsection{Opening the cavity}

For the length $\ell$ in Section~\ref{sec:cav-geometry}, put $\varpi(t)=w_\alpha(C+t)$ and let $s_\alpha$ solve
\[
  (\varpi s_\alpha')'+5\varpi s_\alpha=0,\qquad
  s_\alpha(0)=0,\qquad \varpi(0)s_\alpha'(0)=1.
\]
Since $s_0(\ell)=1/k_0$, we have $s_\alpha(\ell)>0$ for sufficiently small $|\alpha|$.
By \eqref{eq:cav-branch} and local boundary regularity, uniformly on $\overline{I_{\mathrm{o}}}$,
\[
 \begin{aligned}
 \partial_x U_\alpha(C,y)&\longrightarrow 2\sin y+\mathrm{i}\sin(2y)
 &&\text{(Dirichlet)},\\
 U_\alpha(C,y)&\longrightarrow\cos y+\mathrm{i}\cos(2y)
 &&\text{(Neumann)}.
 \end{aligned}
\]
Both limits are nonzero there.
We now fix $\alpha=0$ for $n=2$, or a sufficiently small admissible $\alpha>0$ from Proposition~\ref{prop:cav-spectrum} for $n\ge3$.
All channel estimates may depend on this choice.

In dimension two choose a smooth bounded convex Jordan domain $P$ with a curved arc and a flat face on $x=C+\ell$ containing $\{C+\ell\}\times[0,\pi]$ in its relative interior.
The rectangle $[-\delta,C+\ell]\times[0,\pi]$ lies inside $P$ except for its right face, as in a rectangle with smoothly rounded corners and sufficient margins.
For $n\ge3$ take the solid cylinder
\begin{equation}\label{eq:cav-mother}
 P=\{(\mathbf{x}',y): |\mathbf{x}'|<R+C+\ell,\ -1<y<\pi+1\}.
\end{equation}
In particular its interior contains the whole open axis segment between its caps.
In both cases the exterior mouth will be located at $x=C+\ell$, opposite the cavity mouth at $x=C$.

Let $W$ be the total field of $\overline P$ for the selected boundary condition and the incident wave $\exp(\mathrm{i}k_0 y)$.
Exterior well-posedness~\cite{colton2019inverse,menegatti2013stability} gives rotational invariance for $n\ge3$.
Write $W$ also for the meridian field near the opening.
Let $U_{\mathrm{in}}=U_{\alpha,0}(f,g)$ with $(f,g)=(f_*,0)+z$.
For a mouth centered at $y_*\in I_{\mathrm{o}}$ put $P_-=(C,y_*)$, $P_+=(C+\ell,y_*)$ and define
\begin{equation}\label{eq:cav-mouthdata}
 (a(z),b)=
 \begin{cases}
 \big(\sqrt{w_\alpha(C)}\,\partial_x U_{\mathrm{in}}(P_-),
  -\sqrt{w_\alpha(C+\ell)}\,\partial_x W(P_+)\big)
       &\text{(Dirichlet)},\\
 \big(U_{\mathrm{in}}(P_-),W(P_+)\big)&\text{(Neumann)}.
 \end{cases}
\end{equation}
We can choose $y_*$ so that $b\ne0$.
Otherwise the Cauchy data of $W$ would vanish on an open boundary patch, contradicting unique continuation and the incident wave.
The choice of $\alpha$ ensures $a(z(\alpha))\ne0$.

Let $I_\varepsilon=(y_*-\varepsilon,y_*+\varepsilon)\Subset I_{\mathrm{o}}$ and $T_\varepsilon=(C,C+\ell)\times I_\varepsilon$.
For $\varepsilon>0$ join $\mathcal V_\alpha(Q_g)$ to the exterior $\mathbb R^n\setminus\overline P$ through $\mathcal V_\alpha(T_\varepsilon)$, including the two open interfaces in the resulting open domain.
For $n\ge3$ the mouth runs around the whole cylinder.
At $\varepsilon=0$ use the disjoint cavity and exterior.
Keep \eqref{eq:cav-virtual} on the auxiliary section and the chosen homogeneous condition on the remaining walls.
Use the incident field $\exp(\mathrm{i}\tau)\exp(\mathrm{i}k_0y)$ to vary the phase relative to the auxiliary data.
Write $U_{\alpha,\varepsilon}$ for the solution, including the exterior.
Its rightward flux at the inner mouth is
\begin{equation}\label{eq:cav-J}
 J_{\alpha,\varepsilon}
 = w_\alpha(C)\Im\int_{I_\varepsilon}
 \overline{U_{\alpha,\varepsilon}(C,y)}
 \,\partial_xU_{\alpha,\varepsilon}(C+,y)\,\mathrm{d}y,
\end{equation}
where the integral denotes the trace pairing.

\begin{lemma}\label{lem:cav-coupling}
For all sufficiently small $\varepsilon>0$ the auxiliary problem is uniquely solvable in the invariant class, using the full space when $n=2$.
Near $(z(\alpha),\tau_*)$ for each fixed $\tau_*$, its restriction to the fixed rectangle $(-\delta,3\pi)\times(0,\pi)$ converges to $U_{\mathrm{in}}$ in $C^1_{z,\tau}(H^1)$.
There are positive numbers $\gamma_\varepsilon$ and $\beta$, independent of $z,\tau$, such that
\begin{equation}\label{eq:cav-power}
 \frac{J_{\alpha,\varepsilon}}{\gamma_\varepsilon}
 \longrightarrow\beta\Im\big(\overline{a(z)}\,\mathrm{e}^{\mathrm{i}\tau}b\big)
 \quad\text{in }C^1_{z,\tau}.
\end{equation}
One can take $\gamma_\varepsilon=2\varepsilon$ in the Neumann case and $\gamma_\varepsilon\sim\pi\varepsilon^2\exp(-\pi\ell/(2\varepsilon))$ in the Dirichlet case.
\end{lemma}

Appendix~\ref{app:channel} proves the lemma.
The Neumann channel transmits a constant transverse mode.
In the Dirichlet channel every mode decays exponentially.
The exact flux identity there isolates the first mode before any approximation of the end traces.

\subsection{The two physical obstacles}

\begin{proof}[Proof of Theorem~\ref{thm:cavity}]
For $\varepsilon>0$ define
\[
 \mathcal M_\varepsilon(z,\tau)
 =\left(\mathcal B_\alpha(U_{\alpha,\varepsilon}),
      J_{\alpha,\varepsilon}/\gamma_\varepsilon\right)
 \in\mathcal Y\times\mathbb R.
\]
By Proposition~\ref{prop:cav-selection} and Lemma~\ref{lem:cav-coupling}, these maps converge in $C^1_{z,\tau}$ to
\[
 \mathcal M_0(z,\tau)=
 \left(F^{\mathrm{cl}}(\alpha,z),\ \beta\Im(\overline{a(z)}\,\mathrm{e}^{\mathrm{i}\tau}b)\right).
\]
Choose $\tau_\alpha$ so that $\overline{a(z(\alpha))}\,\mathrm{e}^{\mathrm{i}\tau_\alpha}b$ is positive real.
Then $\mathcal M_0(z(\alpha),\tau_\alpha)=0$ and the derivative there is
\begin{equation}\label{eq:cav-block}
 \begin{pmatrix}
 D_z F^{\mathrm{cl}}(\alpha,z(\alpha)) &0\\
 *&\beta |a(z(\alpha))b|
 \end{pmatrix}.
\end{equation}
Both diagonal blocks are invertible by \eqref{eq:cav-branch} and our choice of the mouth.
Let $L_*$ denote the inverse of \eqref{eq:cav-block}.
By the convergence above the maps $v\mapsto v-L_*\mathcal M_\varepsilon(v)$ have Lipschitz constant at most $1/2$ on a sufficiently small fixed closed ball about $(z(\alpha),\tau_\alpha)$, for all sufficiently small positive $\varepsilon$.
The displacement of the center tends to zero, so they map that ball into itself.
We obtain
\[
 (z_\varepsilon,\tau_\varepsilon)\longrightarrow(z(\alpha),\tau_\alpha),
 \qquad
 \mathcal M_\varepsilon(z_\varepsilon,\tau_\varepsilon)=0.
\]
All subsequent choices have $\varepsilon>0$.
Denote the remote displacement and graphs at this solution by $g_\varepsilon,r_{j,\varepsilon}$.
By the real graph construction,
\begin{equation}\label{eq:cav-graphconv}
 r_{j,\varepsilon}\longrightarrow r_j^\alpha\quad\text{in }C^2([0,\pi]),
 \qquad -\delta<r_{0,\varepsilon}<r_{1,\varepsilon}<C+g_\varepsilon.
\end{equation}
By Green's identity between either graph and the inner mouth, $\Phi_0=\Phi_1=J_{\alpha,\varepsilon}=0$.
Proposition~\ref{prop:cav-selection} therefore gives the full homogeneous boundary condition on both graphs at the same positive width.

For $j=0,1$, define the physical meridian cavities
\[
 Q_{j,\varepsilon}^{\mathrm{phys}}=
   \{(x,y):0<y<\pi,\ r_{j,\varepsilon}(y)<x<C+g_\varepsilon(y)\}
\]
and the normalized compact obstacles
\begin{equation}\label{eq:cav-bodies}
 \widehat\Sigma_{j,\varepsilon}
 =\overline{P\setminus\left(\overline{\mathcal V_\alpha(Q_{j,\varepsilon}^{\mathrm{phys}})}
                  \cup\overline{\mathcal V_\alpha(T_\varepsilon)}\right)}.
\end{equation}
In either meridian picture the open mouth in the boundary of the body is replaced by a simple arc.
It follows one side of the channel, continues around the cavity and the chosen end wall, and returns along the other side of the channel.
The positive margins, \eqref{eq:cav-graphconv} and $\overline I_\varepsilon\cap\overline I=\varnothing$ exclude any self-intersection.
Each meridian boundary is a piecewise smooth Jordan curve with right angles or reentrant right angles at the junctions, since each $r_{j,\varepsilon}'$ vanishes at $0,\pi$.
In the plane the Jordan--Schoenflies theorem~\cite{cairns1951jordan} gives a homeomorphism of the closed Lipschitz domain onto the closed disk carrying interior to interior.

For $n\ge3$ use the closed half-plane with coordinates $(|\mathbf{x}'|,y)$.
The closed meridian of either solid is a Jordan disk meeting the axis along the whole segment $\{0\}\times[-1,\pi+1]$ of its boundary.
It is homeomorphic to a closed half-disk by a homeomorphism taking this segment to the diameter.
Indeed after choosing a disk homeomorphism one can prescribe the boundary correspondence by extending a circle homeomorphism radially.
Retain the angular variable $\omega$ in this homeomorphism.
Over each point of the axis the entire copy of $\mathbb S^d$ is identified to a single point on both sides.
The resulting quotient map is a homeomorphism of closed solids by compactness, carrying the outer boundaries to each other.
The rotated half-disk is a closed $n$-ball.
Near the axis the physical body agrees with the original solid cylinder, and away from the axis smooth local coordinates on $\mathbb S^d$ preserve the Lipschitz property.
In every dimension the exterior is connected through the open channel and $\widehat\Sigma_{0,\varepsilon}\subsetneq\widehat\Sigma_{1,\varepsilon}$.

Both convex hulls equal $\overline P$.
Indeed, the missing part of the flat side is recovered by the segments joining the ends of the opening, along each generator of the cylinder in higher dimensions.

The auxiliary section lies strictly inside both obstacles, so the prescribed data on it no longer occur in either exterior problem.
Restrict $\exp(-\mathrm{i}\tau_\varepsilon)U_{\alpha,\varepsilon}$ to either exterior, using the lifted field in higher dimensions.
It has the original incident wave and a radiating scattered part.
On the unchanged boundary it inherits the prescribed condition.
On the new end wall the field is smooth up to both junctions by reflection across the horizontal sides.
The zero trace in the Dirichlet case and integration by parts in the Neumann case give the required weak boundary condition throughout.
Exterior uniqueness now gives equality of the two total fields in the smaller exterior.
A vanishing far-field pattern would force the total field to equal the plane wave by Rellich's lemma.
The plane wave never vanishes, and its normal derivative is nonzero on any unchanged patch where $\mathbf{p}\cdot\nu\ne0$.
The curved arc in the plane and the caps in higher dimensions supply such patches.

At $k_0$ the open difference region is $\Omega_\varepsilon=\mathcal V_\alpha(S_{\alpha,\varepsilon})$, where
\[
 S_{\alpha,\varepsilon}=\{(x,y):0<y<\pi,\ r_{0,\varepsilon}(y)<x<r_{1,\varepsilon}(y)\}.
\]
This set is connected since $S_{\alpha,\varepsilon}$ is diffeomorphic to the open square and the lifted set stays away from the rotation axis.
For fixed $\alpha$, use \eqref{eq:cav-squaremap} with the new graphs and compose with $\Psi_\alpha^{-1}$.
By \eqref{eq:cav-graphconv} the resulting maps from $S_\alpha$ converge to the identity in $C^1$.
For $n\ge3$ lift them keeping $\omega$ fixed.
Their full differentials also converge uniformly to the identity, since the tangential scaling is the ratio of two radii bounded away from zero.
By the min--max principle and Proposition~\ref{prop:cav-spectrum}, an interval isolating $5$ still contains exactly two eigenvalues counted with multiplicity.
The real and imaginary parts of the auxiliary field satisfy the chosen homogeneous boundary condition on the entire boundary of $\Omega_\varepsilon$.
Their independence persists by convergence on the fixed rectangle, so both eigenvalues equal $5$.

For the obstacles in \eqref{eq:cav-bodies} set $\Sigma=(k_0/k)\widehat\Sigma_{0,\varepsilon}$ and $\Sigma'=(k_0/k)\widehat\Sigma_{1,\varepsilon}$, and compose the fields with the inverse dilation.
This gives \eqref{eq:cavity-data} for the prescribed plane wave, and the eigenvalue becomes $k^2$.
It remains to verify the volume assertions in Remark~\ref{rem:cavity}.
In the plane $|S_{0,\varepsilon}|\to\pi^2$, giving the area limit.
For $n\ge3$ take a sequence of admissible $\alpha=1/R\downarrow0$ and, for each fixed $R$, choose a positive $\varepsilon=\varepsilon(R)$ small enough for all preceding conclusions and for $\max_j\|r_{j,\varepsilon}-r_j^\alpha\|_{C^1}<1/R$.
The rescaled volumes satisfy
\[
 \begin{aligned}
 |\Sigma'|-|\Sigma|
 &=\left(\frac{k_0}{k}\right)^n |\mathbb S^d| R^d
    \int_{S_{\alpha,\varepsilon(R)}} (1+x/R)^d\,\mathrm{d}x\,\mathrm{d}y\\
 &=\left(\frac{k_0}{k}\right)^n |\mathbb S^d| R^d
                    \big(\pi^2+o(1)\big).
 \end{aligned}
\]
As $d=n-2>0$, these differences are unbounded.
\end{proof}

\section{Pairs of smooth strictly convex impedance obstacles}\label{sec:proofs}

We return to the Robin condition with a purely imaginary spatial impedance.
For a fixed continuous impedance on the positive imaginary axis, Theorem~\ref{thm:real-impedance-hull}(ii) gives uniqueness among convex polyhedra in three dimensions.
On a curved boundary the normal varies, and the identity $\partial_\nu|u|^2=0$ becomes a differential equation for the surface.

For the prescribed wavenumber and incident field, we first choose a reference ball and its boundary impedance.
We then find two strictly convex boundaries tangent to $\nabla|u|^2$ for the resulting total field $u$.
To prove Theorem~\ref{thm:pair}, we extend the impedance traces required on these boundaries to a single smooth spatial impedance.

\subsection{Nested pairs}\label{sec:geometry}

In dimensions two and three, we call a pair \emph{nested} if $\Sigma\subsetneq\Sigma'$ after relabelling.
The boundaries may touch.
Consider a nested pair with inner ball $\Sigma$ and the same spatial impedance $\eta$ on both boundaries.
By \eqref{eq:pair-rellich} and uniqueness of the direct problem for $\Sigma'$, the two far-field patterns agree if and only if the total field $u$ of the ball satisfies
\begin{equation}\label{eq:geo-outer-robin}
 \partial_{\nu'}u+\eta u=0\quad\text{on }\partial\Sigma'.
\end{equation}

Here $\nu'$ points out of $\Sigma'$.
Take $\Sigma=\Sigma_{\mathrm{ref}}=\mathbf{x}_*+a\overline B_1(0)$ and introduce the scaled variables
\begin{equation}\label{eq:geo-scaling}
 \mathbf{X}=\frac{\mathbf{x}-\mathbf{x}_*}{a}=r\omega,\qquad
 \delta=ka,\qquad
 v_\delta(\mathbf{X})=\frac{u^i(\mathbf{x}_*+a\mathbf{X})}{u^i(\mathbf{x}_*)}.
\end{equation}
For a plane wave take $\mathbf{x}_*=0$ and polar axis $e=\mathbf{p}$.
For a point source take
\[
 e=\frac{\mathbf{x}_*-\mathbf{z}}{|\mathbf{x}_*-\mathbf{z}|},\qquad
 \frac{\mathbf{z}-\mathbf{x}_*}{a}=-Le,\qquad L=\frac{|\mathbf{x}_*-\mathbf{z}|}{a}>1 .
\]
Here $r=|\mathbf{X}|$, $\omega=\mathbf{X}/r$ and $t=\omega\cdot e$ is the cosine of the polar angle.
A scaled impedance $\mathrm{i}\ell(\mathbf{X})$ corresponds to $\eta(\mathbf{x})=\mathrm{i}\ell(\mathbf{X})/a$.
We prescribe $\ell(1,t)=\delta b(t)$ on the unit sphere with a smooth positive dimensionless profile $b$.
Thus the physical impedance on the reference sphere is $\mathrm{i}kb(t)$.
Both $v_\delta$ and this trace depend on $\omega$ only through $t$, so uniqueness gives a reference total field $U=U(r,t)$ with
\begin{equation}\label{eq:geo-sphere}
 \frac{\partial U}{\partial r}(1,t)+\mathrm{i}\delta b(t)U(1,t)=0 .
\end{equation}
Thus $U(\mathbf{X})=u(\mathbf{x}_*+a\mathbf{X})/u^i(\mathbf{x}_*)$.
Write $F=|U|^2$ for the squared modulus of the reference field.
Our task is to construct the outer boundary and extend $\ell$ so that \eqref{eq:geo-outer-robin} holds.

\subsubsection{Construction of the outer boundary}

Suppose $U$ is smooth and nonvanishing on the closed shell $[1,1+\varepsilon_0]\times[-1,1]$ in $(r,t)$, with one-sided derivatives at the endpoints.
This rectangle is contractible, so $U=|U|\mathrm{e}^{\mathrm{i}\phi}$ for a smooth real phase $\phi$.
By \eqref{eq:prelim-phase-robin}, we seek a surface on which $\partial_\nu F=0$ and then prescribe $\ell=-\partial_\nu\phi$ there.
For a positive $C^2$ function $R$ on $\mathbb S^{n-1}$, define the scaled obstacle $\widehat\Sigma_R=\{r\omega:\omega\in\mathbb S^{n-1},\ 0\le r\le R(\omega)\}$.
At $r=R(\omega)$ the outward unit normal is
\begin{equation}\label{eq:prelim-radial-normal}
 \nu=\frac{\omega-r^{-1}\nabla_{\mathbb S^{n-1}}R}{N},\qquad
 N=\bigl(1+r^{-2}|\nabla_{\mathbb S^{n-1}}R|^2\bigr)^{1/2}.
\end{equation}
Write $\tau=1-t^2$ and differentiate in $t$ along each meridian.
Since $\nabla_{\mathbb S^{n-1}}t=e-t\omega$ and $\nabla_{\mathbb S^{n-1}}R\cdot\nabla_{\mathbb S^{n-1}}t=\tau R_t$, any smooth function $f(r,t)$ satisfies
\begin{equation}\label{eq:geo-normal}
 N\partial_\nu f=f_r-r^{-2}\tau R_t f_t
 \qquad(r=R,\ -1<t<1).
\end{equation}
This formula also applies to the graphs in Section~\ref{sec:crossing}, whose radii vary with the azimuth.

For a nested pair let $R=1+y(t)$ with $y\ge0$ and assume $F_t\ne0$ throughout the shell.
Since $F_r(1,t)=0$ by \eqref{eq:geo-sphere}, writing $s=r-1$ gives
\begin{equation}\label{eq:geo-Q}
 \frac{F_r(r,t)}{F_t(r,t)}=sQ(r,t),\qquad
 Q(r,t)=\frac{\displaystyle\int_0^1 F_{rr}(1+\xi s,t)\,\mathrm{d}\xi}{F_t(r,t)} .
\end{equation}
By \eqref{eq:geo-normal}, the condition $\partial_\nu F=0$ with equatorial radius $1+c$ becomes
\begin{equation}\label{eq:geo-ode}
 y_c(0)=c,\qquad
 y_c'(t)=\frac{(1+y_c(t))^2 y_c(t)Q(1+y_c(t),t)}{1-t^2}
 \qquad(-1<t<1).
\end{equation}

On each hemisphere let $t_*\in\{-1,1\}$ be its pole and put $\upsilon=1-t_*t$, so $\tau=\upsilon(2-\upsilon)$.
In this coordinate \eqref{eq:geo-ode} reads
\begin{equation}\label{eq:geo-polar-rhs}
 \upsilon\frac{\mathrm{d}y}{\mathrm{d}\upsilon}=b_{\rm e}(\upsilon,y)y,\qquad
 b_{\rm e}(\upsilon,y)
 =-\frac{t_*(1+y)^2Q(1+y,t_*(1-\upsilon))}{2-\upsilon} .
\end{equation}
The values of $b_{\rm e}(0,0)$ at $t_*=-1$ and $t_*=1$, respectively, are
\begin{equation}\label{eq:geo-A}
 p=\tfrac12 Q(1,-1),\quad q=-\tfrac12 Q(1,1).
\end{equation}
These exponents determine the orders of contact at the poles.

\begin{lemma}\label{lem:nested-reference}
For the prescribed incident field and every sufficiently small radius, there are a reference ball of that radius and a smooth positive profile $b$ for which the normalized field $U$ satisfies \eqref{eq:geo-sphere}.
On a closed outer shell of positive width, $U$ is smooth and both $U$ and $F_t$ are nonvanishing.
The exponents $p,q$ in \eqref{eq:geo-A} are integers at least four.
In the point-source case the source lies outside the closed shell.
\end{lemma}

The proof is given at the end of Section~\ref{sec:reference-nested}.

\begin{proposition}\label{prop:leaves}
Let $n\in\{2,3\}$ and let $U(r,t)$ be smooth on $[1,1+\varepsilon_0]\times[-1,1]$ and satisfy \eqref{eq:geo-sphere} with $b$ smooth and positive.
Assume that $U(1,t)$ and $F_t(1,t)$ are nonzero for $-1\le t\le1$ and that $p,q$ in \eqref{eq:geo-A} are integers at least four.
Set $m=\min\{p,q\}$.

For some $c_0>0$, the solutions $y_c$ of \eqref{eq:geo-ode} extend smoothly in $(t,c)$ to $[-1,1]\times[0,c_0)$, with $y_0=0$ and $0\le y_c<\varepsilon_0$.
Each graph
\begin{equation}\label{eq:geo-graph}
 \Gamma_c=\{r_c(\omega\cdot e)\omega:\omega\in\mathbb S^{n-1}\},
 \qquad r_c(t)=1+y_c(t),
\end{equation}
bounds a strictly convex body $\widehat\Sigma_c$ and satisfies $\partial_{\nu_c}F=0$, where $\nu_c$ is the outward unit normal to $\Gamma_c$.
The exterior is connected and, for $n=3$, simply connected.
For $0\le c_1<c_2<c_0$, one has $y_{c_1}(t)<y_{c_2}(t)$ for $-1<t<1$.
For $c>0$, $\Gamma_c$ is nonspherical and tangent to the unit sphere precisely at the two poles.
The exact vanishing orders of $y_c$ at $-1$ and $1$ are then $p$ and $q$, respectively.
For every integer $j\ge0$ there are constants $K,K_j>0$ independent of $c$ such that
\begin{equation}\label{eq:geo-est}
 0\le y_c(t)\le Kc(1-t^2)^m,\qquad
 \|y_c\|_{C^j([-1,1])}\le K_jc .
\end{equation}
\end{proposition}

\begin{proof}
Shrink the shell so that $U$ and $F_t$ remain nonzero.
On each hemisphere set $h=b_{\rm e}(0,0)$, equal to $p$ at the south pole and $q$ at the north pole.
Substituting $y=\upsilon^h w$ into \eqref{eq:geo-polar-rhs} gives
\begin{equation}\label{eq:geo-regular}
 \frac{\mathrm{d}w}{\mathrm{d}\upsilon}
 =w\,\frac{b_{\rm e}(\upsilon,\upsilon^h w)-h}{\upsilon},
 \qquad w(1)=c.
\end{equation}
The numerator in the quotient is smooth and vanishes at $\upsilon=0$ for every $w$, so the equation is regular on $[0,1]$ near $w=0$.
Here and in Section~\ref{sec:crossing} we use smooth extension across coordinate endpoints~\cite{seeley1964extension} and smooth dependence for regular ordinary differential equations~\cite[Theorem~2.11]{teschl2012ordinary}.
Since $w=0$ solves \eqref{eq:geo-regular} at $c=0$, the solutions exist on $[0,1]$ for all sufficiently small $c$ and are smooth in $(\upsilon,c)$.
The two expressions for $y_c$ agree smoothly at the equator by uniqueness for \eqref{eq:geo-ode}.
For $0<c_1<c_2<c_0$, uniqueness also preserves the strict order of the three solutions starting at $0,c_1,c_2$, including at $\upsilon=0$.
Thus on each hemisphere
\begin{equation}\label{eq:geo-polar-height}
 y_c=\upsilon^h w_c,\qquad
 0<w_{c_1}(0)<w_{c_2}(0).
\end{equation}
The order of contact is $h$ in $\upsilon$ and $2h$ in spherical distance, since $\upsilon=1-\cos d_{\mathbb S^{n-1}}(\omega,t_*e)$.
Smooth dependence and $w_0=0$ give $\|w_c\|_{C^j([0,1])}\le C_jc$.
Since $\upsilon^h\le\tau^m$ on each hemisphere, \eqref{eq:geo-est} follows.

The normal condition extends to the poles by continuity.
For $c>0$ the only contacts with the unit sphere are at the poles, with radial normals by \eqref{eq:prelim-radial-normal}.
A sphere tangent to the unit sphere at both poles must coincide with it, whereas $r_c(0)=1+c$.

For strict convexity, use $g_R(0)=0$ and $g_R(\mathbf{X})=r^2/R(\omega)^2$ for $\mathbf{X}\ne0$.
For $R$ sufficiently close to $1$ in $C^2$, differentiation on $1/2<r<2$ and homogeneity give
\begin{equation}\label{eq:prelim-radial-convex}
 \widehat\Sigma_R=\{g_R\le1\},\qquad
 \nabla^2g_R(\mathbf{X})=2I+O(\|R-1\|_{C^2})\quad(\mathbf{X}\ne0),\qquad
 \nabla g_R(\mathbf{X})=O(r)\quad(\mathbf{X}\to0).
\end{equation}
Thus $g_R$ is $C^1$ at the origin and has positive definite Hessian elsewhere.
Restriction to lines gives strict convexity of $g_R$ and hence of $\widehat\Sigma_R$.
By \eqref{eq:geo-est} this applies to $R(\omega)=r_c(\omega\cdot e)$ for small $c$.
The radial map $r\omega\mapsto r\omega/R(\omega)$ identifies the exterior with $\{r>1\}$, which is connected and, for $n=3$, simply connected.
\end{proof}

\subsubsection{A common impedance}

On any graph with $\partial_\nu F=0$, applying \eqref{eq:geo-normal} to $F$ and $\phi$ gives, wherever $-1<t<1$ and $F_t\ne0$,
\begin{equation}\label{eq:geo-phase-trace}
 \frac{\tau R_t}{r^2}=\frac{F_r}{F_t},\qquad
 -\partial_\nu\phi=\frac{A(r,t)}{N},\qquad
 A=-\phi_r+\frac{F_r}{F_t}\phi_t .
\end{equation}
By \eqref{eq:prelim-phase-robin}, a common scaled impedance $\mathrm{i}\ell$ requires $\ell$ to have these traces on both graphs.
The following criterion applies to both nested and intersecting pairs.

\begin{lemma}\label{lem:pair-traces}
Let $R_j,B_j$ be smooth positive functions on $\mathbb S^{n-1}$, $j=1,2$.
There exists a bounded, uniformly positive $\ell\in C^\infty(\mathbb R^n;\mathbb R)$ such that
\[
 \ell(R_j(\omega)\omega)=B_j(\omega)
 \qquad(\omega\in\mathbb S^{n-1},\ j=1,2)
\]
if and only if there exists $K\in C^\infty(\mathbb S^{n-1};\mathbb R)$ such that
\begin{equation}\label{eq:pair-trace-interpolation}
 B_2-B_1=(R_2-R_1)K.
\end{equation}
\end{lemma}

\begin{proof}
If such a profile exists, integration along each ray gives \eqref{eq:pair-trace-interpolation} with
\[
 K(\omega)=\int_0^1
 (\omega\cdot\nabla\ell)\bigl(R_1\omega+\lambda(R_2-R_1)\omega\bigr)
 \,\mathrm{d}\lambda .
\]

Conversely, suppose \eqref{eq:pair-trace-interpolation} holds and set
\[
 \ell_{\mathrm{sh}}(r,\omega)
 =B_1(\omega)+(r-R_1(\omega))K(\omega),
 \qquad r>0 .
\]
The interpolant has the prescribed traces, so it is positive in a neighbourhood of the two graphs disjoint from the origin.
Choose a smooth cutoff $0\le\chi_0\le1$ with compact support in this neighbourhood and equal to one near both graphs.
For any constant $\ell_*>0$, set
\begin{equation}\label{eq:geo-pair-ambient}
 \ell(\mathbf{X})=\ell_*+\chi_0(\mathbf{X})
       \bigl(\ell_{\mathrm{sh}}(r,\omega)-\ell_*\bigr)
 \quad(\mathbf{X}=r\omega\ne0),\qquad \ell(0)=\ell_* .
\end{equation}
Compactness of the support gives boundedness and a uniform positive lower bound for $\ell$.
\end{proof}

For a nested pair, \eqref{eq:pair-trace-interpolation} requires the trace difference divided by $y_c$ to extend smoothly across both poles.

\begin{proposition}\label{prop:pair}
Under the hypotheses of Proposition~\ref{prop:leaves}, for each sufficiently small $c>0$ there exists a bounded, uniformly positive $\ell_c\in C^\infty(\mathbb R^n;\mathbb R)$ such that
\[
 \partial_\nu U+\mathrm{i}\ell_c U=0
 \qquad\text{on }\partial B_1(0)\text{ and on }\Gamma_c,
\]
where $\nu$ is the outward normal to the corresponding body.
The field $U$ is independent of $c$.
\end{proposition}

\begin{proof}
In Lemma~\ref{lem:pair-traces} take $R_1=1$, $R_2=r_c$, $B_1=\delta b(t)$ and $B_2=-\partial_{\nu_c}\phi$ on $\Gamma_c$.
By \eqref{eq:geo-Q} and \eqref{eq:geo-phase-trace}, $A$ is smooth throughout the shell.
Write $N_c$ for $N$ on $\Gamma_c$.
Since $|\nabla_{\mathbb S^{n-1}}r_c|^2=\tau(y_c')^2$, \eqref{eq:geo-phase-trace} yields
\begin{equation}\label{eq:geo-trace}
 N_c^2=1+\frac{r_c^2y_c^2Q(r_c,t)^2}{\tau},\qquad
 -\partial_{\nu_c}\phi=\frac{A(r_c,t)}{N_c}
 \quad(-1<t<1).
\end{equation}
At $r=1$, \eqref{eq:geo-sphere} gives $A(1,t)=\delta b(t)$.
Using $A=-\phi_r+sQ\phi_t$ and $N_c^{-1}-1=-(N_c^2-1)/(N_c(N_c+1))$, we obtain for $-1<t<1$
\begin{equation}\label{eq:geo-divided}
 \begin{aligned}
 K_c(t)&=\frac{A(r_c,t)/N_c-A(1,t)}{y_c(t)}\\
       &=-\int_0^1\phi_{rr}(1+\lambda y_c(t),t)\,\mathrm{d}\lambda
         +Q(r_c,t)\phi_t(r_c,t)\\
       &\quad-\frac{A(r_c,t)r_c^2Q(r_c,t)^2}{N_c(N_c+1)}\frac{y_c(t)}{\tau}.
 \end{aligned}
\end{equation}
By \eqref{eq:geo-polar-height}, $y_c/\tau=\upsilon^{h-1}w_c/(2-\upsilon)$ is smooth at either pole and uniformly $O(c)$.
Hence \eqref{eq:geo-trace} and \eqref{eq:geo-divided} extend $N_c$ and $K_c$ smoothly, with $K_c$ uniformly bounded.
Thus $B_2=B_1+y_cK_c$ holds everywhere and $B_2$ stays positive for small $c$.
Lemma~\ref{lem:pair-traces} gives the common profile, and Proposition~\ref{prop:leaves} and \eqref{eq:prelim-phase-robin} give the Robin condition.
\end{proof}

\subsection{Intersecting pairs}\label{sec:crossing}

In three dimensions we vary the meridional solutions with the azimuth so that two graphs cross along four open arcs, as in Figure~\ref{fig:nested-crossing}(b).
Both obstacles contain a reference ball, whose scattered field restricts to either exterior.

\subsubsection{Construction of the boundaries}\label{sec:flat-graphs}

Use \eqref{eq:geo-scaling} with a new reference field $U$ and profile $b$.
For a plane wave reverse the polar axis to $e_3=-\mathbf{p}$, and for a point source retain $e_3=(\mathbf{x}_*-\mathbf{z})/|\mathbf{x}_*-\mathbf{z}|$.
Write $t=\omega\cdot e_3$, $s=r-1$, $\xi=1-t$, $\upsilon=1+t$ and $\tau=\xi\upsilon$.
Again let $F=|U|^2$ and assume that $U=|U|\mathrm{e}^{\mathrm{i}\phi}$ is smooth and nonvanishing on $1\le r\le1+\varepsilon_0$ and satisfies \eqref{eq:geo-sphere} with $b$ smooth and positive.
We now impose
\begin{equation}\label{eq:cross-flat-hyp}
 \begin{gathered}
 F_t(1,t)=\xi G(t),\qquad \phi_t(1,t)=\xi P(t),\qquad G>0,\\
 F_{rr}(1,1)<0,\qquad
 p=\frac{F_{rr}(1,-1)}{2F_t(1,-1)}\in\{2,3,\ldots\},
 \end{gathered}
\end{equation}
with $G,P$ smooth on $[-1,1]$.

\begin{lemma}\label{lem:cross-reference}
For either prescribed three-dimensional incident field and every sufficiently small radius, there exist a reference ball of that radius and a smooth positive profile $b$ such that, after normalization, $U$ satisfies \eqref{eq:geo-sphere} and \eqref{eq:cross-flat-hyp} with $p=6$.
The field is smooth and nonvanishing on a closed outer shell of positive width.
For a plane wave, take $e_3=-\mathbf{p}$.
In the point-source case, the source lies outside the closed shell.
\end{lemma}

The proof is given at the end of Section~\ref{sec:reference-crossing}.

The simple zero of $F_t(1,t)$ produces contact of infinite order at the north pole.
The matching zero of $\phi_t(1,t)$ controls the first radial variation of the impedance trace.
To treat both quotients, write $s=\xi v$ and put
\begin{equation}\label{eq:cross-factor}
 Q^\times(t,v)=\frac{(1+\xi v)^2 F_r(1+\xi v,t)}{v F_t(1+\xi v,t)},
 \qquad Q^\times(t,0)=\frac{F_{rr}(1,t)}{G(t)} .
\end{equation}
Indeed, $F_r(1,t)=0$, so $F_r(1+\xi v,t)/(\xi v)$ extends smoothly to $v=0$ and $\xi=0$.
Likewise, $F_t(1+\xi v,t)/\xi$ and $\phi_t(1+\xi v,t)/\xi$ extend smoothly, with values $G(t)$ and $P(t)$ at $v=0$.
Since $\min G>0$, $Q^\times$ is smooth for $-1\le t\le1$ and $v\ge0$ sufficiently small.

In a positively oriented orthonormal frame $(e_1,e_2,e_3)$, the coordinates $t$ and $\vartheta\in\mathbb R/(2\pi\mathbb Z)$ parametrize the sphere away from the poles by
\begin{equation}\label{eq:cross-angular-chart}
 \omega=\sqrt{\tau}(\cos\vartheta\,e_1+\sin\vartheta\,e_2)+te_3,
 \qquad -1<t<1.
\end{equation}
In either polar chart, $\tau=\omega_1^2+\omega_2^2$ with $\omega_j=\omega\cdot e_j$ for $j=1,2$.
The spherical metric in $(t,\vartheta)$ has diagonal entries $\tau^{-1},\tau$.
Thus the factor in \eqref{eq:prelim-radial-normal} is now
\begin{equation}\label{eq:cross-normal}
 N^2=1+r^{-2}\bigl(\tau R_t^2+\tau^{-1}R_\vartheta^2\bigr)
 \qquad(r=R).
\end{equation}
The azimuthal derivative in \eqref{eq:geo-normal} enters only through $N$.
Hence $\partial_\nu F=0$ on $R=1+y$ reduces on each meridian to the same equation,
\begin{equation}\label{eq:cross-y-ode}
 y'=\frac{y}{\tau\xi}\,Q^\times(t,y/\xi).
\end{equation}
Here we use the leading coefficient at the south pole as the parameter,
\begin{equation}\label{eq:cross-c-normalization}
 c=\lim_{t\downarrow-1}\frac{y_c^\times(t)}{(1+t)^p}.
\end{equation}
In the nested construction $c$ denoted the equatorial displacement.

\begin{lemma}\label{lem:meridional-profiles}
Under the above assumptions, including \eqref{eq:cross-flat-hyp}, there exists $c_*>0$ such that for each $0\le c\le c_*$ the normalized problem \eqref{eq:cross-y-ode}, \eqref{eq:cross-c-normalization} has a solution of the form
\begin{equation}\label{eq:cross-y-flow}
 y_c^\times(t)=\psi(t)W(t,c),\qquad W(-1,c)=c,\qquad
 W(t,0)=0,\qquad W_c(t,c)>0 .
\end{equation}
The functions $\psi$ and $W$ are smooth on $[-1,1]$ and $[-1,1]\times[0,c_*]$, respectively.
Moreover, $\psi>0$ on $(-1,1)$, $\psi/\upsilon^p\to1$ at $t=-1$, and $\psi$ vanishes to infinite order at $t=1$.
For $c>0$, $y_c^\times$ is positive on $(-1,1)$.
The graph $r=1+y_c^\times(t)$ satisfies $\partial_\nu F=0$.

Near $(\upsilon,Z)=(0,0)$ there is a smooth function $Y(\upsilon,Z)=Zg(\upsilon,Z)$ for $\upsilon,Z\ge0$, with $Y_Z>0$ and $g(0,0)=1$, such that
\begin{equation}\label{eq:cross-south-Y}
 y_c^\times(-1+\upsilon)=Y(\upsilon,\upsilon^p c).
\end{equation}
\end{lemma}

\begin{proof}
Linearization at $y=0$ gives $y'=a_0y$, where
\[
 \begin{aligned}
 a_0(t)&=\frac{Q^\times(t,0)}{\tau\xi} &&(-1<t<1),\\
 a_0(t)&=\frac{p}{\upsilon}+a_-(t) &&\text{near }-1,\\
 a_0(t)&=-\frac{A_+}{\xi^2}+\frac{B_+}{\xi}+a_+(t)
       &&\text{near }1,\qquad
 A_+=-\tfrac12Q^\times(1,0)>0 .
 \end{aligned}
\]
These expansions follow by Taylor's formula from \eqref{eq:cross-flat-hyp} and \eqref{eq:cross-factor}, with smooth remainders $a_\pm$ and a constant $B_+$.
Integrating $\psi'=a_0\psi$ with $\psi/\upsilon^p\to1$ at $-1$ gives
\begin{equation}\label{eq:cross-psi}
 \begin{aligned}
 \psi(t)&=\upsilon^p E_-(t) &&\text{near }-1,\qquad E_-(-1)=1,\\
 \psi(t)&=\mathrm{e}^{-A_+/\xi}\xi^{-B_+}E_+(t) &&\text{near }1 ,
 \end{aligned}
\end{equation}
where $E_\pm$ are smooth and positive.
In particular $\psi$, $\psi/\xi$ and $\psi/(\tau\xi^2)$ are smooth up to both endpoints and flat at $1$.

Substituting $y=\psi W$ in \eqref{eq:cross-y-ode} and subtracting the linear part gives
\begin{equation}\label{eq:cross-W-ode}
 W'=\frac{\psi W^2}{\tau\xi^2}
       \int_0^1 Q^\times_v(t,\lambda\psi W/\xi)\,\mathrm{d}\lambda,
 \qquad W(-1,c)=c .
\end{equation}
The right-hand side $f(t,W)$ of \eqref{eq:cross-W-ode} is smooth up to both endpoints near $W=0$.
As in Proposition~\ref{prop:leaves}, the solution is smooth on $[-1,1]\times[0,c_*]$ for some $c_*>0$ and positive for $c>0$.
Smooth dependence and the variational equation give
\begin{equation}\label{eq:cross-W-dependence}
 W_c(t,c)=\exp\!\left(\int_{-1}^{t}
                 \partial_W f(v,W(v,c))\,\mathrm{d}v\right),\qquad
 \inf_{t,c}W_c(t,c)>0,\qquad
 \|W(\cdot,c)\|_{C^j([-1,1])}=O_j(c) .
\end{equation}
For small $c_*$ the graphs stay in the shell and $y_c^\times/\xi$ stays uniformly small.
Thus $F_t(1+y_c^\times,t)>0$ for $-1<t<1$ by the argument following \eqref{eq:cross-factor}.
Equation~\eqref{eq:cross-y-ode} gives the normal condition there, and continuity extends it to the poles.

To justify the azimuthal variation at the south pole, we prove \eqref{eq:cross-south-Y}.
Near this pole \eqref{eq:cross-y-ode} takes the form $\upsilon y_\upsilon=b_{\rm e}(\upsilon,y)y$ with $b_{\rm e}$ smooth and $b_{\rm e}(0,0)=p$.
For $\upsilon,c>0$ put $Z=\upsilon^p c$ and write $y_c^\times(-1+\lambda\upsilon)=\lambda^p Zg_*(\lambda)$.
Then \eqref{eq:cross-c-normalization} gives
\[
 g_*'=g_*\,\frac{b_{\rm e}(\lambda\upsilon,\lambda^p Zg_*)-p}{\lambda},
 \qquad g_*(0)=1 .
\]
As in \eqref{eq:geo-regular}, the quotient is smooth at $\lambda=0$, now with $\upsilon,Z$ independent parameters.
At $(\upsilon,Z)=(0,0)$ the solution is identically one.
Smooth dependence on $[0,1]$ gives \eqref{eq:cross-south-Y} with $g(\upsilon,Z)=g_*(1)$, and $Y_Z(0,0)=1$ gives $Y_Z>0$ nearby.

The proof is complete.
\end{proof}

For $0<\varepsilon<c_*/4$, let the parameter in Lemma~\ref{lem:meridional-profiles} depend on the azimuth and set
\begin{equation}\label{eq:cross-unequal-vol}
 \begin{aligned}
 c_0(\vartheta)&=2\varepsilon+\varepsilon\cos 2\vartheta,
 & R^\times_0(\omega)&=1+y^\times_{c_0(\vartheta)}(t),\\
 \widetilde c(\vartheta)&=\tfrac52\varepsilon-\varepsilon\cos 2\vartheta,
 & \widetilde R^\times(\omega)&=1+y^\times_{\widetilde c(\vartheta)}(t).
 \end{aligned}
\end{equation}
Let $\mathsf R_\theta$ denote rotation about $e_3$ through $\theta\in\mathbb R/(2\pi\mathbb Z)$.
The rotated graphs have period $\pi$ in $\theta$, with radii
\begin{equation}\label{eq:cross-rotation}
 c_\theta(\vartheta)=2\varepsilon+\varepsilon\cos 2(\vartheta-\theta),
 \qquad R^\times_\theta(\omega)=1+y^\times_{c_\theta(\vartheta)}(t).
\end{equation}
All radii are set equal to one at the poles.
Write $\Gamma^\times_\theta$ and $\widetilde\Gamma^\times$ for the boundaries of $\widehat\Sigma_{R^\times_\theta}$ and $\widehat\Sigma_{\widetilde R^\times}$, respectively.

\begin{proposition}\label{prop:cross-graphs}
Under the hypotheses of Lemma~\ref{lem:meridional-profiles}, the following assertions hold for all sufficiently small $\varepsilon>0$.
\begin{enumerate}
\item[(i)] The graphs $\Gamma^\times_0$ and $\widetilde\Gamma^\times$ intersect transversely along the four open meridional arcs given by $\cos 2\vartheta=1/4$.
Neither body contains the other, and $|\widehat\Sigma_{R^\times_0}|<|\widehat\Sigma_{\widetilde R^\times}|$.
\item[(ii)] The graphs $\Gamma^\times_\theta$ are rotated copies of $\Gamma^\times_0$ and depend smoothly on $\theta$.
Angles distinct modulo $\pi$ give distinct graphs that intersect transversely along four open meridional arcs, and neither body contains the other.
\end{enumerate}
In both cases the graphs are smooth and satisfy $\partial_\nu F=0$.
They enclose strictly convex bodies that contain $\overline B_1(0)$ and have simply connected exteriors.
Their radii differ from one by $O_j(\varepsilon)$ in every $C^j(\mathbb S^2)$ norm, uniformly in $\theta$.
The four arcs join the two poles, where the normals are radial.
In transverse coordinates the difference of the radii vanishes to exact order $2p$ at the south pole and to infinite order at the north pole.
\end{proposition}

\begin{proof}
Away from the poles, \eqref{eq:geo-normal} and Lemma~\ref{lem:meridional-profiles} give $\partial_\nu F=0$ on each graph.
We check smoothness at the poles in the transverse coordinates $(\omega_1,\omega_2)$.
At the south pole,
\begin{equation}\label{eq:cross-south-angular}
 \upsilon^p c_\theta(\vartheta)
 =2\varepsilon\upsilon^p+
 \frac{\varepsilon\upsilon^{p-1}}{\xi}
 \bigl((\omega_1^2-\omega_2^2)\cos2\theta+2\omega_1\omega_2\sin2\theta\bigr).
\end{equation}
For $\upsilon^p\widetilde c$, the constant term is $(5\varepsilon/2)\upsilon^p$ and the quadratic term is the one with $\theta=\pi/2$.
Both expressions are smooth and $O_j(\varepsilon)$ in $C^j$ on a fixed southern chart.
The factorization $Y=Zg$ in \eqref{eq:cross-south-Y} transfers these bounds to the radial displacements.

Near the north pole, smoothness of $W$ and $W(t,0)=0$ give $O_j(\varepsilon)$ bounds for the derivatives up to order $j$ of $W(t,c_\theta(\vartheta))$ and $W(t,\widetilde c(\vartheta))$ in $(t,\vartheta)$.
Each transverse differentiation of the azimuthal dependence costs at most a factor $\tau^{-1/2}$.
Since $\xi=\tau/\upsilon$ and $\psi$ is flat at $1$, every transverse derivative of order $j$ of the displacements is $O_{j,h}(\varepsilon\tau^{h/2})$ for every $h\ge0$.
Thus the displacements extend smoothly by zero, with all derivatives zero there.
These bounds persist under differentiation in $\theta$, and away from the poles the $C^j$ estimates follow directly from smooth dependence.

All radii exceed one off the poles and equal one there, with vanishing transverse gradients.
Thus the normals are radial at the poles, and the normal condition extends there by continuity.
The $C^2$ estimate and \eqref{eq:prelim-radial-convex} imply strict convexity for small $\varepsilon$.
Radial rescaling as in Section~\ref{sec:geometry} gives simple connectivity of the exterior.

For each pair under consideration, write $c_1,c_2$ for its azimuthal profiles and $R_j=1+y^\times_{c_j(\vartheta)}(t)$ for the corresponding radii, $j=1,2$.
In (i) we take $(c_1,c_2)=(c_0,\widetilde c)$, so
\begin{equation}\label{eq:cross-unequal-difference}
 \widetilde c(\vartheta)-c_0(\vartheta)
   =\tfrac12\varepsilon-2\varepsilon\cos 2\vartheta .
\end{equation}
In (ii), distinct angles modulo $\pi$ give a nonzero sinusoid of frequency two for the parameter difference.
In both cases $c_2-c_1$ changes sign at four simple zeros modulo $2\pi$.
Since $\partial_c y_c^\times=\psi W_c>0$ for $-1<t<1$ by \eqref{eq:cross-y-flow}, the radii agree there precisely along the four corresponding meridians and neither body contains the other.
Along each open arc where $c_1=c_2=c$,
\begin{equation}\label{eq:cross-transverse}
 \partial_\vartheta(R_2-R_1)
   =\psi W_c(t,c)\,\partial_\vartheta(c_2-c_1)\ne0 .
\end{equation}
Since $\partial_r(r-R_j)=1$ for $j=1,2$, the defining differentials are linearly independent there.
The difference is flat at the north pole.
At the south pole, \eqref{eq:cross-south-Y} and $g(0,0)=1$ give
\[
 \lim_{\tau\downarrow0}\frac{R_2-R_1}{\tau^p}
 =2^{-p}\bigl(c_2(\vartheta)-c_1(\vartheta)\bigr)
 \qquad\text{along each fixed azimuth}.
\]
The smooth difference is $O(\tau^p)$, and this limit is nonzero in some direction, so its transverse order of vanishing is exactly $2p$.

By \eqref{eq:cross-rotation},
\begin{equation}\label{eq:cross-rotation-equivariance}
 R^\times_\theta(\omega)=R^\times_0(\mathsf R_{-\theta}\omega)
 \qquad(\omega\in\mathbb S^2).
\end{equation}
Rotating $\widehat\Sigma_{\widetilde R^\times}$ through $\pi/2$ replaces its parameter by $\widetilde c(\vartheta-\pi/2)=c_0(\vartheta)+\varepsilon/2$.
The rotated radius exceeds $R^\times_0$ in every nonpolar direction, proving $|\widehat\Sigma_{\widetilde R^\times}|>|\widehat\Sigma_{R^\times_0}|$.
\end{proof}

\subsubsection{A common impedance}

On an intersection arc a common impedance requires the two traces of $-\partial_\nu\phi$ to agree.
By \eqref{eq:geo-phase-trace} and \eqref{eq:cross-normal}, the azimuthal derivative of the parameter enters only through its square.
For the pair in Proposition~\ref{prop:cross-graphs}(i), \eqref{eq:cross-unequal-vol} gives
\begin{equation}\label{eq:cross-unequal-squared}
 (\partial_\vartheta c_0)^2
 =(\partial_\vartheta\widetilde c)^2
 =4\varepsilon^2\sin^2 2\vartheta .
\end{equation}
For the rotated graphs in Proposition~\ref{prop:cross-graphs}(ii), \eqref{eq:cross-rotation} gives
\begin{equation}\label{eq:cross-adm-M}
 M(c)=4\bigl(\varepsilon^2-(c-2\varepsilon)^2\bigr),\qquad
 \bigl(\partial_\vartheta c_\theta(\vartheta)\bigr)^2
 =M\bigl(c_\theta(\vartheta)\bigr).
\end{equation}
Thus the squared derivatives agree wherever the parameters coincide.
Lemma~\ref{lem:pair-traces} further requires smooth divisibility of the trace difference by the radius difference.

Put $s=y_c^\times(t)=\psi W$, $r=1+s$ and $v=s/\xi$ for $-1<t<1$.
By \eqref{eq:geo-phase-trace} and \eqref{eq:cross-factor},
\begin{equation}\label{eq:cross-phase-linear}
 \begin{aligned}
 A(1+s,t)&=\delta b(t)+sA_1(t,v),\\
 A_1(t,v)&=-\int_0^1\phi_{rr}(1+\lambda\xi v,t)\,\mathrm{d}\lambda
           +\frac{Q^\times(t,v)}{(1+\xi v)^2}\frac{\phi_t(1+\xi v,t)}{\xi}.
 \end{aligned}
\end{equation}
By the extensions following \eqref{eq:cross-factor}, $A_1$ is smooth and $A_1(t,0)=-\phi_{rr}(1,t)+Q^\times(t,0)P(t)$.
For $c=c(\vartheta)$ let $\mu=(\partial_\vartheta c)^2$.
Substituting $R_\vartheta=\psi W_c\partial_\vartheta c$ and \eqref{eq:cross-y-ode} into \eqref{eq:cross-normal} yields
\begin{equation}\label{eq:cross-adm-trace}
 \begin{aligned}
 N(t,c;\mu)^2
 &=1+\frac{\psi^2}{r^2\tau\xi^2}
     \bigl[W^2 Q^\times(t,v)^2+\xi^2 W_c^2\mu\bigr],\\
 -\partial_\nu\phi&=\mathcal B(t,c;\mu):=\frac{A(1+s,t)}{N(t,c;\mu)} .
 \end{aligned}
\end{equation}
We now regard $\mu$ as an independent variable.

\begin{lemma}\label{lem:cross-trace}
Under the hypotheses of Lemma~\ref{lem:meridional-profiles}, the trace \eqref{eq:cross-adm-trace} has the form
\begin{equation}\label{eq:cross-adm-split}
 \mathcal B(t,c;\mu)=\delta b(t)+y_c^\times(t)A_1(t,0)
              +\frac{\psi(t)^2}{\tau\xi^2}\mathcal R(t,c;\mu).
\end{equation}
The remainder $\mathcal R$ is smooth for $-1\le t\le1$ and $(c,\mu)$ near $(0,0)$ with $c\ge0$.
Uniformly in this region,
\[
 |\mathcal R(t,c;\mu)|\le C(c^2+|\mu|),\qquad
 |\partial_c\mathcal R|+|\partial_\mu\mathcal R|\le C .
\]
\end{lemma}

\begin{proof}
By \eqref{eq:cross-psi}, $\psi/\xi$ and $\psi/(\tau\xi^2)$ extend smoothly to both poles.
Thus $v=(\psi/\xi)W$ is smooth, and $N$ in \eqref{eq:cross-adm-trace} is smooth and bounded away from zero near $c=\mu=0$.
Using \eqref{eq:cross-phase-linear} and $N^{-1}-1=-(N^2-1)/(N(N+1))$, we obtain
\[
 \begin{aligned}
 \mathcal R(t,c;\mu)
 &=\tau\xi W^2\int_0^1\partial_v A_1(t,\lambda v)\,\mathrm{d}\lambda\\
 &\quad-\frac{A(1+s,t)}{r^2N(N+1)}
       \bigl[W^2 Q^\times(t,v)^2+\xi^2 W_c^2\mu\bigr].
 \end{aligned}
\]
All factors are smooth up to the endpoints, and $W=O(c)$ by \eqref{eq:cross-W-dependence}.
This gives the claimed bounds.
\end{proof}

\begin{proposition}\label{prop:cross-smooth-adm}
For all sufficiently small $\varepsilon>0$, each pair of graphs in Proposition~\ref{prop:cross-graphs}(i) or (ii) admits a bounded, uniformly positive $\ell_{\mathrm{pair}}\in C^\infty(\mathbb R^3;\mathbb R)$ such that
\[
 \partial_\nu U+\mathrm{i}\ell_{\mathrm{pair}}U=0
 \qquad\text{on both graphs}.
\]
The profile $\ell_{\mathrm{pair}}$ may depend on the pair and need only match the prescribed traces on these two graphs.
\end{proposition}

\begin{proof}
Let $c_1,c_2$ be the two azimuthal profiles and set
\[
 M_*(c,\vartheta)=
 \begin{cases}
  4\varepsilon^2\sin^2 2\vartheta,&\text{in case (i)},\\
  M(c),&\text{in case (ii)}.
 \end{cases}
\]
By \eqref{eq:cross-unequal-squared} and \eqref{eq:cross-adm-M}, $M_*(c_j,\vartheta)=(\partial_\vartheta c_j)^2$.
Write $\mathcal B_*,\mathcal R_*$ for $\mathcal B,\mathcal R$ evaluated at $\mu=M_*(c,\vartheta)$, and use the divided difference
\[
 [f]=\int_0^1\partial_c f(t,c^{(\lambda)},\vartheta)\,\mathrm{d}\lambda,
 \qquad c^{(\lambda)}=(1-\lambda)c_1+\lambda c_2 .
\]
This formula also applies when $c_1=c_2$.
For $-1<t<1$, Lemma~\ref{lem:cross-trace} gives
\begin{equation}\label{eq:cross-adm-slope}
 K_{\mathrm{pair}}
 =\frac{[\mathcal B_*]}{\psi[W]}
 =A_1(t,0)+\frac{\psi}{\tau\xi^2}\frac{[\mathcal R_*]}{[W]} .
\end{equation}
For $R_j=1+y^\times_{c_j}(t)$ and $B_j=\mathcal B_*(t,c_j,\vartheta)$, we have $B_2-B_1=(R_2-R_1)K_{\mathrm{pair}}$.
The lower bound for $W_c$ in \eqref{eq:cross-W-dependence} gives smoothness across the intersection arcs.
The second expression is uniformly bounded since $\partial_c M_*$ and $\psi/(\tau\xi^2)$ are bounded.

At the north pole, \eqref{eq:cross-adm-split} and \eqref{eq:cross-adm-slope} express $B_j-\delta b(t)$ and $K_{\mathrm{pair}}-A_1(t,0)$ as sums of smooth functions of $(t,\vartheta)$ multiplied by factors flat in $1-t$.
As in Proposition~\ref{prop:cross-graphs}, these terms extend smoothly by zero in transverse coordinates.

At the south pole write $Z=\upsilon^p c$, $s=Y(\upsilon,Z)$ as in \eqref{eq:cross-south-Y} and $Z_\lambda=\upsilon^p c^{(\lambda)}$.
Both $Z_\lambda$ and $Z_\lambda/\tau$ are smooth in the transverse chart by \eqref{eq:cross-south-angular} and $p\ge2$.
The same holds for $s/\tau$ at $Z=Z_\lambda$ since $Y=Zg$.
Equation~\eqref{eq:cross-adm-trace} becomes
\begin{equation}\label{eq:cross-adm-south}
 r^2(N^2-1)=\frac{s^2}{\tau\xi^2}Q^\times(t,s/\xi)^2+
 Y_Z(\upsilon,Z)^2\,\frac{\upsilon^{2p}}{\tau}M_*(Z/\upsilon^p,\vartheta).
\end{equation}
The last factor $\upsilon^{2p}M_*/\tau$ equals
\[
 \begin{cases}
  16\varepsilon^2\upsilon^{2p-3}\omega_1^2\omega_2^2/\xi^3,
       &\text{in case (i)},\\
  4\bigl[\varepsilon^2\upsilon^{2p}-(Z-2\varepsilon\upsilon^p)^2\bigr]/\tau,
       &\text{in case (ii)}.
 \end{cases}
\]
In either case this factor and its $Z$ derivative are smooth at $Z=Z_\lambda$.
The same is true of $s^2/\tau$ and its derivative $2(s/\tau)Y_Z$.
Since $\xi$ stays positive here, \eqref{eq:cross-phase-linear} and \eqref{eq:cross-adm-south} give smoothness of the trace and its $Z$ derivative after substitution.
In the first quotient of \eqref{eq:cross-adm-slope}, $\partial_c=\upsilon^p\partial_Z$.
Cancelling $\upsilon^p$ leaves the positive denominator $\int_0^1 Y_Z(\upsilon,Z_\lambda)\,\mathrm{d}\lambda$, proving smoothness at the pole.

By Lemma~\ref{lem:cross-trace}, $B_j=\delta b(t)+O(\varepsilon)$ uniformly, so both traces are positive for small $\varepsilon$.
Lemma~\ref{lem:pair-traces} now gives a common smooth impedance $\mathrm{i}\ell_{\mathrm{pair}}$.
The normal condition in Proposition~\ref{prop:cross-graphs} and \eqref{eq:prelim-phase-robin} yield the Robin condition on both graphs.
\end{proof}

\subsection{Proof of Theorem~\ref{thm:pair}}\label{sec:physical-realization}

\begin{proof}
Choose a closed reference ball $\Sigma_{\mathrm{ref}}$ of sufficiently small radius $a$, centred at $\mathbf{x}_*=0$ for a plane wave and placed as in \eqref{src:placement} for a point source.
We first give the restriction and scaling argument common to both constructions and to Section~\ref{sec:family}.

Let $\widehat\Sigma$ be a compact radial body containing $\overline B_1(0)$, with Lipschitz boundary in $1\le r\le1+\varepsilon_0$.
Suppose the reference field $U$ satisfies the weak Robin condition on $\partial\widehat\Sigma$ with impedance $\mathrm{i}\ell$, where $\ell$ is bounded and uniformly positive.
For $\Sigma=\mathbf{x}_*+a\widehat\Sigma$ the scaling \eqref{eq:geo-scaling} gives
\begin{equation}\label{eq:end-physical}
 \begin{gathered}
 \eta(\mathbf{x})=\mathrm{i}a^{-1}\ell(\mathbf{X}),\qquad
 u(\mathbf{x})=u^i(\mathbf{x}_*)U(\mathbf{X}),\\
 \partial_{\nu_{\mathbf{x}}}u+\eta u
   =\frac{u^i(\mathbf{x}_*)}a\bigl(\partial_{\nu_{\mathbf{X}}}U+\mathrm{i}\ell U\bigr).
 \end{gathered}
\end{equation}
The scaling preserves strict convexity and the regularity of the boundary and the impedance.
For a point source, choose $1+\varepsilon_0<L$ in \eqref{src:placement} so that
\begin{equation}\label{eq:end-source-distance}
 \operatorname{dist}(\mathbf{z},\Sigma)
 \ge |\mathbf{z}-\mathbf{x}_*|-a(1+\varepsilon_0)=a(L-1-\varepsilon_0)>0 .
\end{equation}

Since $\Sigma_{\mathrm{ref}}\subseteq\Sigma$, the outgoing field
\[
 u^s(\mathbf{x})=u^i(\mathbf{x}_*)\bigl(U(\mathbf{X})-v_\delta(\mathbf{X})\bigr)
\]
has the required exterior $H^1$ regularity on bounded sets, with cancellation of the singularities at $\mathbf{z}$ in the point-source case.
The one-sided smoothness of $U$ gives the traces in \eqref{eq:end-physical} even at contacts with the reference sphere.
Exterior uniqueness identifies $u^s$ as the scattered field for $\Sigma$ (see Section~\ref{sec:smooth-results} and~\cite[Corollary~2.13]{chandler2012numerical} with impedance parameter $-\mathrm{i}\eta/k$).
Let $U_\infty$ denote the far-field pattern of $U-v_\delta$.
For every such $\Sigma$, \eqref{eq:main-far} gives
\begin{equation}\label{eq:end-far-field-scale}
 u_{\infty}(\hat{\mathbf{x}})
 =u^i(\mathbf{x}_*)a^{(n-1)/2}\mathrm{e}^{-\mathrm{i}k\hat{\mathbf{x}}\cdot \mathbf{x}_*}U_{\infty}(\hat{\mathbf{x}}).
\end{equation}

The right-hand side is independent of $\widehat\Sigma$ and nonzero by \eqref{eq:end-flux}.

For the nested pair in Remark~\ref{rem:pair-configurations}(i), take the reference field from Lemma~\ref{lem:nested-reference} and set
\[
 \Sigma=\Sigma_{\mathrm{ref}},\qquad \Sigma'=\mathbf{x}_*+a\widehat\Sigma_c .
\]
Proposition~\ref{prop:leaves} gives strict convexity, $\Sigma\subsetneq\Sigma'$, $|\Sigma|<|\Sigma'|$ and tangency precisely at the poles.
The radial function $a(1+y_c(\omega\cdot e))$ gives axial symmetry in three dimensions and converges to $a$ in every $C^j$ norm by \eqref{eq:geo-est}.
For each small $c>0$, Proposition~\ref{prop:pair} supplies the common scaled impedance $\mathrm{i}\ell_c$, giving \eqref{eq:main-pair} in both dimensions.

For the intersecting pair in Remark~\ref{rem:pair-configurations}(ii), use Lemma~\ref{lem:cross-reference} in dimension three and set
\[
 \Sigma=\mathbf{x}_*+a\widehat\Sigma_{R^\times_0},\qquad
 \Sigma'=\mathbf{x}_*+a\widehat\Sigma_{\widetilde R^\times} .
\]
By Proposition~\ref{prop:cross-graphs}(i), these smooth strictly convex obstacles contain the reference ball, have different volumes and are not nested.
Their boundaries are tangent at the poles and intersect transversely along four open meridional arcs joining them.
Proposition~\ref{prop:cross-smooth-adm} supplies the common scaled impedance $\mathrm{i}\ell_{\mathrm{pair}}$, so \eqref{eq:main-pair} follows again.

At both poles the normals to the two boundaries and the reference sphere are radial.
Since $U\ne0$ there, \eqref{eq:geo-sphere} and \eqref{eq:end-physical} give $\Im\eta=kb(\pm1)$ on both boundaries.
For the nested pair the right-hand sides of \eqref{eq:geo-pole-admittance} have opposite signs since $F_t(1,\cdot)$ never vanishes.
For the intersecting pair \eqref{eq:cross-flat-hyp} and \eqref{eq:field-poles} give $b(-1)>1>b(1)$.
Hence $\Im\eta$ takes values on both sides of $k$ in either case.
\end{proof}

\subsection{Impedance traces and boundary regularity}

Size~\cite{colton1983uniqueness,gintides2005local}, location~\cite{ikehata2012uniqueness} and proximity to a reference obstacle~\cite{stefanov2004local} enter uniqueness criteria for sound-soft obstacles.
The nested pair in Remark~\ref{rem:pair-configurations}(i) can be arbitrarily small and close to a sphere.
Earlier comparisons of balls concern resonances~\cite{liu2007zeros}, constant impedance~\cite{liu2017uniqueness} and special incident fields~\cite{kress2007uniqueness}.
Here the outer boundary is nonspherical, and the two traces of the common spatial impedance can differ under radial projection.

\begin{corollary}\label{cor:distinct-traces}
For either prescribed incident field in three dimensions, one can choose the nested pair in Remark~\ref{rem:pair-configurations}(i) and its common impedance so that, on a nonempty open set $O\subset\mathbb S^2$,
\begin{equation}\label{eq:distinct-traces}
 \Im\eta(\mathbf{x}_2(\omega))<\Im\eta(\mathbf{x}_1(\omega))\qquad(\omega\in O).
\end{equation}
Here $\mathbf{x}_1(\omega)$ and $\mathbf{x}_2(\omega)$ are the intersections of the ray from the centre of $\Sigma$ in direction $\omega$ with $\partial\Sigma$ and $\partial\Sigma'$, respectively.
\end{corollary}

\begin{proof}
In the scaled variables let $R(\omega)=1+y_c(t)$, $t=\omega\cdot e$.
By \eqref{eq:geo-sphere}, $\partial_r(r^2F)=2F>0$ at $r=1$.
Choose a source-free shell $1\le r\le\rho$ on which this inequality persists, and then $c>0$ so small that $R<\rho$.
The pullbacks of $F\,\mathrm{d}S$ on the sphere and the graph have densities
\begin{equation}\label{eq:distinct-weights}
 W_1=F(1,t),\qquad
 W_2=R^2F(R,t)\sqrt{1+R^{-2}|\nabla_{\mathbb S^2}R|^2} .
\end{equation}
Thus \eqref{eq:distinct-weights} gives $W_2>W_1$ away from the poles.
The Helmholtz equation gives $\operatorname{div}J=0$ for $J=\Im(\overline{U}\nabla U)$, and Proposition~\ref{prop:pair} gives $J\cdot\nu=-\ell_c F$ on both boundaries.
Apply the divergence theorem separately between each boundary and $r=\rho$.
Subtracting the two identities cancels the outer flux and gives
\begin{equation}\label{eq:distinct-flux}
 \int_{\mathbb S^2}\bigl(\ell_c(R(\omega)\omega)-\ell_c(\omega)\bigr)W_2\,\mathrm{d}\omega
 =-\int_{\mathbb S^2}\ell_c(\omega)(W_2-W_1)\,\mathrm{d}\omega<0 .
\end{equation}
Since $W_2>0$, \eqref{eq:distinct-flux} and continuity give $\ell_c(R(\omega)\omega)<\ell_c(\omega)$ on a nonempty open set.
Scaling by \eqref{eq:end-physical} yields \eqref{eq:distinct-traces}.
\end{proof}

Joining the boundaries in Remark~\ref{rem:pair-configurations}(ii) along their intersection arcs yields a nested pair with edges.

\begin{corollary}\label{cor:lipschitz-pair}
Fix $k>0$ and either prescribed incident field in three dimensions.
There exist bounded strictly convex Lipschitz obstacles $\Sigma\subsetneq\Sigma'$ of different volumes and a bounded purely imaginary $\eta\in C^\infty(\mathbb R^3;\mathbb C)$ with $\inf_{\mathbb R^3}\Im\eta>0$ such that
\[
 u_\infty=u'_\infty\not\equiv0\qquad\text{on }\mathbb S^2 .
\]
Each boundary fails to be $C^1$ along an open curve.
Both exteriors are connected and contain the source in the point-source case.
\end{corollary}

\begin{proof}
Take the graphs with radii $R_1=R_0^\times$ and $R_2=\widetilde R^\times$ from Proposition~\ref{prop:cross-graphs}(i).
By Proposition~\ref{prop:cross-smooth-adm}, the reference field $U$ satisfies the Robin condition on both graphs with the same impedance $\mathrm{i}\ell_{\mathrm{pair}}$.
For $j=1,2$ let $g_j=g_{R_j}$ as in \eqref{eq:prelim-radial-convex}.
For sufficiently small perturbations the $C^2$ bounds on $R_j$ give $g_j\in C^1(\mathbb R^3)$ and $\nabla^2g_j\ge I$ off the origin.
Write $X_j=\mathbf{X}\cdot e_j$ in the frame of \eqref{eq:cross-angular-chart} for $j=1,2$, put $\vartheta_*=\tfrac12\arccos(1/4)$ and define the open convex sectors
\[
 C_\pm=\{\mathbf{X}:\ \pm X_1>0,\ |X_2|<(\pm X_1)\tan\vartheta_*\}.
\]
By \eqref{eq:cross-W-dependence} and \eqref{eq:cross-unequal-difference}, $R_2<R_1$ exactly in the directions of $C_+\cup C_-$, so $g_2>g_1$ there.
The functions $g_1$ and $g_2$ agree on the boundaries of those sectors.

Take the two dimensionless obstacles to be the closed unit sublevel sets of
\[
 g_\cap=\max(g_1,g_2),\qquad
 g_*=\begin{cases}g_2&\text{in }C_+,\\ g_1&\text{off }C_+.\end{cases}
\]
Both $g_j-\tfrac14|\mathbf{X}|^2$ are convex, hence so is their maximum $g_\cap-\tfrac14|\mathbf{X}|^2$.
A line meets $C_+$ in an interval on which $g_2-g_1>0$, with equality at each finite endpoint.
Switching from $g_1$ to $g_2$ on this interval can only increase the one-sided slope at each switch.
Thus $g_*-\tfrac14|\mathbf{X}|^2$ is convex on every line.
The two sublevel sets are compact strictly convex bodies containing $\overline B_1(0)$ and hence have Lipschitz boundaries.
Since $g_\cap\ge g_*$ with strict inequality in $C_-$, the first body is a proper subset of the second and has smaller volume.

The two graphs have distinct tangent planes along the open meridians where the boundary switches between them, by \eqref{eq:cross-transverse}.
Away from these arcs and the poles, each boundary inherits the Robin condition from the corresponding graph.
The exceptional set has surface measure zero, so smoothness of $U$ up to the reference sphere and the Gauss--Green formula give the weak Robin condition.

Set $\Sigma=\mathbf{x}_*+a\{g_\cap\le1\}$ and $\Sigma'=\mathbf{x}_*+a\{g_*\le1\}$.
Both exteriors are connected by radial rescaling and contain the source in the point-source case by \eqref{eq:end-source-distance}.
The restriction argument in Section~\ref{sec:physical-realization} now gives the same nonzero far-field pattern for both obstacles.
\end{proof}

\begin{remark}\label{rem:planar-patching}
In the planar example, let $0\le\theta<2\pi$ be the angle from $\mathbf{p}$.
Take the radius $r_c(\cos\theta)$ in \eqref{eq:geo-graph} for $0<\theta<\pi$ and $1$ elsewhere.
By Proposition~\ref{prop:planar-calibration} and \eqref{eq:geo-polar-height}, the displacement on the first arc vanishes to orders $8$ at $\pi$ and $12$ at $0$.
The radius is $C^{7,1}$ with a jump in its eighth derivative at $\pi$, so radial transversality excludes a $C^8$ boundary.
Strict convexity follows from \eqref{eq:geo-est} and \eqref{eq:prelim-radial-convex}.
Both arcs inherit the Robin condition of Proposition~\ref{prop:pair}, also at their endpoints by continuity, so this obstacle and the disk produce the same nonzero pattern.
\end{remark}

\section{Nonuniqueness for families and sharp regularity}\label{sec:family}

The smooth impedance in Section~\ref{sec:proofs} may depend on the pair.
We now fix a single spatial impedance for each three-dimensional family of Remark~\ref{rem:family-configurations} and determine the optimal H\"older exponent of its gradient for the given reference field.

Use the variables \eqref{eq:geo-scaling} with $t=\omega\cdot e_3$, $s=r-1$ and $\tau=1-t^2$.
For the nested family take $e_3=e$, and for the rotated family use the axis of Section~\ref{sec:crossing}.
Thus for a plane wave $e_3=\mathbf{p}$ in the nested case and $e_3=-\mathbf{p}$ in the rotated case.
Within each family $U$, $F=|U|^2$ and the sphere impedance $\mathrm{i}\delta b(t)$ are fixed.
Smooth dependence of a radial graph means joint smoothness in its parameter and $\omega$, with one-sided derivatives at parameter endpoints.
All H\"older spaces on $\mathbb R^3$ are global.

Since $\partial_\nu F=0$ on every graph, \eqref{eq:prelim-phase-robin} reduces the construction to extending the traces $-\partial_\nu\phi$.
It suffices to find a positive $C^{1,\beta}$ profile $\ell_{\mathrm{sh}}(r,t)$ on a closed shell containing all the graphs in its interior.
A radial cutoff in \eqref{eq:geo-pair-ambient}, supported inside the shell and equal to one on a smaller shell containing the graphs, then gives a bounded, uniformly positive axisymmetric extension.

\subsection{Nested families}\label{sec:nested-family}

In \eqref{eq:geo-trace} the only potentially singular factor is $y_c(t)^2/\tau$.
Since $0\le y_c(t)\le Kc\tau^m$ with $m=\min\{p,q\}$ by \eqref{eq:geo-est}, a single cutoff at scale $\tau^m$ preserves the traces on all the graphs.

\begin{lemma}\label{lem:scaled-cutoff}
Let $m\ge2$ be an integer, let $f(\tau,v)$ be smooth for $0\le\tau\le2$ with support in a fixed compact set in $v$, and set
\[
 H(s,\tau)=\tau^{2m-1}f(\tau,s/\tau^m)\quad(\tau>0),
 \qquad H(s,\tau)=0\quad(\tau\le0).
\]
Then $H\in C^{1,1-1/m}$ on bounded rectangles in $\mathbb R\times(-\infty,2)$.
\end{lemma}

\begin{proof}
Differentiation on the support gives
\[
 H_s=O(\tau^{m-1}),\quad H_\tau=O(\tau^{2m-2}),\quad
 H_{ss}=O(\tau^{-1}),\quad H_{s\tau}=O(\tau^{m-2}),\quad
 H_{\tau\tau}=O(\tau^{2m-3}).
\]
Together with $H=O(\tau^{2m-1})$, these bounds give a $C^1$ zero extension.
For $\beta=1-1/m$, the first and third bounds imply
\[
 |H_s(s+h,\tau)-H_s(s,\tau)|
 \le C\min\{\tau^{m-1},|h|\tau^{-1}\}
 \le C|h|^\beta .
\]
Boundedness of $H_{s\tau}$ and $H_{\tau\tau}$ gives Lipschitz continuity of $H_s$ in $\tau$ and of $H_\tau$ in both variables, also across $\tau=0$ by continuity.
Varying $s$ and $\tau$ successively gives the joint H\"older estimate.

The proof is complete.
\end{proof}

\begin{proposition}\label{prop:family}
Under the hypotheses of Proposition~\ref{prop:leaves} with $n=3$, let $m=\min\{p,q\}$ and $\beta=1-1/m$.
There exist $c_0>0$ and a bounded, uniformly positive axisymmetric profile $\ell\in C^{1,\beta}(\mathbb R^3;\mathbb R)$ such that
\[
 \partial_{\nu_c}U+\mathrm{i}\ell U=0
 \quad\text{on }\Gamma_c,\qquad 0\le c<c_0 .
\]
\end{proposition}

\begin{proof}
Decrease $c_0$ so that $Kc_0<1$ and choose $\chi\in C_c^\infty(\mathbb R)$ with $0\le\chi\le1$ and $\chi=1$ on $[-1,1]$.
Set
\begin{equation}\label{eq:fam-cutoff}
 H(s,\tau)=
 \begin{cases}
   \dfrac{s^2}{\tau}\chi(s/\tau^m),&\tau>0,\\
   0,&\tau\le0 .
 \end{cases}
 \qquad
 H(y_c(t),\tau)=\frac{y_c(t)^2}{\tau}\quad(0<\tau\le1).
\end{equation}
Lemma~\ref{lem:scaled-cutoff} with $f(\tau,v)=v^2\chi(v)$ gives $H\in C^{1,\beta}$.
Extend $A,Q$ smoothly as in Section~\ref{sec:geometry}.
Since $A(1,t)>0$, we may choose a shell $|r-1|\le\varepsilon<1/2$ on which $A$ is bounded away from zero.
On this shell set
\begin{equation}\label{eq:fam-ambient}
 \ell_{\mathrm{sh}}(r,t)
 =\frac{A(r,t)}{\sqrt{1+r^2Q(r,t)^2 H(r-1,1-t^2)}} .
\end{equation}
The denominator is bounded above and below by positive constants.
By \eqref{eq:fam-cutoff}, the $C^{1,\beta}$ profile in \eqref{eq:fam-ambient} has the required traces \eqref{eq:geo-trace} on every graph, including the sphere and, by continuity, both poles.
Decreasing $c_0$ places all graphs in a smaller shell, so the extension above applies.
\end{proof}

\subsection{Rotated families}\label{sec:rotated-family}

For $-1<t<1$ the radius $1+y_c^\times(t)$ determines $c$ by \eqref{eq:cross-y-flow}.
By \eqref{eq:cross-adm-M}, $(\partial_\vartheta c_\theta)^2=M(c_\theta)$, so the trace $\mathcal B(t,c;M(c))$ depends only on $r,t$ even at intersections.
The issue is to extend it across the poles.

\begin{proposition}\label{prop:cross-family-adm}
Under the hypotheses of Proposition~\ref{prop:cross-graphs}, let $\beta=1-1/p$.
For each sufficiently small $\varepsilon>0$, there exists a bounded, uniformly positive axisymmetric profile $\ell\in C^{1,\beta}(\mathbb R^3;\mathbb R)$ such that
\[
 \partial_\nu U+\mathrm{i}\ell U=0
 \quad\text{on }\mathbb S^2\text{ and on every }\Gamma^\times_\theta,
 \qquad \theta\in\mathbb R/\pi\mathbb Z .
\]
\end{proposition}

\begin{proof}
Choose $\chi\in C_c^\infty((\varepsilon/2,4\varepsilon))$ with $0\le\chi\le1$ and $\chi=1$ on $[\varepsilon,3\varepsilon]$.
For each $t\in[-1,1]$, define $\Upsilon$ by
\[
 \Upsilon(t,W(t,c))=\chi(c)\mathcal R(t,c;M(c)),
 \qquad \varepsilon/2<c<4\varepsilon,
\]
and extend it by zero outside the image interval $(W(t,\varepsilon/2),W(t,4\varepsilon))$.
By \eqref{eq:cross-W-dependence}, $W_c$ is bounded away from zero, so the inverse is smooth up to $t=\pm1$.
The cutoff makes the extension smooth with compact support in $[-1,1]\times(0,\infty)$.
Since $|M(c)|\le 12\varepsilon^2$ on the interval, Lemma~\ref{lem:cross-trace} gives $\|\Upsilon\|_\infty\le C\varepsilon^2$.

For $-1<t<1$ define
\begin{equation}\label{eq:cross-adm-family-ext}
 H(s,t)=\frac{\psi(t)^2}{\tau\xi^2}\Upsilon(t,s/\psi(t)),\qquad
 \ell_{\mathrm{sh}}(1+s,t)=\delta b(t)+sA_1(t,0)+H(s,t),
\end{equation}
and set $H(s,t)=0$ for $|t|\ge1$.
On each rotated graph away from the poles, $s/\psi=W(t,c_\theta)$ with $c_\theta\in[\varepsilon,3\varepsilon]$.
By \eqref{eq:cross-adm-split}, $\chi(c_\theta)=1$ and $H(0,t)=0$ give
\begin{equation}\label{eq:cross-adm-family-interpolation}
 \ell_{\mathrm{sh}}(1+y^\times_{c_\theta}(t),t)
  =\mathcal B\bigl(t,c_\theta;M(c_\theta)\bigr),\qquad
 \ell_{\mathrm{sh}}(1,t)=\delta b(t).
\end{equation}

Near the south pole, \eqref{eq:cross-psi} gives, with $\upsilon=1+t$,
\[
 H(s,t)=\upsilon^{2p-1}\frac{E_-(t)^2}{(2-\upsilon)^3}
 \Upsilon\!\left(t,\frac{s/\upsilon^p}{E_-(t)}\right).
\]
Since $E_-$ is smooth and positive and $\Upsilon$ has compact support, Lemma~\ref{lem:scaled-cutoff} with $m=p$ gives a $C^{1,\beta}$ extension by zero.
Near the north pole, put $\xi=1-t$.
Differentiating \eqref{eq:cross-adm-family-ext} and using \eqref{eq:cross-psi} gives
\[
 H_s=O(\psi\xi^{-3}),\quad H_{ss}=O(\xi^{-3}),\quad
 H_t=O(\psi^2\xi^{-5}),\quad
 H_{st}=O(\psi\xi^{-5}),\quad H_{tt}=O(\psi^2\xi^{-7}).
\]
Flatness of $\psi$ gives a $C^1$ extension by zero with bounded $H_{st}$ and $H_{tt}$.
Interpolation of the bounds for $H_s$ and $H_{ss}$ gives a radial $\beta$-H\"older estimate for $H_s$ with bounded factor $\psi^{1-\beta}\xi^{-3}$.
Consequently \eqref{eq:cross-adm-family-ext} is $C^{1,\beta}$ at both poles, where \eqref{eq:cross-adm-family-interpolation} holds by continuity.
Since $\delta\min b>0$ and $H=O(\varepsilon^2)$, we can first choose the shell thin enough and then $\varepsilon$ small enough to ensure positivity and enclose all graphs in its interior.
The radial cutoff described at the start of this section preserves axial symmetry.
\end{proof}

\subsection{Proof of Theorem~\ref{thm:family}}\label{sec:family-proof}

\begin{proof}
For the nested family, Proposition~\ref{prop:plane} gives $(p,q)=(4,16)$ for a plane wave.
For a point source and any prescribed $0<\alpha<1$, choose an integer $m\ge7$ with $1-1/m\ge\alpha$ and use Proposition~\ref{prop:source} with $(p,q)=(7m,m)$.
Proposition~\ref{prop:family} gives one scaled impedance $\mathrm{i}\ell$ with exponent $\beta=1-1/\min\{p,q\}$, hence $3/4$ for a plane wave and at least $\alpha$ for a point source.
Its bounded $\beta$-H\"older gradient is also $\alpha$-H\"older for $\alpha\le\beta$.
By Proposition~\ref{prop:leaves}, the strictly convex obstacles $\Sigma_c=\mathbf{x}_*+a\widehat\Sigma_c$ form a smooth family with $\Sigma_{c_1}\subsetneq\Sigma_{c_2}$ for $c_1<c_2$.
Their radii converge to $a$ in every $C^j$ norm as $c\downarrow0$ by \eqref{eq:geo-est}.

For the rotated family, Lemma~\ref{lem:cross-reference} gives $p=6$ for either incident field.
By Proposition~\ref{prop:cross-graphs}(ii) and \eqref{eq:cross-rotation-equivariance}, the strictly convex obstacles $\Sigma^\times_\theta=\mathbf{x}_*+a\widehat\Sigma_{R^\times_\theta}$ form a smooth family of rotations with no two distinct members nested.
Proposition~\ref{prop:cross-family-adm} supplies one axisymmetric $C^{1,5/6}$ coefficient $\mathrm{i}\ell$ for all rotations and the reference sphere.

For each family the scaling \eqref{eq:end-physical} gives a single impedance of the asserted regularity, and \eqref{eq:end-far-field-scale} and \eqref{eq:end-flux} give \eqref{eq:main-family}.
For the rotations one may take $0\le\theta<\pi$ to parametrize the family on a half-open interval.
The distance bound \eqref{eq:end-source-distance} is uniform over the family in the point-source case.
\end{proof}

\subsection{Sharp regularity of the common impedance}\label{sec:family-sharpness}

For the fixed fields and families in Propositions~\ref{prop:family} and~\ref{prop:cross-family-adm}, three boundaries already force the stated upper bounds on the H\"older exponent.

\begin{proposition}\label{prop:sharp}
Let $0<\gamma\le1$ and fix the reference field $U$ in each of the following constructions.
Suppose that a real profile $\widetilde\ell$ is $C^{1,\gamma}$ in a neighbourhood of the indicated pole and that
\[
 \partial_\nu U+\mathrm{i}\widetilde\ell U=0
\]
on the portions of all three boundaries in that neighbourhood.
\begin{enumerate}
\item[(i)] In Proposition~\ref{prop:family}, take the unit sphere and $\Gamma_{c_1},\Gamma_{c_2}$ with $0<c_1<c_2<c_0$.
At any pole where the height vanishes to order $m=\min\{p,q\}$ in $t$, one has $\gamma\le1-1/m$.
\item[(ii)] In Proposition~\ref{prop:cross-family-adm}, take any three distinct rotations modulo $\pi$.
At the south pole one has $\gamma\le1-1/p$.
\end{enumerate}
\end{proposition}

\begin{proof}
Along a ray near the pole meeting the three boundaries at distinct radii, write
\[
 1+s_1<1+s_2<1+s_3,\qquad
 B_j=\widetilde\ell((1+s_j)\omega),\quad j=1,2,3 .
\]
Both radial intervals lie in the given neighbourhood.
Each secant slope averages the radial derivative of $\widetilde\ell$ on one interval, so
\begin{equation}\label{eq:fam-taylor}
 \left|\frac{B_3-B_2}{s_3-s_2}-\frac{B_2-B_1}{s_2-s_1}\right|
 \le C(s_3-s_1)^\gamma .
\end{equation}
This estimate requires no symmetry of $\widetilde\ell$.

Approach the pole $t_*$ along a fixed meridian and put $\upsilon=1-t_*t$, so $\tau=\upsilon(2-\upsilon)$.
In (i) set $m=\min\{p,q\}$ and in (ii) set $m=p$.
In both cases we can arrange that
\begin{equation}\label{eq:fam-leading-two}
 \frac{s_j}{\upsilon^m}\longrightarrow\kappa_j,\qquad
 \kappa_1<\kappa_2<\kappa_3 .
\end{equation}
Indeed, in (i) any meridian works, with $\kappa_1=0$ and $\kappa_{j+1}=w_{c_j}(0)$ for $j=1,2$ by \eqref{eq:geo-polar-height}.
In (ii) avoid the finitely many azimuths where two parameters in \eqref{eq:cross-rotation} coincide and order them as $c_1<c_2<c_3$.
Then $\kappa_j=c_j$ by \eqref{eq:cross-c-normalization}.

Write $N_j$ for the normalizing factor on the $j$th graph.
In (i), $Q(1,t_*)^2=4m^2$ by \eqref{eq:geo-A}.
In (ii), $Q^\times(-1,0)=4p$ by \eqref{eq:cross-flat-hyp} and \eqref{eq:cross-factor}, while $\psi/\upsilon^p\to1$ and $W_c(-1,c)=1$.
Thus \eqref{eq:geo-trace} and \eqref{eq:cross-adm-trace}, respectively, give
\[
 \lim_{\upsilon\downarrow0}\frac{N_j^2-1}{\upsilon^{2m-1}}
 =\begin{cases}
  2m^2\kappa_j^2,&\text{in (i)},\\
  2p^2\kappa_j^2+\tfrac12 M(\kappa_j),&\text{in (ii)}.
 \end{cases}
\]

At the pole in question $F_t(1,t_*)\ne0$, so $A$ is smooth there.
Expanding $B_j=A(1+s_j,t)/N_j$ and using $s_j^2=O(\upsilon^{2m})$ gives
\begin{equation}\label{eq:cross-adm-sharp-trace}
 \begin{aligned}
 B_j&=A(1,t)+s_j A_r(1,t)+\upsilon^{2m-1}\mathcal P(\kappa_j)
       +o(\upsilon^{2m-1}),\\
 \mathcal P(x)&=-\delta b(t_*)\begin{cases}
  m^2x^2,&\text{in (i)},\\
  p^2x^2+\tfrac14 M(x),&\text{in (ii)}.
 \end{cases}
 \end{aligned}
\end{equation}
By \eqref{eq:cross-adm-M}, the quadratic coefficient in \eqref{eq:cross-adm-sharp-trace} is $-\delta b(t_*)m^2$ in (i) and $-\delta b(-1)(p^2-1)$ in (ii), both nonzero.
The affine terms cancel in the difference of slopes, so \eqref{eq:fam-leading-two} yields
\begin{equation}\label{eq:fam-forced}
 \lim_{\upsilon\downarrow0}\upsilon^{1-m}
 \left(\frac{B_3-B_2}{s_3-s_2}-\frac{B_2-B_1}{s_2-s_1}\right)
 =\tfrac12\mathcal P''(0)(\kappa_3-\kappa_1)\ne0 .
\end{equation}
Since $s_3-s_1=O(\upsilon^m)$, comparing \eqref{eq:fam-forced} with \eqref{eq:fam-taylor} forces $m\gamma\le m-1$.
\end{proof}

For the nested family in Remark~\ref{rem:family-configurations}(i), the optimal exponent is $3/4$ for a plane wave and $1-1/m$ for a point source with $(p,q)=(7m,m)$.
Increasing $m$ changes both the reference field and the family.
For the rotated family in Remark~\ref{rem:family-configurations}(ii), we chose $p=6$, so the optimal exponent is $5/6$ for either incident field.

These bounds concern the specific reference fields and families above.
Our arguments leave open the following question for a fixed incident plane wave in three dimensions.
Can a sequence of distinct smooth strictly convex obstacles converge in Hausdorff distance to a smooth strictly convex limit and produce the same nonzero far-field pattern?
Here all the obstacles must share one bounded smooth purely imaginary spatial impedance $\eta$ with $\inf_{\mathbb R^3}\Im\eta>0$.

\subsection{An axisymmetric far-field pattern}\label{sec:axisymmetric-pattern}

Theorem~\ref{thm:real-impedance-hull}(ii) distinguishes convex polyhedra from one another.
For the rotated family, the pattern itself excludes all polyhedral obstacles in the two impedance classes considered above.

\begin{corollary}\label{cor:axisymmetric-pattern}
Fix $k>0$ and an incident plane wave with direction $\mathbf{p}\in\mathbb S^2$.
There exist a nonzero far-field pattern and a bounded purely imaginary spatial impedance $\eta\in C^{1,5/6}(\mathbb R^3;\mathbb C)$ with $\inf_{\mathbb R^3}\Im\eta>0$, both invariant under all rotations about $\mathbb R\mathbf{p}$, with the following properties.
\begin{enumerate}
\item[(i)] A ball centred at the origin and a family of pairwise distinct smooth strictly convex obstacles produce this pattern with the same $\eta$.
The family consists of all rotations of one obstacle about $\mathbb R\mathbf{p}$, parametrized by the angle modulo $\pi$.
No member of the family is invariant under all rotations about this axis.
\item[(ii)] No general polyhedral obstacle in $\mathbb R^3$ produces this pattern for the same incident plane wave with any impedance satisfying the assumptions of Theorem~\ref{thm:single-far-field} or Theorem~\ref{thm:real-impedance-hull}, even if the impedance is chosen independently.
\end{enumerate}
\end{corollary}

\begin{proof}
Take the rotated family of Remark~\ref{rem:family-configurations}(ii) with $\mathbf{x}_*=0$ and $e_3=-\mathbf{p}$.
By Proposition~\ref{prop:cross-family-adm} and \eqref{eq:end-physical}, the ball and the whole family share one axisymmetric impedance.
The rotations give distinct graphs modulo $\pi$ by Proposition~\ref{prop:cross-graphs}(ii).
Since every rotation $\mathsf R_\theta$ about $\mathbb R\mathbf{p}$ fixes the ball, its impedance and the incident wave, uniqueness for the ball gives $u_\infty(\mathsf R_\theta\hat{\mathbf{x}})=u_\infty(\hat{\mathbf{x}})$.
The pattern is nonzero by \eqref{eq:end-flux}.

Suppose that a polyhedral obstacle $\Sigma$ with a boundary impedance $\eta'$ as in part~(ii) also produces this pattern.
The change of variables $\mathbf{x}\mapsto\mathsf R_{-\theta}\mathbf{x}$ preserves the equation, the incident plane wave and the radiation condition.
Thus $(\mathsf R_\theta\Sigma,\eta'\circ\mathsf R_{-\theta})$, with the boundary sides rotated accordingly, has pattern $u_\infty(\mathsf R_{-\theta}\hat{\mathbf{x}})=u_\infty(\hat{\mathbf{x}})$.
Theorem~\ref{thm:single-far-field} gives $\mathsf R_\theta\Sigma=\Sigma$ in the piecewise constant case, while Theorem~\ref{thm:real-impedance-hull}(i) gives equality of the convex hulls in the purely imaginary case.
In either case,
\[
 \mathsf R_\theta\operatorname{conv}(\Sigma)=\operatorname{conv}(\Sigma)
 \qquad(\theta\in\mathbb R).
\]
Each such rotation permutes the finitely many vertices of the convex hull.
A vertex off the axis would have a whole circle of distinct images, so every vertex lies on the axis.
This is impossible since $\Sigma$ contains a polytope of dimension at least two by \eqref{eq:polyhedral-obstacle}.
\end{proof}

\section{Geometric restrictions on nonuniqueness}\label{sec:obstructions}

Corollary~\ref{cor:axisymmetric-pattern}(ii) excludes polyhedral obstacles in two impedance classes for one particular pattern.
We now ask when two smooth obstacles can be distinguished even if their boundary impedances are chosen independently.
In the next two subsections we fix $k$ and $u^i$ as in Theorem~\ref{thm:geometry} and use the notation of Section~\ref{sec:common-exterior}.
Section~\ref{sec:polygonal-compatibility} returns to a fixed planar field.

\subsection{Obstacles with at most countably many common points}

For separated obstacles and an incident plane wave, joining the two scattered fields rules out equality of the far-field patterns~\cite{kress2007uniqueness}.
For Theorem~\ref{thm:geometry}(i), we must show that the common exterior is connected and that the contact set is removable for the resulting field.

\begin{lemma}\label{lem:common-exterior}
Let $\Sigma,\Sigma'\subset\mathbb R^3$ be bounded smooth obstacles with connected exteriors $\mathbf{G},\mathbf{G}'$.
If $\Sigma\cap\Sigma'$ is at most countable, then $\mathbf{G}\cap\mathbf{G}'$ is connected.
\end{lemma}

\begin{proof}
Put $E=\Sigma\cap\Sigma'$.
The connected open sets $\mathbf{G}$ and $\mathbf{G}'$ meet outside a large ball, and their union is $\mathbb R^3\setminus E$.
We show that this union is simply connected (see~\cite[Section~1.2, Exercise~3]{hatcher2002algebraic} for finite $E$).
Since $E$ is closed, every loop in its complement is homotopic there to a sufficiently close polygonal approximation.
The affine span of any edge of the polygon and any point of $E$ has dimension at most two.
Choose a point outside the union of these at most countably many affine subspaces.
The triangles joining the chosen point to the edges avoid $E$ and contract the polygonal loop.

Thus $H_1(\mathbf{G}\cup\mathbf{G}';\mathbb Z)=0$.
Since each exterior is connected, the reduced Mayer--Vietoris sequence~\cite[Section~2.2, pp.~149--150]{hatcher2002algebraic} gives $\widetilde H_0(\mathbf{G}\cap\mathbf{G}';\mathbb Z)=0$, proving the claim.
\end{proof}

\begin{proof}[Proof of Theorem~\ref{thm:geometry}(i)]
Suppose that $E=\Sigma\cap\Sigma'$ is at most countable and $u_\infty=u'_\infty$.
By Lemma~\ref{lem:common-exterior}, the common exterior is connected.
Thus \eqref{eq:pair-rellich} allows us to define a single radiating field $w$ by $w=u^s$ in $\mathbf{G}$ and $w=(u')^s$ in $\mathbf{G}'$, with
\begin{equation}\label{eq:obs-rellich}
 (\Delta+k^2)w=0\qquad\text{in }\mathbf{G}\cup\mathbf{G}'=\mathbb R^3\setminus E .
\end{equation}
For a point source the scattered fields are regular at $\mathbf{z}$, so \eqref{eq:obs-rellich} holds there as well.

Put $g=\nabla w$ off $E$.
The exterior $H^1$ bounds for $u^s$ and $(u')^s$ on bounded sets give $w,g\in L^2_{\rm loc}(\mathbb R^3)$.
Consequently $\nabla w-g$ and $\operatorname{div}g+k^2w$ are $H^{-1}_{\rm loc}$ distributions supported on $E$.
Both vanish by localization, since a countable set in $\mathbb R^3$ supports no nonzero $H^{-1}$ distribution~\cite[Corollary~2.16]{hewett2017maximal}.
Thus $w$ is an entire radiating Helmholtz solution.
Green's identity gives zero imaginary flux across every sphere, so $w=0$ by~\cite[Lemmas~2.5--2.8]{chandler2012numerical}.
This contradicts \eqref{eq:end-flux} for $\Sigma$.

For strictly convex obstacles, the open segment between any two distinct points of $\Sigma\cap\Sigma'$ lies in $\operatorname{int}\Sigma\cap\operatorname{int}\Sigma'$.
Disjoint interiors would therefore leave at most one common point, which the first assertion excludes.
\end{proof}

\subsection{Overlapping obstacles}\label{sec:overlap}

Transverse intersection alone is compatible with a common pattern by Remark~\ref{rem:pair-configurations}(ii).
We give two local geometric conditions that force the patterns to differ.
Let $\Sigma,\Sigma'\subset\mathbb R^3$ be bounded smooth obstacles with connected exteriors and let their boundary impedances satisfy
\[
 \eta\in L^\infty(\partial\Sigma;\mathbb C),\qquad
 \eta'\in L^\infty(\partial\Sigma';\mathbb C)
\]
with $\Im\eta>0$ and $\Im\eta'>0$ almost everywhere on the respective boundaries.
A nonempty relatively open patch $\Gamma\subset\partial\Sigma$ is \emph{exposed} if $\Gamma\subset\mathbf{G}'\cap\partial\mathbf{G}_\infty$.
Suppose $\Gamma$ lies in a connected relatively open part $C$ of a real analytic surface $\mathcal S$ in $\mathbf{G}'$, avoiding the point source if present.
Let $\nu_{\mathcal S}$ be an analytic unit normal on $C$ and let $\nu$ point out of $\Sigma$.

If the patterns agree and $\Re\eta=0$ almost everywhere on a measurable subset of $\Gamma$ of positive surface measure, then
\begin{equation}\label{eq:obs-patch}
 \begin{aligned}
  \partial_\nu u'+\eta u'&=0 &&\text{a.e. on }\Gamma,\\
  \partial_{\nu_{\mathcal S}}|u'|^2&=0 &&\text{everywhere on }C .
 \end{aligned}
\end{equation}
Indeed, near any point of $\Gamma$ the local exterior side of $\partial\Sigma$ is connected and meets $\mathbf{G}_\infty$, hence lies in it.
By \eqref{eq:pair-rellich}, the classical traces of $u'$ agree with the weak Cauchy data of $u$ from this side, giving the first identity.
Since $\nu=\pm\nu_{\mathcal S}$ on $\Gamma$, \eqref{eq:common-intensity} gives the second identity almost everywhere on the specified subset.
Its left side is real analytic on $C$.
In an analytic coordinate rectangle where its zero set has positive area, Fubini's theorem gives a set of first coordinates of positive measure for which the vertical sections of the zero set have positive length.
The one-variable identity theorem first gives vanishing on those vertical segments and then on every horizontal segment.
Analytic continuation gives the identity throughout $C$ without extending $\eta$.

\subsubsection{An incident point source}

\begin{proposition}\label{prop:obs-sphere}
Let $u^i=\Phi(\cdot,\mathbf{z})$ and let $\mathcal S$ be a sphere through $\mathbf{z}$.
Suppose that a connected component of $(\mathcal S\cap\mathbf{G}')\setminus\{\mathbf{z}\}$ contains an exposed patch $\Gamma$ of $\partial\Sigma$ and has $\mathbf{z}$ in its closure.
If $\Re\eta=0$ almost everywhere on a subset of $\Gamma$ of positive surface measure, then $u_\infty\not\equiv u'_\infty$ on $\mathbb S^2$.
\end{proposition}

\begin{proof}
Suppose the far-field patterns coincide.
Write $\mathcal S=\partial B_a(\mathbf{x}_*)$ and $\nu_{\mathcal S}=(\mathbf{x}-\mathbf{x}_*)/a$.
By \eqref{eq:obs-patch}, we have $\partial_{\nu_{\mathcal S}}|u'|^2=0$ throughout the component containing $\Gamma$.

Let $\mathbf{x}\to\mathbf{z}$ within this component and put $\rho=|\mathbf{x}-\mathbf{z}|$.
Since $\mathbf{x}$ and $\mathbf{z}$ lie on the same sphere,
\[
 \partial_{\nu_{\mathcal S}}\rho
 =\frac{(\mathbf{x}-\mathbf{z})\cdot(\mathbf{x}-\mathbf{x}_*)}{a\rho}
 =\frac{\rho}{2a},\qquad
 \partial_{\nu_{\mathcal S}}|\Phi(\mathbf{x},\mathbf{z})|^2
 =-\frac{1}{16\pi^2a\rho^2}.
\]
Since $\partial_{\nu_{\mathcal S}}\Phi=O(\rho^{-1})$ and $(u')^s$ is smooth near $\mathbf{z}$, all remaining terms in $\partial_{\nu_{\mathcal S}}|\Phi+(u')^s|^2$ are $O(\rho^{-1})$.
They cannot cancel the term of order $\rho^{-2}$, a contradiction.
\end{proof}

\subsubsection{An incident plane wave}

For a plane wave we use \eqref{eq:obs-patch} on a paraboloid extending to infinity.
The phase argument of Lemma~\ref{lem:intensity-plane} still applies along each meridian, where the normal varies.
Choose coordinates with $e_3=\mathbf{p}$ and write $\mathbf{x}'=(x_1,x_2)$.
For $a>0$, define the paraboloid $\mathcal S$ and its upward unit normal $\nu_{\mathcal S}$ by
\begin{equation}\label{eq:obs-paraboloid}
 \mathcal S=\left\{\mathbf{x}:x_3=a-\frac{|\mathbf{x}'|^2}{2a}\right\},
 \qquad
 \nu_{\mathcal S}=\frac{(x_1,x_2,a)}{\sqrt{a^2+|\mathbf{x}'|^2}} .
\end{equation}
Write $\nu_{\mathcal S,3}=\nu_{\mathcal S}\cdot e_3$.

\begin{lemma}\label{lem:obs-meridian}
Let $w$ be a radiating solution of $(\Delta+k^2)w=0$ outside $\overline B_{r_0}$.
On $\mathcal S$ consider the meridian $\mathbf{x}(s)=a(s,0,1-s^2/2)$.
Suppose that for some $s_0>0$ and all $s>s_0$,
\[
 |\mathbf{x}(s)|>r_0,\qquad
 \partial_{\nu_{\mathcal S}}|\mathrm{e}^{\mathrm{i}kx_3}+w|^2=0
 \quad\text{at }\mathbf{x}(s).
\]
Then
\[
 \partial_{\nu_{\mathcal S}}w=\mathrm{i}k\nu_{\mathcal S,3}w
 \quad\text{at }\mathbf{x}(s)\quad\text{for all }s>s_0.
\]
\end{lemma}

\begin{proof}
Set $r=|\mathbf{x}(s)|$ and $q=1/s$.
We claim that the normalized amplitude
\begin{equation}\label{eq:obs-plane-normalized}
 A(q)=\mathrm{e}^{-\mathrm{i}kr}
 \bigl(\partial_{\nu_{\mathcal S}}w-\mathrm{i}k\nu_{\mathcal S,3}w\bigr)(\mathbf{x}(s))
\end{equation}
has a convergent power series at $q=0$.

Use the exterior Green representation on a sphere $S$ enclosing $\overline B_{r_0}$~\cite[Theorem~2.21, (2.48)]{chandler2012numerical}.
For $\mathbf{x}(s)=q^{-2}\mathbf{b}(q)$ with $\mathbf{b}(q)=a(q,0,q^2-1/2)$ and $\rho=|\mathbf{x}(s)-\mathbf{y}|$, $\mathbf{y}\in S$, we have
\[
 \begin{aligned}
 \rho^{-1}&=\frac{q^2}{|\mathbf{b}(q)-q^2\mathbf{y}|},&
 \frac{\mathbf{x}(s)-\mathbf{y}}{\rho}&=\frac{\mathbf{b}(q)-q^2\mathbf{y}}{|\mathbf{b}(q)-q^2\mathbf{y}|},\\
 \rho-r&=\frac{-2\mathbf{b}(q)\cdot\mathbf{y}+q^2|\mathbf{y}|^2}
 {|\mathbf{b}(q)-q^2\mathbf{y}|+|\mathbf{b}(q)|},&
 \nu_{\mathcal S}&=\frac{(1,0,q)}{\sqrt{1+q^2}} .
 \end{aligned}
\]
For real $q$ the squared norms in these formulas are polynomials with value $a^2/4$ at zero.
Their positive square roots extend holomorphically to a common disk by compactness of $S$.
Thus the normalized kernel $\mathrm{e}^{\mathrm{i} k(\rho-r)}/(4\pi\rho)$ and the normalized first and mixed normal derivatives of $\Phi$ have power series converging uniformly in $\mathbf{y}$ on a smaller disk.
Termwise integration proves the claim.

Applying \eqref{eq:phase-estimate} with $\nu=\nu_{\mathcal S}$ at $\mathbf{x}(s)$ gives
\[
 \big|\Re\big(\mathrm{e}^{\mathrm{i}\Theta(s)}A(q)\big)\big|
 \le |w(\mathbf{x}(s))|\,|A(q)|,\qquad
 \Theta(s)=k(r-x_3)=ka\left(\sqrt{1+s^4/4}-1+s^2/2\right).
\]
Since $\Theta$ increases to infinity and $w(\mathbf{x}(s))\to0$, the two phase sequences in Lemma~\ref{lem:intensity-plane} rule out a first nonzero Taylor coefficient of $A$.
Indeed, after division by the corresponding power of $q$, the phases $0$ and $\pi/2$ modulo $2\pi$ force its real and imaginary parts to vanish.
Convergence gives $A=0$ near zero, and real analyticity extends the identity in \eqref{eq:obs-plane-normalized} with $A=0$ to $s>s_0$.

The proof is complete.
\end{proof}

\begin{proposition}\label{prop:obs-paraboloid}
Let $u^i=\mathrm{e}^{\mathrm{i}k\mathbf{p}\cdot\mathbf{x}}$ and let $\mathcal S$ be as in \eqref{eq:obs-paraboloid} with $e_3=\mathbf{p}$.
Suppose that an exposed patch $\Gamma$ of $\partial\Sigma$ lies in the unbounded component of $\mathcal S\cap\mathbf{G}'$ and that $\nu=\nu_{\mathcal S}$ on $\Gamma$.
If $\Re\eta=0$ almost everywhere on a subset of $\Gamma$ of positive surface measure, then $u_\infty\not\equiv u'_\infty$ on $\mathbb S^2$.
\end{proposition}

\begin{proof}
Suppose the patterns coincide.
Then \eqref{eq:obs-patch} gives $\partial_{\nu_{\mathcal S}}|u'|^2=0$ throughout the unbounded component.
Choose $r_0>a$ with $\Sigma'\subset B_{r_0}$.
The connected part of $\mathcal S$ outside $\overline B_{r_0}$ lies in this component.
Applying Lemma~\ref{lem:obs-meridian} to $(u')^s$ after rotating the horizontal axes and adding the incident wave gives
\[
 \partial_{\nu_{\mathcal S}}u'=\mathrm{i}k\nu_{\mathcal S,3}u'
 \qquad\text{on }\mathcal S\setminus\overline B_{r_0}.
\]
Real analyticity extends this identity to the entire component, in particular to $\Gamma$.
As $\nu=\nu_{\mathcal S}$ on $\Gamma$, the Robin condition in \eqref{eq:obs-patch} yields
\[
 \big(\mathrm{i}k\nu_{\mathcal S,3}+\eta\big)u'=0
 \qquad\text{a.e. on }\Gamma.
\]
Since $\nu_{\mathcal S,3}>0$ and $\Im\eta>0$ almost everywhere, $u'$ vanishes on $\Gamma$ by continuity.
The first-order identity also gives zero normal derivative there, contradicting Cauchy uniqueness and $|u'|\to1$ at infinity.
\end{proof}

\subsubsection{Proof of Theorem~\ref{thm:geometry}(ii)}

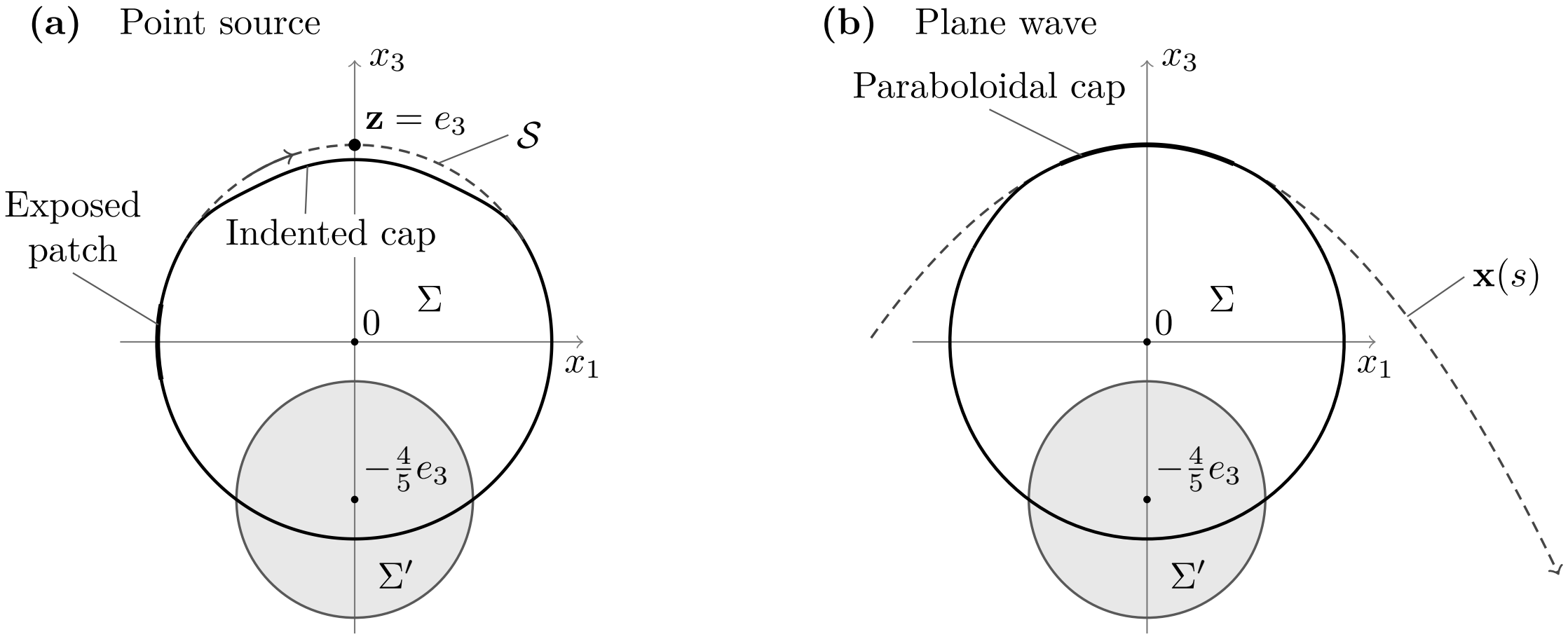
\begin{figure}[H]
\centering
\begin{tikzpicture}[
  x=1.86cm, y=1.86cm, font=\small,
  first boundary/.style={line width=.86pt, line join=round},
  second boundary/.style={draw=black!65, line width=.65pt},
  continuation/.style={draw=black!73, line width=.65pt,
    dash pattern=on 3pt off 1.9pt},
  coordinate axis/.style={->, draw=black!52, line width=.4pt},
  callout/.style={draw=black!64, line width=.42pt},
]
\path[use as bounding box] (-1.84,-1.51) rectangle (6.15,1.77);

% A schematic C^2 cutoff for the displayed perturbations.
\pgfmathdeclarefunction{overlapcutoff}{1}{%
  \pgfmathparse{max(0,min(1,#1))}%
  \pgfmathparse{(\pgfmathresult)^3*(10-15*(\pgfmathresult)+6*(\pgfmathresult)^2)}%
}

% The sections of $\Sigma'$ and the coordinate axes have the same scale.
\foreach \panelshift in {0,4.02}{
  \begin{scope}[shift={(\panelshift,0)}]
    \fill[black!9] (0,-.8) circle[radius=.6];
    \draw[coordinate axis] (-1.19,0) -- (1.16,0) node[below] {$x_1$};
    \draw[coordinate axis] (0,-1.48) -- (0,1.43) node[right] {$x_3$};
    \draw[second boundary] (0,-.8) circle[radius=.6];
    \fill (0,0) circle[radius=1pt] node[above right, inner sep=1.8pt] {$0$};
    \fill (0,-.8) circle[radius=1pt]
      node[above right, inner sep=2pt] {$-\tfrac{4}{5}e_3$};
    \node at (.38,.22) {$\Sigma$};
    \node at (.21,-1.18) {$\Sigma'$};
  \end{scope}
}

\node[anchor=west] at (-1.73,1.61) {\textbf{(a)}\quad Point source};
\pgfmathsetmacro{\inwardstart}{asin(.52)}
\draw[first boundary]
  plot[domain=0:360, samples=241, variable=\angle, smooth]
    (\angle:{1-.075*overlapcutoff((sin(\angle)-.52)/.44)}) -- cycle;
\draw[continuation] (\inwardstart:1)
  arc[start angle=\inwardstart, end angle={180-\inwardstart}, radius=1];
\draw[->, draw=black!73, line width=.65pt] (123:1)
  arc[start angle=123, end angle=108, radius=1];
\fill (0,1) circle[radius=1.65pt]
  node[above right, inner sep=2.6pt] {$\mathbf{z}=e_3$};
\draw[callout] (65:1) -- (.78,1.05) node[right, inner sep=2pt] {$\mathcal S$};
\draw[callout] (-.25,.65) -- (105:{1-.075});
\node[fill=white, inner sep=1.3pt] at (-.12,.54) {Indented cap};
\draw[line width=1.3pt] (169:1) arc[start angle=169, end angle=191, radius=1];
\draw[callout] (175:1) -- (-1.43,.35);
\node[anchor=south, align=center, inner sep=1pt] at (-1.43,.35)
  {Exposed\\patch};

\begin{scope}[shift={(4.02,0)}]
  \node[anchor=west] at (-1.73,1.61) {\textbf{(b)}\quad Plane wave};
  \draw[continuation]
    plot[domain=-1.40:-.44, samples=51, variable=\sx, smooth]
      (\sx,{1-.5*\sx*\sx});
  \draw[continuation, ->]
    plot[domain=.44:2.09, samples=81, variable=\sx, smooth]
      (\sx,{1-.5*\sx*\sx});

  % Away from the displayed cutoff, the section is the unit circle.
  \pgfmathsetmacro{\capangle}{acos(.88)}
  \draw[first boundary] ({180-\capangle}:1)
    arc[start angle={180-\capangle}, end angle={360+\capangle}, radius=1];
  \draw[first boundary]
    plot[domain=.88:-.88, samples=121, variable=\sx, smooth]
      (\sx,{sqrt(1-\sx*\sx)+overlapcutoff((.88-abs(\sx))/.44)
        *(1-.5*\sx*\sx-sqrt(1-\sx*\sx))});
  \draw[line width=1.3pt]
    plot[domain=-.44:.44, samples=41, variable=\sx, smooth]
      (\sx,{1-.5*\sx*\sx});
  \draw[callout] (-.33,{1-.5*.33*.33}) -- (-.80,1.18);
  \node[anchor=south, align=center, inner sep=1pt] at (-.80,1.18)
    {Paraboloidal cap};
  \draw[callout] (1.32,{1-.5*1.32*1.32}) -- (1.61,.33)
    node[right, inner sep=2pt] {$\mathbf{x}(s)$};
\end{scope}
\end{tikzpicture}
\caption{Meridional sections of the obstacles in Theorem~\ref{thm:geometry}(ii).
Shading indicates $\Sigma'$ and bold arcs mark the exposed patches of $\partial\Sigma$.
The dashed curves follow (a) the sphere towards the source $\mathbf{z}=e_3$ and (b) the paraboloid towards infinity.
The perturbations are schematic.}
\label{fig:overlap-constructions}
\end{figure}

For the configurations in Figure~\ref{fig:overlap-constructions}, we assume only the impedance conditions in Theorem~\ref{thm:geometry}(i) and require $\Re\eta=0$ almost everywhere on a subset of the indicated patch of positive surface measure.

\begin{proof}
In both constructions set $\Sigma'=\overline B_{3/5}(\mathbf{x}_*)$ with $\mathbf{x}_*=-4e_3/5$ and modify the closed unit ball only near $e_3$ to obtain $\Sigma$.
Then
\[
 \mathbf{x}_*\in\operatorname{int}\Sigma\cap\operatorname{int}\Sigma',\qquad
 0\in\operatorname{int}\Sigma\setminus\Sigma',\qquad
 -13e_3/10\in\operatorname{int}\Sigma'\setminus\Sigma ,
\]
so the interiors overlap and neither obstacle contains the other.
Once strict convexity of $\Sigma$ is established, $\Sigma\cup\Sigma'$ is star-shaped about $\mathbf{x}_*$.
Every point of the common exterior can then be joined to a large sphere along a ray from $\mathbf{x}_*$, so every open patch of $\partial\Sigma$ in $\mathbf{G}'$ is exposed.

For a point source, choose the origin so that $\mathbf{z}=e_3$ and move the cap inwards as in Figure~\ref{fig:overlap-constructions}(a) by setting
\[
 \partial\Sigma=\{(1-\varepsilon\chi(\omega\cdot e_3))\omega:\omega\in\mathbb S^2\},
\]
where $\chi$ is smooth on $[-1,1]$, $0\le\chi\le1$, $\chi=1$ near $1$ and $\operatorname{supp}\chi\subset(1/2,1]$.
As $\varepsilon\downarrow0$ the radius tends to one in $C^2(\mathbb S^2)$, so \eqref{eq:prelim-radial-convex} gives strict convexity for small $\varepsilon>0$.
The source lies outside both closed obstacles, and an equatorial patch remains on the unit sphere $\mathcal S$.
Since $|\mathbf{x}+4e_3/5|^2=41/25+(8/5)x_3$ on $\mathcal S$,
\[
 (\mathcal S\cap\mathbf{G}')\setminus\{\mathbf{z}\}
 =\{\mathbf{x}\in\mathcal S:x_3>-4/5\}\setminus\{e_3\}.
\]
This punctured cap is connected and its closure contains $\mathbf{z}$, so Proposition~\ref{prop:obs-sphere} applies.

For a plane wave, choose $e_3=\mathbf{p}$.
We replace a cap of the upper hemisphere by a patch of the paraboloid \eqref{eq:obs-paraboloid} with $a=1$, as in Figure~\ref{fig:overlap-constructions}(b).
Take a smooth radial cutoff $0\le\chi\le1$ on $\mathbb R^2$ equal to one on $B_1$ and zero outside $B_2$.
For $|\mathbf{x}'|\le1$, set
\[
 \begin{aligned}
 h_0(\mathbf{x}')&=\sqrt{1-|\mathbf{x}'|^2},\\
 h_\varepsilon(\mathbf{x}')&=h_0(\mathbf{x}')+\chi(\mathbf{x}'/\varepsilon)
 \big(1-\tfrac12|\mathbf{x}'|^2-h_0(\mathbf{x}')\big),\\
 \Sigma&=\{\mathbf{x}:|\mathbf{x}'|\le1,\ -h_0(\mathbf{x}')\le x_3\le h_\varepsilon(\mathbf{x}')\}.
 \end{aligned}
\]
The difference $1-\tfrac12|\mathbf{x}'|^2-h_0(\mathbf{x}')$ vanishes to fourth order at the origin.
On the support $|\mathbf{x}'|\le2\varepsilon$, each differentiation of the cutoff costs a factor $\varepsilon^{-1}$, so $\|h_\varepsilon-h_0\|_{C^2}=O(\varepsilon^2)$.
Since $\nabla^2 h_0\le-I$ for $|\mathbf{x}'|<1$, the upper graph remains strictly concave for small $\varepsilon$ and agrees with the sphere outside the cap.
Thus $\Sigma$ is smooth and strictly convex.

The paraboloid $\mathcal S$ lies entirely in $\mathbf{G}'$.
Indeed, if $|\mathbf{x}'|\le3/5$ on $\mathcal S$, then $x_3\ge41/50>-1/5=\max_{\mathbf{y}\in\Sigma'}y_3$.
For $|\mathbf{x}'|>3/5$, the distance to the axis already exceeds the radius of $\Sigma'$.
Thus the patch $|\mathbf{x}'|<\varepsilon$ on the upper graph is exposed and has outward normal $\nu_{\mathcal S}$.
Proposition~\ref{prop:obs-paraboloid} completes the proof.
\end{proof}

\subsection{Polygonal obstacles}\label{sec:polygonal-compatibility}

For Dirichlet and Neumann data, certain nonanalytic boundaries admit uniqueness results~\cite{honda2013analytic}.
For impedance data, a crease alone need not distinguish two obstacles by Corollary~\ref{cor:lipschitz-pair}.
For the planar field of Section~\ref{sec:geometry}, tangency at the vertices excludes every polygonal boundary in a thin annulus.

\begin{proposition}\label{prop:discussion-polygon-exclusion}
Let $n=2$ and let $U$ satisfy the hypotheses of Proposition~\ref{prop:leaves}.
There exists $\varepsilon>0$ such that the only critical points of $|U|^2$ in the closed annulus $1\le|\mathbf{X}|\le1+\varepsilon$ are the poles $\pm e$.
No nondegenerate bounded polygon with boundary in this annulus can satisfy the Robin condition for $U$, even with an independent essentially bounded purely imaginary impedance on each side.

For every sufficiently small $c>0$, the annulus contains both the unit circle and the smooth strictly convex curve $\Gamma_c$ in \eqref{eq:geo-graph}.
On both curves $U$ satisfies the Robin condition with the same scaled impedance $\mathrm{i}\ell_c$, where $\ell_c\in C^\infty(\mathbb R^2;\mathbb R)$ is bounded and uniformly positive.
\end{proposition}

\begin{proof}
Write $F=|U|^2$ as in Section~\ref{sec:geometry} and choose $0<\varepsilon<\varepsilon_0$ so that $F_t\ne0$ throughout the annulus.
Since $\nabla_{\mathbb S^1}t=e-t\omega$, a critical point must lie on one of the rays $t=\pm1$.
By \eqref{eq:geo-A}, $Q(1,-1)=2p$ and $Q(1,1)=-2q$, so $Q$ stays nonzero on both rays after decreasing $\varepsilon$.
Then \eqref{eq:geo-Q} gives $F_r=0$ there precisely at $r=1$.

Suppose a polygonal boundary in the annulus satisfies the stated Robin condition.
By \eqref{eq:common-intensity}, $\nabla F$ is tangent to each side almost everywhere.
Continuity on the closed annulus extends tangency to both endpoints, even on the unit circle.
At a vertex with nonparallel adjacent sides, $\nabla F$ is orthogonal to two independent normals and hence vanishes.
Every such vertex must therefore be one of the two poles.
A nondegenerate bounded polygon has at least three such vertices, a contradiction.

Finally, \eqref{eq:geo-est} places $\Gamma_c$ in the annulus for every sufficiently small $c>0$.
Proposition~\ref{prop:pair} supplies the common scaled impedance $\mathrm{i}\ell_c$ for the two curves.
\end{proof}

For the planar field of Lemma~\ref{lem:nested-reference}, the only possible vertices are the tangency points $\pm\mathbf{p}$.
This local argument for a fixed field leaves open uniqueness for general polygons with variable impedances.
In three dimensions Corollary~\ref{cor:axisymmetric-pattern}(ii) excludes polyhedral obstacles at any location for the two specified impedance classes.

\section{Numerical illustration of nonuniqueness}\label{sec:numerical}

We compare a localized deformation of the unit ball with a uniform expansion under the same incident plane wave and spatial impedance $\mathrm{i}\ell$.

\subsection{Construction of the obstacles and the common impedance}\label{sec:num-construction}

\begin{figure}[!tbp]
 \centering
 \includegraphics[width=\textwidth]{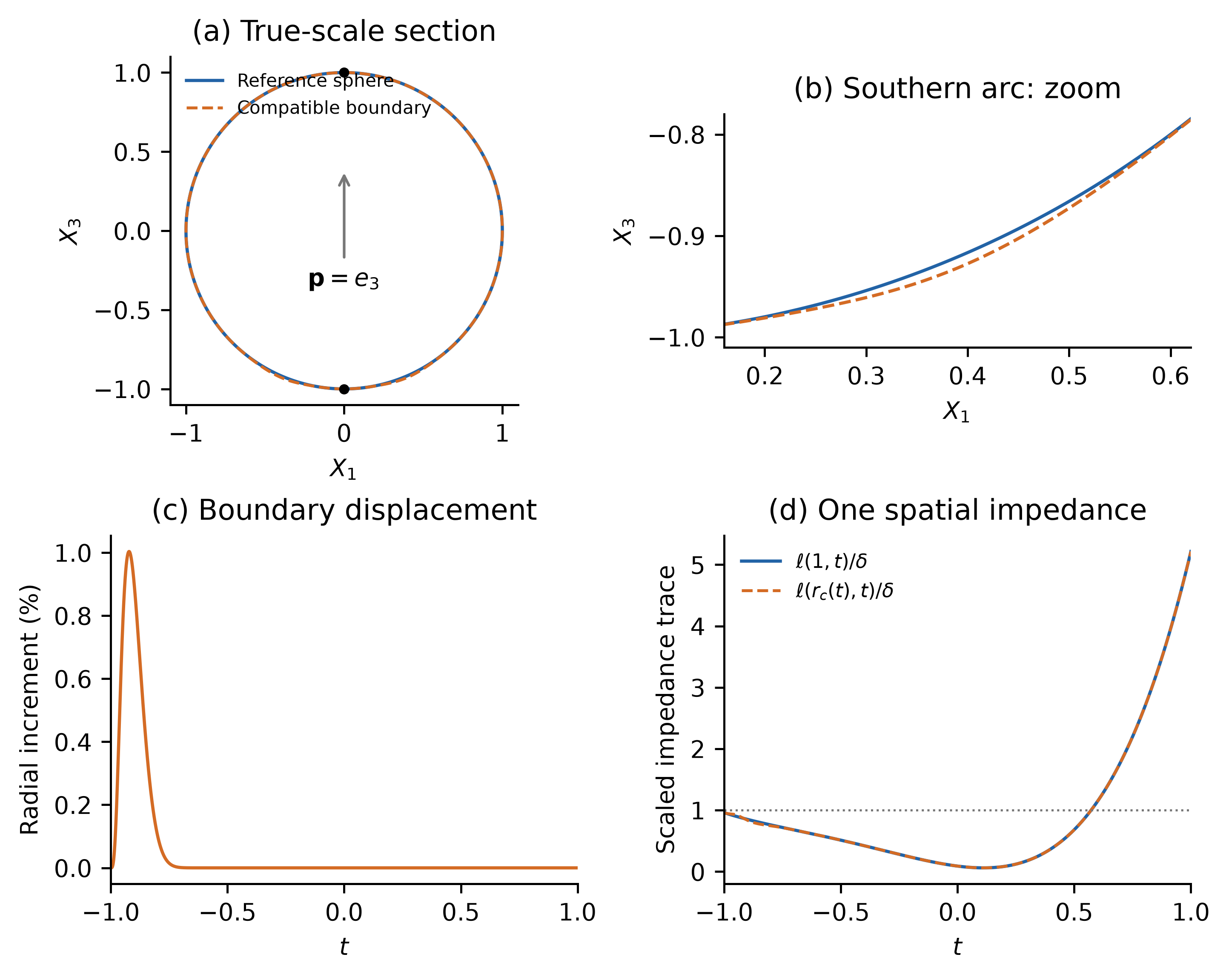}
 \caption{The unit ball and $\widehat\Sigma_c$.
 (a) Meridional section with the incident direction.
 (b) Detail near the south pole.
 (c) Radial displacement relative to the unit radius.
 (d) Traces of $\ell/\delta$ on both boundaries.}
 \label{fig:num-geometry}
\end{figure}

In the scaled variables of \eqref{eq:geo-scaling}, we take
\begin{equation}\label{eq:num-incidence}
 \delta=5\times10^{-4},\qquad \mathbf{p}=e_3,\qquad
 v_\delta(\mathbf{X})=\mathrm{e}^{\mathrm{i}\delta X_3}.
\end{equation}
By axial symmetry, the full complex far-field pattern depends only on the observation angle $\theta\in[0,\pi]$ measured from $e_3$.
Figure~\ref{fig:num-geometry} shows the nested pair from Section~\ref{sec:geometry}, the unit ball and $\widehat\Sigma_c$ of radius $1+y_c(t)$ with $t=\omega\cdot e_3$.
The concentric ball $\overline B_{1.0001}(0)$ serves as a control.

For the profile $b_\zeta$ in \eqref{eq:plane-profile}, we solve \eqref{eq:plane-exact-residual} using Legendre polynomials through degree $48$ and $108$ Gauss--Legendre nodes.
This gives $\zeta\approx(0.00244290338302,\,0.00323151600691)$ in the box \eqref{eq:plane-parameter-box}, with $|p-4|,|q-16|<3.6\times10^{-12}$.

Starting from $y_c(-0.918)=10^{-2}$, we integrate \eqref{eq:geo-ode} in both directions for $\log(y_c/[(1+t)^4(1-t)^{16}])$ with $t=\tanh x$, $|x|\le9$, and relative tolerance $2\times10^{-11}$.
We store $y_c$ separately since $1+y_c$ rounds to $1$ at the equator, where $c=y_c(0)\approx9.8913\times10^{-31}$.
The displacement is concentrated near the south pole, with
\begin{equation}\label{eq:num-geometry}
 \max_{t\ \mathrm{sampled}}y_c(t)\approx0.0100354,\qquad
 \frac{|\widehat\Sigma_c|-|\overline B_1(0)|}{|\overline B_1(0)|}
 \approx1.62249\times10^{-3}.
\end{equation}
The minimum sampled principal curvature is about $0.43148$.

We evaluate $K_c$ by five-point Gauss--Legendre quadrature in \eqref{eq:geo-Q} and \eqref{eq:geo-divided}.
Let $S(v)=(1+\exp(1/v-1/(1-v)))^{-1}$ for $0<v<1$, extended by $0$ for $v\le0$ and by $1$ for $v\ge1$.
With $g(v)=\delta/100+(v-\delta/100)S(100v/\delta-1)$, set
\begin{equation}\label{eq:num-extension}
 \ell(r,t)=\delta+S\left(\frac{0.04-|r-1|}{0.02}\right)
 \bigl[g\bigl(\delta b_\zeta(t)+(r-1)K_c(t)\bigr)-\delta\bigr].
\end{equation}
Thus $\ell\ge\delta/100$ everywhere, and both traces exceed $3\times10^{-5}$ at the sampled points, where the cutoffs leave them unchanged.

\subsection{Numerical solution of the forward problems}\label{sec:num-forward}

We solve the forward problems independently for the unit ball ($j=1$) and $\widehat\Sigma_c$ ($j=2$).
We approximate the scattered field and its far-field pattern by
\begin{equation}\label{eq:num-multipoles}
 U_N^{s,(j)}(r,t)=\sum_{n=0}^{N}a_n^{(j)}
       \frac{h_n^{(1)}(\delta r)}{h_n^{(1)}(\delta)}P_n(t),\qquad
 U_{\infty,N}^{(j)}(t)=\sum_{n=0}^{N}
       \frac{(-\mathrm{i})^{n+1}a_n^{(j)}}{\delta h_n^{(1)}(\delta)}P_n(t).
\end{equation}
Here $h_n^{(1)}$ is the outgoing spherical Hankel function, $P_n$ is the Legendre polynomial with $P_n(1)=1$, and $t=\cos\theta$ in the second line.
For $U_N^{(j)}=v_\delta+U_N^{s,(j)}$ we minimize the squared Robin residual at $3N+21$ Gauss--Legendre nodes with weights adjusted for surface area.
We monitor the relative far-field difference and the scaled boundary residuals
\begin{equation}\label{eq:num-errors}
 E_N=\frac{\|U_{\infty,N}^{(1)}-U_{\infty,N}^{(2)}\|_2}{\|U_{\infty,N}^{(1)}\|_2},
 \qquad
 \mathcal R_N^{(j)}=\delta^{-1}\max_{\mathbf X\in\mathcal T_j}
 \bigl|(\partial_{\nu_j}U_N^{(j)}+\mathrm{i}\ell U_N^{(j)})(\mathbf X)\bigr| .
\end{equation}
We evaluate the $L^2(\mathbb S^2)$ norms by Legendre orthogonality.
The scaling in \eqref{eq:end-far-field-scale} cancels in $E_N$.
The grid $\mathcal T_j$ combines $6001$ uniform samples in $t$ and $4001$ in polar angle, including both poles.

At degree $24$, recomputing the reference coefficients with $70$ digits changes them by less than $2.9\times10^{-14}$ in the relative maximum norm.
Tightening the integration tolerance tenfold changes the sampled displacements by less than $5.2\times10^{-13}$.

\begin{table}[!tbp]
 \centering
 \caption{Relative far-field difference and scaled boundary residuals \eqref{eq:num-errors} for the nested pair.
 Values of $E_N$ below $10^{-14}$ are grouped to account for roundoff.}
 \label{tab:num-convergence}
 \small
 \setlength{\tabcolsep}{4pt}
 \begin{tabular}{@{}rccc@{\qquad\quad}rccc@{}}
  \toprule
  $N$ & $E_N$ & $\mathcal R_N^{(1)}$ & $\mathcal R_N^{(2)}$ & $N$ & $E_N$ & $\mathcal R_N^{(1)}$ & $\mathcal R_N^{(2)}$\\
  \midrule
  2 & $5.48\times10^{-4}$ & $1.34$ & $1.34$ & 10 & $3.35\times10^{-14}$ & $2.66\times10^{-10}$ & $2.63\times10^{-10}$\\
  4 & $3.71\times10^{-8}$ & $6.31\times10^{-4}$ & $6.29\times10^{-4}$ & 12 & $<10^{-14}$ & $9.83\times10^{-14}$ & $9.60\times10^{-14}$\\
  6 & $6.81\times10^{-9}$ & $3.16\times10^{-5}$ & $3.14\times10^{-5}$ & 16 & $<10^{-14}$ & $1.16\times10^{-14}$ & $4.78\times10^{-14}$\\
  8 & $2.45\times10^{-12}$ & $1.15\times10^{-8}$ & $1.15\times10^{-8}$ & 32 & $<10^{-14}$ & $1.27\times10^{-14}$ & $1.29\times10^{-13}$\\
  \bottomrule
 \end{tabular}
\end{table}

\subsection{Comparison of the far-field patterns}\label{sec:num-comparison}

The displacement in \eqref{eq:num-geometry} reaches $1.00\%$ of the radius and increases the volume by $0.162\%$.
For every $N\ge12$ in Table~\ref{tab:num-convergence}, $E_N<10^{-14}$ and both scaled residuals are below $1.3\times10^{-13}$.
The reference pattern is nonzero, with $\|U_{\infty,32}^{(1)}\|_2\approx1.62475\times10^{-3}$.

\begin{figure}[!bp]
 \setlength{\captionindent}{0pt}
 \setlength{\abovecaptionskip}{8pt}
 \centering
 \includegraphics[width=\textwidth]{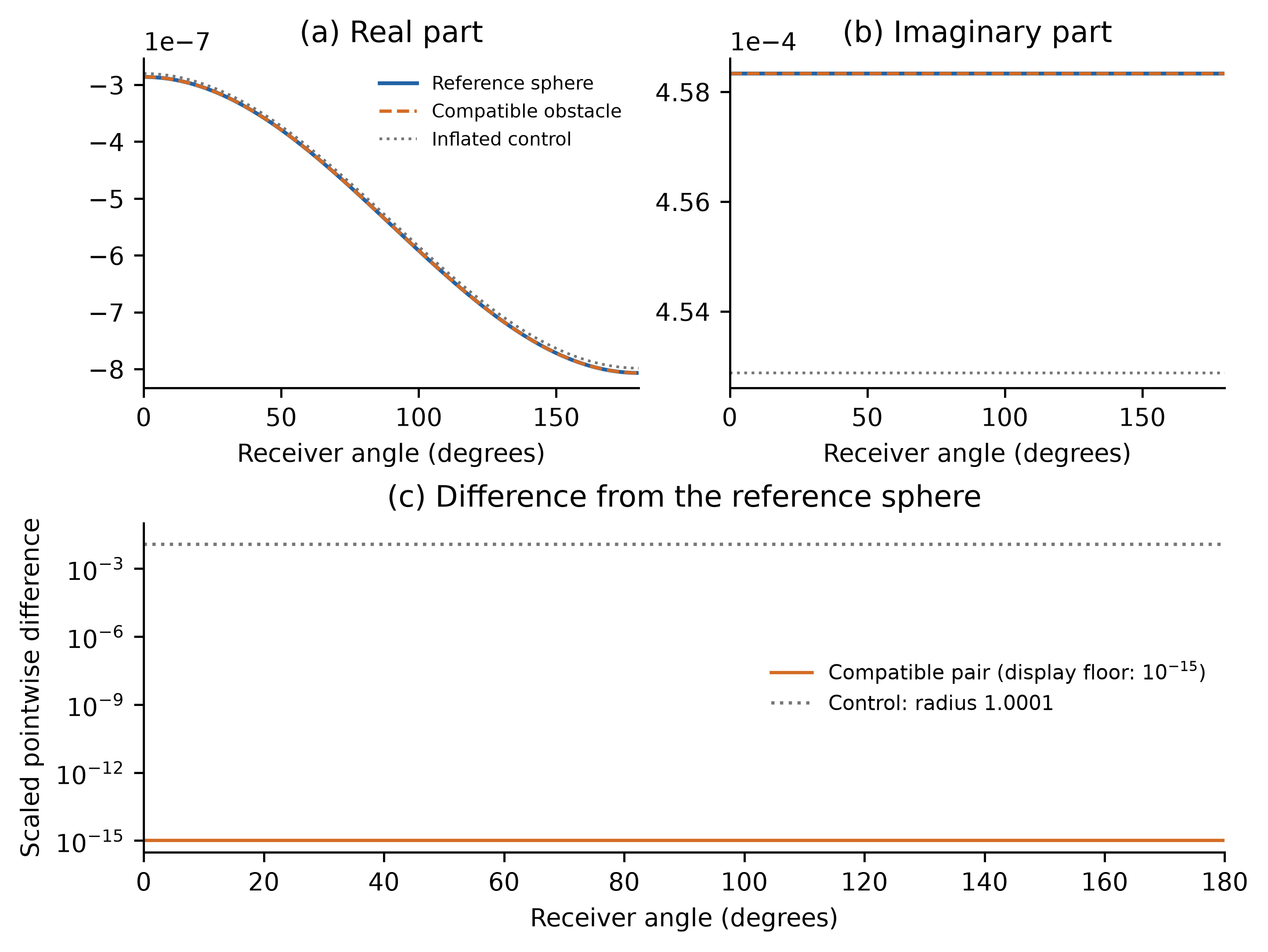}
 \caption{Far-field patterns for the fixed incident wave \eqref{eq:num-incidence} and impedance $\mathrm{i}\ell$ in \eqref{eq:num-extension}.
 (a,b) Real and imaginary parts for the nested pair ($N=32$) and the control ball ($N=96$).
 (c) Absolute differences from the unit ball pattern divided by its maximum modulus.
 For the nested pair all $721$ values lie below the plotting threshold $10^{-15}$.}
 \label{fig:num-far-field}
\end{figure}

A uniform radius increase of $0.01\%$ changes the far-field pattern by about $1.19\%$ in the relative $L^2$ norm (Figure~\ref{fig:num-far-field}).
This difference is stable at degrees $32$, $64$ and $96$ for the control ball with the unit ball solution fixed at $N=32$.
The control residual at degree $96$ is below $3.0\times10^{-11}$.

Theorem~\ref{thm:pair} gives exact equality for sufficiently small parameters.
For the particular values of $\delta$ and $c$ used here, the agreement is numerical.

\clearpage
\appendix

\section{Construction of the reference fields}\label{app:reference-fields}

We construct the fields required by Lemmas~\ref{lem:nested-reference} and~\ref{lem:cross-reference}.
We retain the scaling \eqref{eq:geo-scaling}, the sphere impedance $\mathrm{i}\delta b(t)$ in \eqref{eq:geo-sphere} and the notation $F=|U|^2$.
In the nested case $F_t(1,t)$ must be nonzero on $[-1,1]$.
For intersecting and rotated graphs it must have a simple zero at $t=1$, with $\phi_t(1,1)=0$.
Table~\ref{tab:reference-calibrations} records the resulting exponents.

\begin{table}[htbp]
 \centering
\caption{Pole exponents for the five reference fields.
 The nested cases use \eqref{eq:geo-A}.
 For a point source in the nested case, $m$ is an integer.
 In the last two rows $p$ is the exponent at $t=-1$, and \eqref{eq:cross-flat-hyp} specifies the behaviour at $t=1$.}
 \label{tab:reference-calibrations}
 \small
 \begin{tabular}{@{}lclc@{}}
  \toprule
  Incident field & Dimension & Exponents & Proposition\\
  \midrule
  \multicolumn{4}{@{}l}{\textit{Nested obstacles} (Lemma~\ref{lem:nested-reference})}\\
  Plane wave & $2$ & $(p,q)=(4,6)$ & \ref{prop:planar-calibration}\\
  Plane wave & $3$ & $(p,q)=(4,16)$ & \ref{prop:plane}\\
  Point source & $3$ & $(p,q)=(7m,m)$, $m\ge7$ & \ref{prop:source}\\
  \midrule
  \multicolumn{4}{@{}l}{\textit{Intersecting and rotated obstacles} (Lemma~\ref{lem:cross-reference})}\\
  Plane wave & $3$ & $p=6$ & \ref{prop:plane-flat}\\
  Point source & $3$ & $p=6$ & \ref{prop:source-flat}\\
  \bottomrule
 \end{tabular}
\end{table}

\subsection{Preliminary identities and boundary expansions}\label{sec:field}

\begin{lemma}\label{lem:pole-identity}
Let $n\in\{2,3\}$ and let $U(r,t)$ be smooth on a closed outer shell of the unit ball, with $t=\omega\cdot e$.
If $(\Delta+\delta^2)U=0$ in the shell and \eqref{eq:geo-sphere} holds with real $b$, then
\begin{equation}\label{eq:field-poles}
 F_{rr}(1,t)=2\delta^2\bigl(b(t)^2-1\bigr)F(1,t)+(n-1)t F_t(1,t),
 \qquad t\in\{-1,1\}.
\end{equation}
\end{lemma}

\begin{proof}
At $r=1$, \eqref{eq:geo-sphere} gives $F_r=0$ and $|U_r|^2=\delta^2 b(t)^2F$.
At $t=\pm1$ we have $\nabla_{\mathbb S^{n-1}}t=0$ and $\Delta_{\mathbb S^{n-1}}t=-(n-1)t$.
Evaluating $\Delta F=2(|\nabla U|^2-\delta^2 F)$ in polar coordinates at the poles gives \eqref{eq:field-poles}.
\end{proof}

Where $F_t$ is nonzero at the corresponding pole, \eqref{eq:geo-Q} and \eqref{eq:geo-A} therefore give
\begin{equation}\label{eq:geo-pole-admittance}
 \begin{aligned}
 \delta^2\bigl(b(-1)^2-1\bigr)F(1,-1)
   &=\bigl(p+\tfrac{n-1}{2}\bigr)F_t(1,-1),\\
 \delta^2\bigl(b(1)^2-1\bigr)F(1,1)
   &=-\bigl(q+\tfrac{n-1}{2}\bigr)F_t(1,1).
 \end{aligned}
\end{equation}
At a pole where $F_t=0$, \eqref{eq:field-poles} reduces to $F_{rr}=2\delta^2(b^2-1)F$.

\subsubsection{Single-layer potentials on the sphere}\label{sec:prelim-sphere-layer}

For $\delta\in\mathbb R$ and $\sigma\in L^2(\mathbb S^2)$ define the single-layer potential and its Dirichlet trace by
\begin{equation}
 S_\delta\sigma(\mathbf{X})=\int_{\mathbb S^2}
 \frac{\mathrm{e}^{\mathrm{i}\delta|\mathbf{X}-\mathbf{Y}|}}{4\pi|\mathbf{X}-\mathbf{Y}|}\sigma(\mathbf{Y})\,\mathrm{d}S_{\mathbf{Y}},
 \qquad V_\delta\sigma=(S_\delta\sigma)|_{r=1},
 \label{eq:field-layer}
\end{equation}
where $\mathrm{d}S_{\mathbf{Y}}$ denotes surface area measure.
For $\delta>0$ the potential solves the Helmholtz equation off the sphere, is outgoing and maps $L^2(\mathbb S^2)$ boundedly into $H^1(\{1<r<R\})$ for every $R>1$~\cite[Theorems~2.14--2.15]{chandler2012numerical}.
The jump relations~\cite[(2.41)]{chandler2012numerical} give $V_\delta$ by restriction of the kernel and, with the normal pointing out of the ball,
\begin{equation}\label{eq:field-radial-trace}
 (\partial_r S_\delta\sigma)|_{r=1^+}
 =(-\tfrac12 I+K'_\delta)\sigma ,
\end{equation}
where $K'_\delta$ has kernel $\mathrm{e}^{\mathrm{i}\delta d_{XY}}(\mathrm{i}\delta d_{XY}-1)/(8\pi d_{XY})$ for $d_{XY}=|\mathbf{X}-\mathbf{Y}|>0$.
This follows from $\mathbf{X}\cdot(\mathbf{X}-\mathbf{Y})=d_{XY}^2/2$ on the sphere.
The mapping and trace formulas also hold at $\delta=0$ and extend to $\delta<0$ by conjugation.

Let $Y_n$ be a spherical harmonic of degree $n$ and $\Pi_n$ the $L^2(\mathbb S^2)$ projection onto the eigenspace of $-\Delta_{\mathbb S^2}$ with eigenvalue $n(n+1)$.
For $j\ge0$ we use the spectral norm
\begin{equation}\label{eq:prelim-sphere-sobolev}
 \|f\|_{H^j(\mathbb S^2)}^2
 =\sum_{n=0}^{\infty}(1+n(n+1))^j\|\Pi_n f\|_{L^2(\mathbb S^2)}^2 .
\end{equation}

The static traces follow from the addition theorem and the Legendre generating function~\cite[(14.30.9), (18.12.11)]{nist2026digital}.
\begin{equation}\label{eq:field-static-modes}
 \begin{gathered}
 S_0Y_n(r,\omega)=\frac{r^{-n-1}}{2n+1}Y_n(\omega)\quad(r>1),
 \qquad V_0Y_n=\frac{1}{2n+1}Y_n,\\
 K'_0=-\tfrac12 V_0,\qquad
 (\partial_r S_0Y_n)|_{r=1^+}=-\frac{n+1}{2n+1}Y_n .
 \end{gathered}
\end{equation}

Set $t=\omega\cdot e_3$ for a unit vector $e_3$.
For polynomial Neumann data $g(t)$, expanding the decaying exterior harmonic solution $w$ in the modes $r^{-j-1}P_j(t)$ gives
\begin{equation}\label{eq:prelim-legendre-trace}
 w(1,t)=-Tg(t),\qquad TP_j=\frac{P_j}{j+1},\qquad P_j(1)=1,
\end{equation}
where $T$ acts linearly on polynomials.

The coefficients $V^{[n]}$ and $K^{[n]}$ of $\delta^n$ in $V_\delta$ and $K'_\delta$ have respective kernels
\[
 \frac{\mathrm{i}^n d_{XY}^{\,n-1}}{4\pi n!},\qquad
 \frac{(n-1)\mathrm{i}^n d_{XY}^{\,n-1}}{8\pi n!} .
\]
Rotation invariance makes these operators scalar on each space of spherical harmonics of fixed degree.
Since $d_{XY}\le2$ and the row and column integrals of $d_{XY}^{-1}$ equal $4\pi$, Schur's test and \eqref{eq:prelim-sphere-sobolev} yield
\begin{equation}\label{eq:field-operator-series}
 \|V^{[n]}\|_{H^j\to H^j}\le\frac{2^n}{n!},\qquad
 \|K^{[n]}\|_{H^j\to H^j}\le\frac{|n-1|\,2^{n-1}}{n!} .
\end{equation}
In particular both series converge in operator norm for all $\delta$.

\subsubsection{The incident fields and the boundary expansion}\label{sec:prelim-even-profile}

Use the normalization \eqref{eq:geo-scaling}.
For a plane wave we first take $\mathbf{x}_*=0$ and $e_3=\mathbf{p}$, so $v_\delta(r,t)=\mathrm{e}^{\mathrm{i}\delta rt}$.
For a fixed point source $\mathbf{z}$ and $C>0$, choose
\begin{equation}\label{src:placement}
 a=\frac{\delta}{k},\qquad
 L=\frac{1}{C\delta^2},\qquad
 \mathbf{x}_*=\mathbf{z}+aL e_3 .
\end{equation}
The scaled source is at $-Le_3$ and its physical distance from the centre is $aL=1/(kC\delta)$.
Thus
\begin{equation}\label{src:incident}
 v_\delta(\mathbf{X})=\frac{\Phi(\mathbf{x}_*+a\mathbf{X},\mathbf{z})}{\Phi(\mathbf{x}_*,\mathbf{z})}
 =\frac{L}{|L e_3+\mathbf{X}|}
       \exp\!\big(\mathrm{i}\delta(|L e_3+\mathbf{X}|-L)\big).
\end{equation}
For $C$ in a compact subset of $(0,\infty)$ and $\delta>0$ small, $L>2$ and
\begin{equation}\label{src:distance}
 |L e_3+\mathbf{X}|-L
 =\frac{2X_3+L^{-1}|\mathbf{X}|^2}
 {\sqrt{1+2L^{-1}X_3+L^{-2}|\mathbf{X}|^2}+1},
 \qquad X_3=\mathbf{X}\cdot e_3 .
\end{equation}
Since $L^{-1}=C\delta^2$, both \eqref{src:distance} and the amplitude in \eqref{src:incident} extend smoothly across $\delta=0$ for $r\le2$.
Thus for both incident fields
\begin{equation}\label{src:incexp}
 v_\delta(r,t)=1+\mathrm{i}\delta rt
 -\delta^2\bigl(\tfrac12r^2t^2+Crt\bigr)+O(\delta^3).
\end{equation}
Here $C=0$ for a plane wave and $C>0$ is given by \eqref{src:placement} for a point source.

For a smooth positive profile $b$ and $\delta>0$, the normalized problem is
\begin{equation}\label{eq:field-robin}
 (\Delta+\delta^2)(U-v_\delta)=0\quad(r>1),\qquad
 U_r+\mathrm{i}\delta bU=0\quad(r=1),\qquad
 U-v_\delta\ \text{outgoing} .
\end{equation}
The profile $b$ may depend smoothly on finitely many real parameters, held fixed in the expansion in $\delta$.

\begin{lemma}\label{lem:sphere-expansion}
For either incident field and all sufficiently small $\delta>0$, \eqref{eq:field-robin} has a unique solution $U$ with a smooth axisymmetric profile on $[1,2]\times[-1,1]$.
For each $j\ge0$ this profile extends smoothly across $\delta=0$ as a $C^j$-valued function of $\delta$ and the parameters, with $U=1$ at $\delta=0$.
The interval of extension can be chosen uniformly on compact parameter sets for each $j$.

If $b$ is a polynomial in $t$, there are real profiles $H_1,H_2$ such that
\begin{equation}\label{eq:plane-field-expansion}
 U=1+\mathrm{i}\delta H_1+\delta^2H_2+O(\delta^3),\qquad
 F=1+\delta^2(H_1^2+2H_2)+O(\delta^3).
\end{equation}
With $T$ as in \eqref{eq:prelim-legendre-trace}, the first boundary coefficient is
\begin{equation}\label{eq:plane-H}
 H(t):=H_1(1,t)=\tfrac32t+Tb(t).
\end{equation}
The normalized derivative
\begin{equation}\label{eq:plane-normalized-slope}
 D_\delta(t)=\delta^{-2}F_t(1,t)\qquad(\delta\ne0)
\end{equation}
extends smoothly to $\delta=0$ with
\begin{equation}\label{eq:plane-G}
 D_0(t)=\frac{\mathrm{d}}{\mathrm{d}t}
       \left[H^2-t^2-2T(bH+t^2)\right]-3C.
\end{equation}
The estimates hold with any fixed finite number of profile and parameter derivatives.
\end{lemma}

\begin{proof}
We seek $U=v_\delta+S_\delta\sigma_\delta$ with $S_\delta$ as in \eqref{eq:field-layer}.
Substituting this representation into \eqref{eq:field-robin} and using \eqref{eq:field-radial-trace} gives
\begin{equation}\label{eq:field-density}
 \mathcal A_{\delta,b}\sigma_\delta
 =-\left.(\partial_rv_\delta+\mathrm{i}\delta b v_\delta)\right|_{r=1},
 \qquad
 \mathcal A_{\delta,b}=-\tfrac12 I+K'_\delta+\mathrm{i}\delta b V_\delta .
\end{equation}
In the norm \eqref{eq:prelim-sphere-sobolev}, \eqref{eq:field-static-modes} gives $\|\mathcal A_{0,b}^{-1}\|_{H^j\to H^j}\le2$.
Multiplication by $b$ is bounded on $H^j$, so \eqref{eq:field-operator-series} gives $\mathcal A_{\delta,b}-\mathcal A_{0,b}=O(\delta)$ in this operator norm uniformly on compact parameter sets.
The Neumann series yields a jointly smooth $H^j$-valued density with $\sigma_0=0$.
Uniqueness in $L^2$ gives both agreement for different $j$ and axial symmetry.
For $\delta>0$ the layer is outgoing and regular at the point source, if present, so exterior uniqueness identifies $U$ with the solution of \eqref{eq:field-robin}.

On the source-free annulus $1<r<2$, both Dirichlet traces depend smoothly on $\delta$ and the parameters in $H^{h+3/2}$ for each integer $h\ge0$.
This follows from \eqref{eq:field-operator-series} at $r=1$ and smoothness of the kernel at $r=2$.
The Dirichlet problem is uniformly invertible near $\delta=0$ by Poincar\'e's inequality.
Dirichlet regularity and Sobolev embedding give smooth dependence in $H^{h+2}$ and hence in $C^j$ for $h+2>j+3/2$~\cite[Theorems~3.37, 3.40, 4.10(i), 4.16, and 4.18(i)]{mclean2000strongly}.
For each fixed small $\delta>0$, iterating boundary regularity with conormal data $-\mathrm{i}\delta b U$ gives smoothness up to $r=1$~\cite[Theorem~4.18(ii)]{mclean2000strongly}.

At either pole an axisymmetric function is even in a transverse meridional coordinate $v$ with $v^2=1-t^2$.
A smooth even $f(v)$ factors smoothly through $v^2$~\cite{schwarz1975smooth}, with the bound
\begin{equation}\label{eq:field-even-profile}
 \|f(\sqrt{\cdot})\|_{C^j([0,a^2])}
 \le C_j\|f\|_{C^{2j}([-a,a])}\qquad(j\ge0).
\end{equation}
Indeed, $f'(v)/(2v)=\tfrac12\int_0^1 f''(\lambda v)\,\mathrm{d}\lambda$, and iteration gives \eqref{eq:field-even-profile} also for parameter derivatives.
This transfers the Cartesian estimates to the profile up to $t=\pm1$.

For polynomial $b$, the symmetry $v_{-\delta}=\overline{v_\delta}$ and its counterpart in \eqref{eq:field-density} give real coefficients $H_1,H_2$ in \eqref{eq:plane-field-expansion}.
The Robin condition gives $(H_1)_r=-b$ and $(H_2)_r=bH_1$ at $r=1$.
By \eqref{src:incexp} and $\sigma_0=0$, the coefficient of $\mathrm{i}\delta$ in the scattered field is a decaying harmonic function with Neumann trace $-b-t$.
Hence \eqref{eq:prelim-legendre-trace} gives $H_1(1,t)=t+T(b+t)=\tfrac32t+Tb$.
The coefficient of $\delta^2$ in the scattered field is a decaying harmonic function plus a constant, since the layer kernel has derivative $\mathrm{i}/(4\pi)$ at $\delta=0$.
Its Neumann trace is $bH+t^2+Ct$, so
\[
 H_2(1,t)=-\tfrac12t^2-T(bH+t^2)-\tfrac32Ct+\text{constant}.
\]
Since $F_t(1,t)$ and its first $\delta$ derivative vanish at $\delta=0$, Taylor's formula gives the smooth extension in \eqref{eq:plane-normalized-slope}.
Differentiating the coefficient of $\delta^2$ in $F$ gives \eqref{eq:plane-G}.

The proof is complete.
\end{proof}

\subsection{Plane-wave calibration on the circle}\label{sec:planar-pair}

The constant Fourier mode of the single-layer trace on the circle grows like $\log(1/\delta)$.
We separate that mode before choosing the two parameters that give $(p,q)=(4,6)$ in \eqref{eq:geo-A}.

\subsubsection{Layer potentials on the circle}\label{sec:prelim-planar-layer}

Write $\mathbf{X}=r\omega$ with $r=|\mathbf{X}|$ and $\omega=(\cos\theta,\sin\theta)$.
For $0<\delta<\mathrm{e}^{-1}$, the single-layer potential with density $\mu$ is
\begin{equation}\label{eq:planar-layer}
 S_\delta\mu(\mathbf{X})=\int_{\mathbb S^1}\Phi_\delta^{(2)}(|\mathbf{X}-\mathbf{Y}|)\mu(\mathbf{Y})\,\mathrm{d}s_{\mathbf{Y}},
 \qquad \Phi_\delta^{(2)}(l)=\frac{\mathrm{i}}{4}H_0^{(1)}(\delta l)
 \quad(l>0).
\end{equation}
Here $\mathrm{d}s_{\mathbf{Y}}$ denotes arclength and $H_0^{(1)}=J_0+\mathrm{i}Y_0$ is the Hankel function of the first kind.
On the unit circle set
\[
 V_\delta\mu=\left.S_\delta\mu\right|_{r=1},\qquad
 \mathcal J_\delta\mu=\left.\partial_r^+S_\delta\mu\right|_{r=1},
\]
where $+$ denotes the exterior trace.

As $z\downarrow0$, the Bessel expansions give $J_0(z)=1+O(z^2)$ and $Y_0(z)=(2/\pi)\log(z/2)J_0(z)+Y_{\rm reg}(z)$, with $J_0$ and $Y_{\rm reg}$ even and analytic at zero~\cite[(10.2.2), (10.8.2)]{nist2026digital}.
Substitution into \eqref{eq:planar-layer} yields
\begin{equation}\label{eq:planar-kernel}
 \begin{aligned}
 \Phi_\delta^{(2)}(l)
 &= -\frac{\log l}{2\pi}+\frac{C_\delta}{2\pi}+R_\delta(l),\\
 C_\delta&=-\log(\delta/2)-\frac{\pi}{2}Y_{\rm reg}(0)+\frac{\mathrm{i}\pi}{2}\\
         &=L_\delta+O(1),\qquad L_\delta=\log(1/\delta).
 \end{aligned}
\end{equation}
Define the angular average $P$, its complementary projection $P^\perp$ and the Fourier multiplier $T_{\mathbb S^1}$ by
\begin{equation}\label{eq:prelim-planar-multipliers}
 \begin{aligned}
 Pf&=\frac1{2\pi}\int_0^{2\pi}f(\theta)\,\mathrm{d}\theta,\qquad P^\perp=I-P,\\
 T_{\mathbb S^1}1&=0,\qquad
 T_{\mathbb S^1}\mathrm{e}^{\mathrm{i}n\theta}=\frac{\mathrm{e}^{\mathrm{i}n\theta}}{|n|}\quad(n\ne0).
 \end{aligned}
\end{equation}
For the static kernel $-(2\pi)^{-1}\log l$, expand $\log(1-r^{-1}\mathrm{e}^{\mathrm{i}(\vartheta-\theta)})$ for $r>1$, where $\vartheta$ is the integration angle.
Taking real parts and using Fourier orthogonality gives
\begin{equation}\label{eq:planar-static-layer}
 \begin{gathered}
 S_0 1=-\log r,\qquad
 S_0(\mathrm{e}^{\mathrm{i}n\theta})=\frac{r^{-|n|}}{2|n|}\mathrm{e}^{\mathrm{i}n\theta}\quad(n\ne0),\\
 V_0=\tfrac12T_{\mathbb S^1},\qquad \mathcal J_0=-P-\tfrac12P^\perp .
 \end{gathered}
\end{equation}

For $\sigma>0$ set
\[
 \begin{gathered}
 \mathcal W_\sigma=\{f\in C(\mathbb S^1):\|f\|_\sigma<\infty\},\qquad
 \widehat f_n=P(f\mathrm{e}^{-\mathrm{i}n\theta}),\\
 \|f\|_\sigma=\sum_{n\in\mathbb Z}\mathrm{e}^{\sigma|n|}|\widehat f_n| .
 \end{gathered}
\]
This is a Banach algebra with $\|fg\|_\sigma\le\|f\|_\sigma\|g\|_\sigma$.

\begin{lemma}\label{lem:circle-traces}
For each $\sigma>0$ the operators on $\mathcal W_\sigma$ have the expansions
\begin{equation}\label{eq:planar-traces}
 V_\delta=V_0+C_\delta P+O(\delta^2L_\delta),\qquad
 \mathcal J_\delta=\mathcal J_0+O(\delta^2L_\delta)
\end{equation}
in the operator norm as $\delta\downarrow0$.
In particular $\mathcal J_\delta$ is invertible for sufficiently small $\delta>0$.
The outgoing Neumann-to-Dirichlet map $N_\delta=V_\delta\mathcal J_\delta^{-1}$ satisfies
\begin{equation}\label{eq:planar-nd}
 \begin{aligned}
 N_\delta P&=K_\delta P,\qquad
 K_\delta=-C_\delta+O(\delta^2L_\delta^2)=-L_\delta+O(1),\\
 N_\delta P^\perp&=-T_{\mathbb S^1}+O(\delta^2L_\delta).
 \end{aligned}
\end{equation}
\end{lemma}

\begin{proof}
Taylor's formula for the even analytic terms gives
\begin{equation}\label{eq:planar-kernel-bounds}
 \begin{aligned}
 |R_\delta(l)|&\le C\delta^2 l^2(1+|\log(\delta l)|),\\
 |R_\delta'(l)|&\le C\delta^2 l(1+|\log(\delta l)|)
 \end{aligned}
 \qquad(0<l\le3)
\end{equation}
uniformly as $\delta\downarrow0$.

Both remainder kernels on the circle are $O(\delta^2L_\delta)$ by \eqref{eq:planar-kernel-bounds}, and the radial derivative of the remainder extends continuously by zero across the diagonal.
The kernels depend only on the angular difference, so the same bounds hold for their Fourier multipliers and hence for their operator norms on $\mathcal W_\sigma$.
This proves \eqref{eq:planar-traces}.
By \eqref{eq:planar-static-layer} and the Neumann series, $\mathcal J_\delta^{-1}=\mathcal J_0^{-1}+O(\delta^2L_\delta)$.
In $V_\delta\mathcal J_\delta^{-1}$ only the constant mode acquires an additional factor $L_\delta$, giving \eqref{eq:planar-nd}.
\end{proof}

\subsubsection{Calibration of the two pole exponents}

\begin{proposition}\label{prop:planar-calibration}
Fix $k>0$ and $\mathbf{p}\in\mathbb S^1$, and set $v_\delta=\mathrm{e}^{\mathrm{i}\delta rt}$ with $t=\omega\cdot\mathbf{p}$.
For every sufficiently small $\delta>0$ there exist a smooth positive profile $b_\delta$ and a total field $U$ outside the unit disk satisfying $U_r+\mathrm{i}\delta b_\delta U=0$ on $r=1$.
The scattered field $U-v_\delta$ is an outgoing solution of the Helmholtz equation at wavenumber $\delta$.
The field $U$ is smooth on a closed outer shell and satisfies the nonvanishing hypotheses of Proposition~\ref{prop:leaves}, with $(p,q)=(4,6)$ in \eqref{eq:geo-A}.
\end{proposition}

\begin{proof}
Measure $\theta$ from $\mathbf{p}$, so $t=\cos\theta$.
For $a_0>a_1>0$ and $L_\delta$ as in \eqref{eq:planar-kernel}, set
\begin{equation}\label{eq:planar-profile}
 B(t)=(1+t)(a_0+a_1t),\qquad
 b_\delta(t)=\beta+L_\delta B(t),\qquad \beta=\tfrac12 .
\end{equation}
Let $f$ be the total trace at $r=1$.
Applying the map $N_\delta$ of Lemma~\ref{lem:circle-traces} to the scattered Neumann data $-\mathrm{i}\delta b_\delta f-(v_\delta)_r$ gives
\begin{equation}\label{eq:planar-trace}
 (I+\mathrm{i}\delta N_\delta b_\delta)f=w,\qquad
 w=v_\delta(1,\cdot)-N_\delta[(v_\delta)_r(1,\cdot)],
\end{equation}
where $b_\delta$ acts by multiplication.
On compact subsets of $a_0>a_1>0$, \eqref{eq:planar-profile} and \eqref{eq:planar-nd} give $\|\delta N_\delta b_\delta\|=O(\delta L_\delta^2)$ on $\mathcal W_\sigma$, also after one parameter derivative.
The Neumann series gives a unique $f$.
All estimates below hold in this $C^1$ parameter norm.
Set
\[
 \mu_\delta=\mathcal J_\delta^{-1}
   \bigl(-\mathrm{i}\delta b_\delta f-(v_\delta)_r(1,\cdot)\bigr),\qquad
 U=v_\delta+S_\delta\mu_\delta .
\]
By construction $U(1,\cdot)=f$ and $U_r(1,\cdot)=-\mathrm{i}\delta b_\delta f$.
The layer is outgoing~\cite[(10.17.5), (10.17.11)]{nist2026digital} and smooth up to the circle since $\mu_\delta\in\mathcal W_\sigma$~\cite[Chapter~6 and Theorem~4.18(ii)]{mclean2000strongly}.
Reflection symmetry makes $U$ even in $\theta$, so \eqref{eq:field-even-profile} gives a smooth profile up to both poles.

The incident traces in $\mathcal W_\sigma$ satisfy $v_\delta(1,\cdot)=1+\mathrm{i}\delta t+O(\delta^2)$ and $(v_\delta)_r(1,\cdot)=\mathrm{i}\delta t+O(\delta^2)$.
Since $Pt=0$ and $T_{\mathbb S^1}t=t$ by \eqref{eq:prelim-planar-multipliers}, \eqref{eq:planar-nd} gives
\begin{equation}\label{eq:planar-w}
 Pw=1+O(\delta^2L_\delta),\qquad P^\perp w=2\mathrm{i}\delta t+O(\delta^2).
\end{equation}
Consequently $f=1+O(\delta L_\delta^2)$ and $M=Pf\ne0$.
Set $g=f/M$ so that $Pg=1$.
Projecting \eqref{eq:planar-trace} onto the constant mode and its complement gives
\begin{equation}\label{eq:planar-normalization}
 M^{-1}=\frac{1+\mathrm{i}\delta K_\delta P(b_\delta g)}{Pw},\qquad
 g-1=M^{-1}P^\perp w-\mathrm{i}\delta N_\delta P^\perp(b_\delta g).
\end{equation}
The second equation and the bound on $N_\delta P^\perp$ give $g-1=O(\delta L_\delta)$.
Substituting $P(b_\delta g)=\beta+L_\delta PB+O(\delta L_\delta^2)$ in the first gives
\begin{equation}\label{eq:planar-mean}
 M^{-1}=1-\mathrm{i}\delta L_\delta^2 PB+O(\delta L_\delta+\delta^2L_\delta^3).
\end{equation}
The second equation first gives $g-1=\mathrm{i}\delta(2t+L_\delta T_{\mathbb S^1}B)+O(\delta^2L_\delta^2)$.
Substituting once more in \eqref{eq:planar-normalization} and using \eqref{eq:planar-w} and \eqref{eq:planar-mean} yields
\begin{equation}\label{eq:planar-expansion}
 g=1+\mathrm{i}\delta(2t+L_\delta T_{\mathbb S^1}B)
   +\delta^2L_\delta^2\bigl(2(PB)t-T_{\mathbb S^1}(B\,T_{\mathbb S^1}B)\bigr)
   +O(\delta^2L_\delta+\delta^3L_\delta^3).
\end{equation}

For even angular traces the Chebyshev expansion and $\|\mathsf T_n\|_{C^j([-1,1])}\le C_j(1+n)^{2j}$ give $\|f\|_{C^j([-1,1])}\le C_{j,\sigma}\|f\|_\sigma$.
Thus the estimates persist under any fixed number of $t$ derivatives, also after parameter differentiation.

Set
\begin{equation}\label{eq:planar-slope}
 G_\delta(t)=\frac{F_t(1,t)}{|M|^2(\delta L_\delta)^2}
            =\frac{\partial_t|g(t)|^2}{(\delta L_\delta)^2}.
\end{equation}
Taking the squared modulus in \eqref{eq:planar-expansion} gives
\begin{equation}\label{eq:planar-limit}
 \begin{aligned}
 G_\delta(t)&=G_0(t)+O(L_\delta^{-1}+\delta L_\delta),\\
 G_0(t)&=4PB+\frac{\mathrm{d}}{\mathrm{d}t}\bigl((T_{\mathbb S^1}B)^2
                  -2T_{\mathbb S^1}(B\,T_{\mathbb S^1}B)\bigr)\\
     &=4a_0+2a_1-2a_0^2-\tfrac72a_0a_1-\tfrac32a_1^2
                  -(a_0a_1+\tfrac12a_1^2)t .
 \end{aligned}
\end{equation}
The error estimate holds after one $t$ derivative and one parameter derivative.
The last equality uses $PB=a_0+a_1/2$ and \eqref{eq:prelim-planar-multipliers} on the first four cosine modes.

For $n=2$ and $(p,q)=(4,6)$, \eqref{eq:geo-pole-admittance} and \eqref{eq:planar-slope} give the exact residual equations
\begin{equation}\label{eq:planar-residuals}
 \begin{aligned}
 E_-(\delta,a_0,a_1)
   &=G_\delta(-1)-\frac{(\beta^2-1)|g(-1)|^2}{(p+1/2)L_\delta^2}=0,\\
 E_+(\delta,a_0,a_1)
   &=(q+1/2)G_\delta(1)+\frac{b_\delta(1)^2-1}{L_\delta^2}|g(1)|^2=0.
 \end{aligned}
\end{equation}
Here $b_\delta(-1)=\beta$ and $b_\delta(1)=\beta+2L_\delta(a_0+a_1)$.
By \eqref{eq:planar-expansion} and \eqref{eq:planar-limit}, the residuals $E_\delta=(E_-,E_+)$ in \eqref{eq:planar-residuals} converge in $C^1$ with respect to $(a_0,a_1)$ to
\begin{equation}\label{eq:planar-limit-residual}
 E_0(a_0,a_1)=\bigl(G_0(-1),\tfrac{13}{2}G_0(1)+4(a_0+a_1)^2\bigr).
\end{equation}

Put $\xi=a_0/a_1$.
The first component of \eqref{eq:planar-limit-residual} is $a_1(4\xi+2)-\tfrac12a_1^2(4\xi^2+5\xi+2)$.
Subtracting $13/2$ times this component from the second gives $a_1^2[4(\xi+1)^2-\tfrac{13}{2}(2\xi+1)]$.
A common zero is
\[
 \xi_*=\frac{5+\sqrt{65}}8>1,\qquad
 a_{1,*}=\frac{8\xi_*+4}{4\xi_*^2+5\xi_*+2},\qquad
 a_{0,*}=\xi_*a_{1,*}.
\]
At this zero the first component has derivative $-(4\xi_*+2)$ in $a_1$ at fixed $\xi$.
The modified second component has zero $a_1$ derivative and $\xi$ derivative $a_{1,*}^2(8\xi_*-5)\ne0$.
The change of variables $(\xi,a_1)\mapsto(a_0,a_1)$ is nonsingular, so $DE_0$ is invertible at $\mathbf{a}_*=(a_{0,*},a_{1,*})$.
On a small closed ball about $\mathbf{a}_*$ in $a_0>a_1>0$, the maps
\[
 \mathbf{a}\longmapsto\mathbf{a}-DE_0(\mathbf{a}_*)^{-1}E_\delta(\mathbf{a})
\]
have Lipschitz constant at most $1/2$ for small $\delta$ by $C^1$ convergence.
Their displacement at $\mathbf{a}_*$ tends to zero, so they map the ball into itself and their fixed points tend to $\mathbf{a}_*$.
This gives solutions of \eqref{eq:planar-residuals} without differentiating in $\delta$ at zero.

Since $g(-1)\ne0$, the first residual gives $G_\delta(-1)<0$.
Near the limiting parameters, $G_0'=-a_0a_1-a_1^2/2$ is uniformly negative, so \eqref{eq:planar-limit} gives $G_\delta'<0$ for small $\delta$.
Thus $F_t(1,t)<0$ on $[-1,1]$, so \eqref{eq:planar-residuals} gives the required orders by \eqref{eq:geo-pole-admittance}.
Since $f=1+O(\delta L_\delta^2)$, both $U$ and $F_t$ remain nonzero on a thin closed outer shell for each fixed small $\delta>0$.
Finally, $b_\delta>0$ by \eqref{eq:planar-profile}.
\end{proof}

\subsection{Reference fields for nested obstacles}\label{sec:reference-nested}

In three dimensions we vary two parameters to prescribe the exponents $p,q$.
With $D_\delta$ as in \eqref{eq:plane-normalized-slope}, the pole identities \eqref{eq:geo-pole-admittance} become
\begin{equation}\label{eq:plane-orders}
 \begin{aligned}
 (p+1)D_\delta(-1)&=(b(-1)^2-1)F(1,-1),\\
 (q+1)D_\delta(1)&=(1-b(1)^2)F(1,1).
 \end{aligned}
\end{equation}
By Lemma~\ref{lem:sphere-expansion}, this system extends smoothly to $\delta=0$ with $F=1$ and $D_0$ given by \eqref{eq:plane-G}.
At any nondegenerate interior zero with $b>0$ and $D_0$ of strict sign on $[-1,1]$, the implicit function theorem gives a smooth curve of exact solutions.
Along it, $b$ stays positive and $F_t(1,\cdot)$ has the sign of $D_0$ for small $\delta>0$.
Since $U(1,\cdot)\to1$ uniformly, $U$ and $F_t$ remain nonzero on a thin closed outer shell, chosen inside $r<L$ for a point source by \eqref{src:placement}.

\subsubsection{An incident plane wave}\label{sec:plane}

For the plane wave $\mathrm{e}^{\mathrm{i}\delta rt}$ we take $C=0$ and vary the coefficients of $P_3$ and $P_4$ in the impedance profile.
For $\zeta=(\zeta_3,\zeta_4)\in\mathbb R^2$, set
\begin{equation}
 b_{\zeta}(t)=\frac{22P_0(t)+26P_1(t)+45P_2(t)+25P_3(t)+7P_4(t)}{24}
               +\zeta_3 P_3(t)+\zeta_4 P_4(t).
 \label{eq:plane-profile}
\end{equation}
We use the maximum norm and its induced matrix norm.
Set
\begin{equation}\label{eq:plane-parameter-box}
 \zeta_0=10^{-6}(2447,3228),\qquad \rho=10^{-5},\qquad
 \mathcal B=\{\zeta\in\mathbb R^2:\|\zeta-\zeta_0\|_\infty\le\rho\}.
\end{equation}
For $b=b_\zeta$ with $\zeta$ near $\mathcal B$, let $U(r,t;\delta,\zeta)$ denote the field of Lemma~\ref{lem:sphere-expansion}, including its smooth extension across $\delta=0$.

\begin{proposition}\label{prop:plane}
There exists $\delta_0>0$ such that for each $0<\delta<\delta_0$ one can choose $\zeta(\delta)\in\mathcal B$ with $b_{\zeta(\delta)}>0$ on $[-1,1]$.
For this choice there exists $\varepsilon_\delta>0$ such that
\[
 U\ne0,\qquad F_t<0
 \quad\text{for }1\le r\le1+\varepsilon_\delta,\quad -1\le t\le1.
\]
The exponents in \eqref{eq:geo-A} are $p=4$ and $q=16$.
\end{proposition}

\begin{proof}
For $b=b_\zeta$ denote the profiles in \eqref{eq:plane-H} and \eqref{eq:plane-normalized-slope} by $H_\zeta$ and $D_{\delta,\zeta}$.
With $(p,q)=(4,16)$ write \eqref{eq:plane-orders} as $\mathcal E=(\mathcal E_-,\mathcal E_+)=0$, where
\begin{equation}
\begin{aligned}
 \mathcal E_-(\delta,\zeta)&=
 (b_\zeta(-1)^2-1)F(1,-1;\delta,\zeta)-5D_{\delta,\zeta}(-1),\\
 \mathcal E_+(\delta,\zeta)&=
 (1-b_\zeta(1)^2)F(1,1;\delta,\zeta)-17D_{\delta,\zeta}(1).
\end{aligned}
 \label{eq:plane-exact-residual}
\end{equation}
Set $E(\zeta)=(E_-(\zeta),E_+(\zeta))=\mathcal E(0,\zeta)$, where $F(1,\pm1;0,\zeta)=1$.
By Lemma~\ref{lem:plane-bounds}, $E$ has a nondegenerate zero $\zeta_*$ in the interior of $\mathcal B$, and \eqref{eq:plane-static} gives $b_\zeta>0$ and $D_{0,\zeta}<0$ throughout $\mathcal B$.
The argument following \eqref{eq:plane-orders} yields the curve $\zeta(\delta)$ and the asserted bounds on the shell.
\end{proof}

\subsubsection{An incident point source}\label{sec:source}

For the point source \eqref{src:incident}, we vary the constant term $b_0$ in $b(t)=b_0-t$ and the parameter $C$ in \eqref{src:placement}.

\begin{proposition}\label{prop:source}
Fix an integer $m\ge7$.
There exists $\delta_m>0$ such that for each $0<\delta<\delta_m$ one can choose $b_0>1$, $C>0$ and $0<\varepsilon_0<L-1$ so that $U\ne0$ and $F_t>0$ on $[1,1+\varepsilon_0]\times[-1,1]$.
For this choice the exponents in \eqref{eq:geo-A} satisfy
\begin{equation}\label{src:target}
 p=7m,\qquad q=m .
\end{equation}
\end{proposition}

\begin{proof}
For $b(t)=b_0-t$, \eqref{eq:plane-H} and \eqref{eq:plane-G} give $H(t)=b_0+t$ and $D_0(t)=2b_0-3C$.
When this constant is positive, \eqref{eq:plane-orders} gives the limiting exponents
\begin{equation}\label{src:limitmap}
 p_0=\frac{b_0^2+3C}{2b_0-3C},\qquad
 q_0=\frac{-b_0^2+3C}{2b_0-3C}.
\end{equation}

Adding and subtracting the two equations yields the local inverse
\begin{equation}\label{src:inverse}
 b_0=\frac{2(p_0-q_0)}{2+p_0+q_0},\qquad
 C=\frac{2b_0(p_0+q_0)}{3(2+p_0+q_0)} .
\end{equation}
At $(p_0,q_0)=(7m,m)$ we obtain
\[
 b_{0,*}=\frac{6m}{4m+1}>1,\qquad
 C_*=\frac{16m^2}{(4m+1)^2}>0,\qquad
 2b_{0,*}-3C_*=\frac{12m}{(4m+1)^2}>0 .
\]
The smooth inverse \eqref{src:inverse} gives a nonsingular derivative for the exponent map.
Clearing the positive denominator in \eqref{src:limitmap} preserves nonsingularity at the zero, so the argument following \eqref{eq:plane-orders} gives \eqref{src:target} and the asserted signs.
\end{proof}

\begin{proof}[Proof of Lemma~\ref{lem:nested-reference}]
For a plane wave, apply Proposition~\ref{prop:planar-calibration} in two dimensions and Proposition~\ref{prop:plane} in three.
For a point source, take $m=7$ in Proposition~\ref{prop:source}.
Each construction gives integer exponents $p,q\ge4$ for every sufficiently small radius $a=\delta/k$.
\end{proof}

\subsection{Reference fields for intersecting and rotated obstacles}\label{sec:reference-crossing}

For \eqref{eq:cross-flat-hyp} we prescribe $p$ at $t=-1$ and require $U_t(1,1)=0$ with a simple zero of $F_t(1,t)$ at $t=1$.
In this orientation set $D_\delta(t)=\delta^{-2}F_t(1,t)$ and introduce the residuals
\begin{equation}\label{eq:source-flat-residual}
 \begin{aligned}
 E_1&=\frac{\Im U_t(1,1)}{\delta},\\
 E_2&=D_\delta(1),\\
 E_3&=(b(-1)^2-1)F(1,-1)-(p+1)[D_\delta(-1)-D_\delta(1)].
 \end{aligned}
\end{equation}
When $E_2=0$, the equation $E_3=0$ is the first identity in \eqref{eq:plane-orders}.
Lemma~\ref{lem:sphere-expansion} gives smooth extensions to $\delta=0$, with $E_1=\partial_t H_1(1,1)$ in the chosen coordinate.

Suppose the limiting system has a nondegenerate zero with $b>0$, $b(1)<1$ and $D_0(t)/(1-t)>0$ on $[-1,1]$, including the endpoint limit.
The implicit function theorem gives a smooth curve of zeros preserving the strict bounds on $b$.
For small $\delta>0$, $\Re U>1/2$ on a thin closed outer shell by Lemma~\ref{lem:sphere-expansion}, with $1+\varepsilon_0<L$ for a point source.
At $(1,1)$ we have $\Im U_t=0$ and $2\Re(\overline U U_t)=0$, so $U_t=0$ and hence $\phi_t=0$.
Since $D_\delta(1)=0$,
\begin{equation}\label{eq:source-flat-quotient}
 \frac{D_\delta(t)}{1-t}
 =-\int_0^1 D_\delta'\bigl(t+v(1-t)\bigr)\,\mathrm{d}v .
\end{equation}
By $C^1$ convergence of $D_\delta$ the smooth quotient in \eqref{eq:source-flat-quotient} converges uniformly to its positive limit.
Thus $G(t)=\delta^2D_\delta(t)/(1-t)>0$, and the same division gives a smooth $P(t)=\phi_t(1,t)/(1-t)$.
At the north pole \eqref{eq:field-poles} gives $F_{rr}(1,1)=2\delta^2(b(1)^2-1)F(1,1)<0$.
At the south pole $F_t(1,-1)>0$, so $E_3=0$ gives the prescribed $p$.
This proves all the conditions in \eqref{eq:cross-flat-hyp}.

\subsubsection{An incident plane wave}\label{sec:plane-flat}

We compute in $\widehat t=\omega\cdot\mathbf{p}$ and set $t=-\widehat t$ in \eqref{eq:source-flat-residual}.

\begin{proposition}\label{prop:plane-flat}
For every sufficiently small $\delta>0$ there exists a positive polynomial profile $b$ such that the solution $U$ of \eqref{eq:field-robin} for the prescribed plane wave is nonzero on a closed outer shell of positive width.
With $e_3=-\mathbf{p}$ and $t=-\widehat t$ it satisfies \eqref{eq:cross-flat-hyp} with $p=6$.
\end{proposition}

\begin{proof}
We prescribe the first boundary coefficient $H$ and recover $b$ from \eqref{eq:plane-H}.
Define the polynomials $B_j$ by
\begin{equation}\label{eq:plane-flat-basis}
 B_0=1,\qquad B_{j+1}'(\widehat t)=(1+\widehat t)P_j(\widehat t),\qquad
 \int_{-1}^1 B_{j+1}(\widehat t)\,\mathrm{d}\widehat t=0\quad(0\le j\le9).
\end{equation}
With $A_j$ as in \eqref{eq:plane-flat-coefficients}, set
\begin{equation}\label{eq:plane-flat-seed}
 H_0=10^{-12}\sum_{j=0}^{10} A_j B_j .
\end{equation}
For $h\in\mathbb R$ and $\boldsymbol{\xi}=(\xi_1,\xi_2)\in\mathbb R^2$, set
\begin{equation}\label{eq:plane-flat-profile}
 \begin{aligned}
 H_{h,\boldsymbol{\xi}}&=H_0+\xi_1B_1+\xi_2B_6+h\widehat t,\\
 b_{h,\boldsymbol{\xi}}&=T^{-1}\bigl(H_{h,\boldsymbol{\xi}}-\tfrac32\widehat t\bigr),\\
 \widehat D_{h,\boldsymbol{\xi}}&=\frac{\mathrm{d}}{\mathrm{d}\widehat t}\left[
 H_{h,\boldsymbol{\xi}}^2-\widehat t^{\,2}
     -2T\bigl(b_{h,\boldsymbol{\xi}}H_{h,\boldsymbol{\xi}}+\widehat t^{\,2}\bigr)\right].
 \end{aligned}
\end{equation}
In the coordinate $t=-\widehat t$, the profile in \eqref{eq:plane-flat-profile} is $b(t)=b_{h,\boldsymbol{\xi}}(-t)$.
By \eqref{eq:plane-H} and \eqref{eq:plane-flat-basis}, the first boundary coefficient in the original coordinate is $H_{h,\boldsymbol{\xi}}$, with $H_{h,\boldsymbol{\xi}}'(-1)=h$.
Thus at $\delta=0$ we have $E_1=-h$ and $D_0(t)=-\widehat D_{h,\boldsymbol{\xi}}(-t)$.
For $p=6$ and $\delta=h=0$, define $E_{\rm f}=-(E_2,E_3)^{\mathsf T}$ and the divided difference $R_{\boldsymbol{\xi}}$ by
\begin{equation}\label{eq:plane-flat-static}
 \begin{aligned}
 E_{\rm f}(\boldsymbol{\xi})&=
 \begin{pmatrix}
 \widehat D_{0,\boldsymbol{\xi}}(-1)\\
 1-b_{0,\boldsymbol{\xi}}(1)^2-7\bigl[\widehat D_{0,\boldsymbol{\xi}}(1)-\widehat D_{0,\boldsymbol{\xi}}(-1)\bigr]
 \end{pmatrix},\\
 R_{\boldsymbol{\xi}}(\widehat t)&=
 \frac{\widehat D_{0,\boldsymbol{\xi}}(-1)-\widehat D_{0,\boldsymbol{\xi}}(\widehat t)}
      {1+\widehat t}.
 \end{aligned}
\end{equation}
The numerator of $R_{\boldsymbol{\xi}}$ vanishes at $\widehat t=-1$, so $R_{\boldsymbol{\xi}}$ is a polynomial for every $\boldsymbol{\xi}$.
Consider the box
\begin{equation}\label{eq:plane-flat-parameter-box}
 \mathcal B_{\rm f}=\{\boldsymbol{\xi}\in\mathbb R^2:
                    \|\boldsymbol{\xi}\|_\infty\le\rho_{\rm f}\},
 \qquad \rho_{\rm f}=10^{-7}.
\end{equation}
By Lemma~\ref{lem:plane-flat-bounds}, $E_{\rm f}$ has a nondegenerate zero $\boldsymbol{\xi}_*$ in the interior of $\mathcal B_{\rm f}$, and \eqref{eq:plane-flat-signs} holds throughout the box.
At $(h,\boldsymbol{\xi})=(0,\boldsymbol{\xi}_*)$, the limiting Jacobian of \eqref{eq:source-flat-residual} is block lower triangular with invertible diagonal blocks $-1$ and $-DE_{\rm f}(\boldsymbol{\xi}_*)$.
After reversing the axis, $b(t)=b_{0,\boldsymbol{\xi}_*}(-t)>0$ with $b(1)<1$.
Since $\widehat D_{0,\boldsymbol{\xi}_*}(-1)=0$, we have $D_0(t)/(1-t)=R_{\boldsymbol{\xi}_*}(-t)>0$.
The argument following \eqref{eq:source-flat-residual} gives \eqref{eq:cross-flat-hyp} with $p=6$.
\end{proof}

\subsubsection{An incident point source}\label{sec:reference-source-flat}

For the point source \eqref{src:incident} with placement \eqref{src:placement}, take $b(t)=b_0+\mu t$.

\begin{proposition}\label{prop:source-flat}
Fix $k>0$ and $\mathbf{z}\in\mathbb R^3$.
For every sufficiently small $\delta>0$ one can choose real parameters $\mu,b_0,C$ with $b_0>|\mu|$ and $C>0$ such that the corresponding field $U$ is nonzero on $1\le r\le1+\varepsilon_0$ for some $0<\varepsilon_0<L-1$.
The field satisfies \eqref{eq:cross-flat-hyp} with $p=6$.
\end{proposition}

\begin{proof}
For $b(t)=b_0+\mu t$, \eqref{eq:plane-H} gives $H(t)=b_0+q_1t$ with $q_1=(3+\mu)/2$.
Substituting $T1=1$, $Tt=t/2$ and $T(t^2)=2/9+t^2/3$ in \eqref{eq:plane-G} gives
\[
 D_0(t)
 =b_0(q_1-\mu)-3C
   +2\left(q_1^2-\tfrac23\mu q_1-\tfrac53\right)t .
\]
At $\delta=0$ the equation $E_1=q_1=0$ in \eqref{eq:source-flat-residual} gives $\mu_*=-3$.
Then $E_2=3b_0-3C-10/3$ and $D_0(-1)-D_0(1)=20/3$.
For $p=6$, $b(-1)=b_0+3$ and $F(1,-1)=1$ give $E_3=(b_0+3)^2-143/3$.
Thus the limiting system has the solution
\[
 \mu_*=-3,\qquad b_{0,*}=\sqrt{143/3}-3,\qquad
 C_*=b_{0,*}-10/9,\qquad D_0(t)=\tfrac{10}{3}(1-t) .
\]
The Jacobian in $(\mu,C,b_0)$ has first row $(1/2,0,0)$ and lower right block with rows $(-3,3)$ and $(0,2(b_{0,*}+3))$.
Its determinant is $-3(b_{0,*}+3)\ne0$.
Since $3<b_{0,*}<4$, we have $C_*>0$, $b_{0,*}>|\mu_*|$ and $0<b_{0,*}+\mu_*<1$.
Together with $D_0(t)/(1-t)=10/3$, these bounds give the result by the argument following \eqref{eq:source-flat-residual}.
The same calculation also gives $p=5$ with $41$ in place of $143/3$.
\end{proof}

\begin{proof}[Proof of Lemma~\ref{lem:cross-reference}]
For a plane wave, apply Proposition~\ref{prop:plane-flat} with $e_3=-\mathbf{p}$.
For a point source, apply Proposition~\ref{prop:source-flat}.
In both cases \eqref{eq:cross-flat-hyp} holds for every sufficiently small radius $a=\delta/k$.
\end{proof}

\section{Exact rational bounds for the plane-wave calibrations}\label{app:rational-bounds}

We verify the limiting conditions at $\delta=0$ for Propositions~\ref{prop:plane} and~\ref{prop:plane-flat} using exact rational arithmetic.

\subsection{Contraction and polynomial bounds}\label{sec:rational-method}

Both limiting residual maps are quadratic in two parameters.
Write $\mathcal B=\{\|\zeta-\zeta_0\|_\infty\le\rho\}$ and, for either map $E$, let $J=DE(\zeta_0)$ and $M=J^{-1}$ whenever $\det J\ne0$.
Let $d_j$ be twice the sum of the absolute values of the three quadratic coefficients of $E_j$.
On $\mathcal B$ the absolute values in row $j$ of $DE-J$ sum to at most $\rho d_j$.
Consequently
\[
 \sup_{\mathcal B}\|I-MDE\|_\infty
 \le \rho\max_i\sum_{j=1}^2|M_{ij}|d_j .
\]
For existence and uniqueness of a nondegenerate zero in the interior of the box it suffices to check
\begin{equation}\label{eq:certificate-criterion}
 \frac{\|ME(\zeta_0)\|_\infty}{\rho}
 +\rho\max_i\sum_{j=1}^2|M_{ij}|d_j<1.
\end{equation}
Indeed, $\zeta\mapsto\zeta-ME(\zeta)$ is then a contraction of $\mathcal B$ into its interior, and $MDE$ is invertible throughout the box.
The fixed point is the unique zero of $E$ in the box.

For the exact calculations we generate the Legendre polynomials from $P_0=1$ and $P_1(t)=t$ by the standard recurrence~\cite[(14.7.1), (14.10.3)]{nist2026digital} and apply $T,T^{-1}$ coefficientwise by \eqref{eq:prelim-legendre-trace}.
We recover every polynomial of total degree at most two in the parameters by interpolation at the six nodes
\begin{equation}\label{eq:plane-flat-interpolation}
 (0,0),\quad(\pm1,0),\quad(0,\pm1),\quad(1,1).
\end{equation}

On $I=[a_I,a_I+h_I]$ with $h_I>0$, set $t=a_I+h_Iu$, $0\le u\le1$.
For $W(t)=\sum_{j=0}^n w_jt^j$, the coefficient of $\binom ni u^i(1-u)^{n-i}$ in the Bernstein expansion of $W$ is
\begin{equation}
 C_{i,I}(W)=
 \sum_{l=0}^i\frac{\binom{i}{l}}{\binom{n}{l}}h_I^l
                     \sum_{j=l}^n\binom{j}{l}w_j a_I^{j-l},
 \qquad 0\le i\le n .
 \label{eq:plane-bernstein}
\end{equation}
Since the Bernstein basis functions are nonnegative and sum to one, $W$ is bounded below on $I$ by its smallest coefficient.

Each $L(\zeta)=C_{i,I}(W)$ below is at most quadratic in $\zeta=(\zeta_3,\zeta_4)$.
Let $L_{11},L_{12},L_{22}$ be the coefficients of $\zeta_3^2,\zeta_3\zeta_4,\zeta_4^2$ obtained from \eqref{eq:plane-flat-interpolation}.
Taylor expansion about $\zeta_0$ gives $L\ge\mathcal L(L)$ on $\mathcal B$, where
\begin{equation}
 \mathcal L(L)=L(\zeta_0)
 -\rho\bigl(|\partial_{\zeta_3}L(\zeta_0)|
              +|\partial_{\zeta_4}L(\zeta_0)|\bigr)
 -\rho^2\bigl(|L_{11}|+|L_{12}|+|L_{22}|\bigr).
 \label{eq:plane-box-lower}
\end{equation}

In Section~\ref{app:plane-flat-certificate} we use the same formulas with centre zero and parameters $(\xi_1,\xi_2)$.

\subsection{Calibration for nested obstacles}\label{app:plane-certificate}

\begin{lemma}\label{lem:plane-bounds}
Let $\mathcal B$ be as in \eqref{eq:plane-parameter-box} and set $E(\zeta)=\mathcal E(0,\zeta)$ in \eqref{eq:plane-exact-residual}.
Then $E$ has exactly one zero $\zeta_*$ in $\mathcal B$.
It lies in the interior and satisfies $\det DE(\zeta_*)\ne0$.
Moreover,
\begin{equation}\label{eq:plane-static}
 b_\zeta(t)\ge\frac{29}{1000},\qquad -D_{0,\zeta}(t)\ge\frac{9}{1000}
 \qquad(\zeta\in\mathcal B,\ -1\le t\le1).
\end{equation}
\end{lemma}

\begin{proof}
Since $b_\zeta$ and $H_\zeta$ are affine in $\zeta$, both $D_{0,\zeta}$ in \eqref{eq:plane-G} and $E$ have degree at most two in $\zeta$.
The method of Section~\ref{sec:rational-method} with Legendre polynomials through degree $8$ gives the coefficients in Table~\ref{tab:plane-E}.

\begin{table}[htbp]
\centering
\caption{Exact coefficients of the residuals in \eqref{eq:plane-exact-residual} at $\delta=0$.}
\label{tab:plane-E}
\begin{tabular}{c@{\qquad}r@{\qquad}r}
\toprule
Monomial & $E_-$ & $E_+$ \\
\midrule
$1$              & $45271/20756736$ & $-6689377/34594560$ \\
$\zeta_3$        & $578923/144144$  & $21678763/720720$ \\
$\zeta_4$        & $-82507/22176$   & $160287443/4324320$ \\
$\zeta_3^2$      & $-131/924$       & $2663/924$ \\
$\zeta_3\zeta_4$ & $2215/4004$     & $133751/20020$ \\
$\zeta_4^2$      & $-1747/9009$     & $137807/45045$ \\
\bottomrule
\end{tabular}
\end{table}

For the box \eqref{eq:plane-parameter-box} and the ordering $(E_-,E_+)$, Table~\ref{tab:plane-E} gives
\begin{equation}
 261<\det J<262,\qquad
 \|ME(\zeta_0)\|_\infty<18\cdot10^{-8},\qquad
 \rho\max_{i=1,2}\sum_{j=1}^2|M_{ij}|d_j<62\cdot10^{-7}.
 \label{eq:plane-contraction}
\end{equation}
With $\rho=10^{-5}$, \eqref{eq:plane-contraction} bounds the left side of \eqref{eq:certificate-criterion} by $0.0181$.

To prove \eqref{eq:plane-static}, we apply \eqref{eq:plane-bernstein} and \eqref{eq:plane-box-lower} on four equal subintervals of $[-1,1]$, using $n=4$ for $b_\zeta$ and $n=7$ for $-D_{0,\zeta}$.
Table~\ref{tab:plane-signs} gives $\lfloor10^3\min_{0\le i\le n}\mathcal L(C_{i,I}(W))\rfloor$.
From left to right the minimizing indices are $(4,4,1,0)$ for $b_\zeta$ and $(6,0,0,0)$ for $-D_{0,\zeta}$.
\begin{table}[htbp]
\centering
\caption{Uniform Bernstein lower bounds in units of $10^{-3}$ for $\zeta\in\mathcal B$.}
\label{tab:plane-signs}
\begin{tabular}{c@{\quad}cccc}
\toprule
$W$ & $[-1,-1/2]$ & $[-1/2,0]$ & $[0,1/2]$ & $[1/2,1]$ \\
\midrule
$b_\zeta$  & 512 & 89 & 29 & 681 \\
$-D_{0,\zeta}$ & 9 & 10 & 85 & 217 \\
\bottomrule
\end{tabular}
\end{table}
The row minima give \eqref{eq:plane-static}.

The proof is complete.
\end{proof}

\subsection{Calibration for intersecting and rotated obstacles}\label{app:plane-flat-certificate}

We use the original coordinate $\widehat t=\omega\cdot\mathbf{p}$ of Proposition~\ref{prop:plane-flat}, before reversing the axis.
The coefficients in \eqref{eq:plane-flat-seed} are
\begin{equation}\label{eq:plane-flat-coefficients}
\begin{aligned}
 (A_0,\ldots,A_{10})=\bigl(&727812490960,\ 4059915725374,\ -5300759556540,\\
 &8767967189298,\ -7632038475792,\ 8199123465649,\\
 &-6380003655992,\ 5607440913759,\ -3765165867476,\\
 &2238326612237,\ -1139213404954\bigr).
\end{aligned}
\end{equation}

\begin{lemma}\label{lem:plane-flat-bounds}
With these coefficients, $E_{\rm f}$ in \eqref{eq:plane-flat-static} has a unique zero $\boldsymbol{\xi}_*$ in the box $\mathcal B_{\rm f}$ of \eqref{eq:plane-flat-parameter-box}.
This zero lies in the interior and satisfies $\det DE_{\rm f}(\boldsymbol{\xi}_*)\ne0$.
For all $\boldsymbol{\xi}\in\mathcal B_{\rm f}$ and $-1\le\widehat t\le1$,
\begin{equation}\label{eq:plane-flat-signs}
 \begin{gathered}
 b_{0,\boldsymbol{\xi}}(\widehat t)>10^{-4},\qquad
 R_{\boldsymbol{\xi}}(\widehat t)>10^{-4},\\
 b_{0,\boldsymbol{\xi}}(-1)<1-10^{-4},\qquad
 b_{0,\boldsymbol{\xi}}(1)>1+10^{-4}.
 \end{gathered}
\end{equation}
\end{lemma}

\begin{proof}
By \eqref{eq:plane-flat-seed}--\eqref{eq:plane-flat-static}, $b_{0,\boldsymbol{\xi}}$ is affine in $\boldsymbol{\xi}$, and $R_{\boldsymbol{\xi}}$ and $E_{\rm f}$ are at most quadratic.
We form $B_j$ by \eqref{eq:plane-flat-basis}, fixing the integration constant by the zero mean.
The method of Section~\ref{sec:rational-method} with Legendre polynomials through degree $22$ and $J=DE_{\rm f}(0)$ gives
\begin{equation}\label{eq:plane-flat-contraction}
 -17<\det J<-16,\qquad
 \|ME_{\rm f}(0)\|_\infty<7\cdot10^{-12},\qquad
 \rho_{\rm f}\max_{1\le i\le2}\sum_{j=1}^2|M_{ij}|d_j<3\cdot10^{-7}.
\end{equation}
With $\rho_{\rm f}=10^{-7}$, \eqref{eq:plane-flat-contraction} bounds the left side of \eqref{eq:certificate-criterion} by $0.000071$.

On each interval $I_\ell=[-1+\ell/32,-1+(\ell+1)/32]$, $0\le\ell<64$, we use Bernstein coefficients of degree $11$ for $b_{0,\boldsymbol{\xi}}$ and degree $20$ for $R_{\boldsymbol{\xi}}$.
We apply \eqref{eq:plane-box-lower} with centre zero and radius $\rho_{\rm f}$ to these coefficients and to the two endpoint differences.
Multiplying the resulting bounds by $10^6$ and taking floors gives
\[
\begin{array}{lrr}
 \text{Quantity before scaling} & \text{Floor after scaling}
       & \text{Minimizing }(\ell,i)\\
 \min_{\ell,i}\mathcal L(C_{i,I_\ell}(b_{0,\boldsymbol{\xi}})) & 726 &(30,4)\\
 \min_{\ell,i}\mathcal L(C_{i,I_\ell}(R_{\boldsymbol{\xi}})) &477 &(7,6)\\
 \mathcal L(1-b_{0,\boldsymbol{\xi}}(-1)) &818 &\\
 \mathcal L(b_{0,\boldsymbol{\xi}}(1)-1) &5085590 &
\end{array}
\]
These four bounds prove \eqref{eq:plane-flat-signs}.

The proof is complete.
\end{proof}

\section{Selection and adjustment of the cavity walls}\label{app:selection}

We prove Proposition~\ref{prop:cav-selection}.
Only the part $-\delta<x<3\pi$ of the cavity is needed to define the wall equations.
We use odd reflection across $y=0,\pi$ for the Dirichlet problem and even reflection for the Neumann problem.
The reflected fields are $2\pi$-periodic in $y$.

\subsection{Continuation to a fixed strip}

In this appendix we use $z$ as a complex coordinate and write the auxiliary data explicitly as $(f,g)$.
Take $0<\zeta<\delta/2$ and $D=3\pi$.
Use the complex variables
\[
 z=x+\mathrm{i}y,\quad w=x-\mathrm{i}y,\qquad
 X=(z+w)/2,\quad Y=(z-w)/(2\mathrm{i}),
\]
now treating $z,w$ as independent.
The notation $A,V$ will also denote the separate holomorphic continuations of the two real solutions.
Let $\mathcal A_j^s$ be the real Banach space of $2\pi\mathrm{i}$-periodic holomorphic functions on
\[
 \mathcal S_j=\{-\delta<\Re z<b_j+\zeta\}
\]
with $H^s$ limits along vertical lines at both edges and with $q(\bar z)=\overline{q(z)}$.
We use the sum of the two trace norms, or equivalently the completion of real Laurent polynomials in $\mathrm{e}^{z}$ for this norm.
The Fourier representation gives uniform control on the closed strip.
The space is a Banach algebra and differentiation maps it continuously into $\mathcal A_j^{s-1}$.

On this strip substitute
\begin{equation}\label{eq:cav-graph}
 w=2(b_j+q(z))-z,\quad X=b_j+q(z),\quad
 Y=(z-b_j-q(z))/\mathrm{i},\qquad q\in\mathcal A_j^s.
\end{equation}
Write $a=-\delta$.
The local data for a real component $v$ are its prescribed datum at $a$, its trace at $D$ in $L^2(0,\pi)$, and, in the Neumann case, the first three cosine coefficients of $v(a,\cdot)$.
All are controlled by the norms in Proposition~\ref{prop:cav-selection}.

\begin{lemma}\label{lem:cav-extension}
For small $q,\alpha$, the Dirichlet quotients $A/\sin Y,V/\sin Y$ on \eqref{eq:cav-graph} belong to $\mathcal A_j^s$.
For Neumann data the two components and their first partial derivatives have $H^s$ traces at both edges, and
\[
 K(X,Y)=\frac{A_X V_Y-A_Y V_X}{\sin Y}
\]
belongs to $\mathcal A_j^s$ after substitution.
All these maps depend real analytically on $q,\alpha$ and the local data.
\end{lemma}

\begin{proof}
Expand $v$ in sines or cosines according to the boundary condition.
For the modes $m<3$ we use analytic dependence for ordinary differential equations.
For the Dirichlet modes $m=1,2$ the two endpoint values determine the solution since $\sin(\sqrt{5-m^2}(D-a))\ne0$.
For the Neumann modes $m=0,1,2$ we use the two initial data at $a$.

For $m\ge3$ put $\kappa_m=\sqrt{m^2-5}$, $\kappa=\kappa_m$, and conjugate the coefficient by $\psi_m(X)=\sqrt{w_\alpha(X)/w_\alpha(a)}\,v_m(X)$.
Then
\begin{equation}\label{eq:cav-conjugate}
 \psi_m''-\kappa^2\psi_m=V_\alpha\psi_m,\qquad
 V_\alpha(X)=\frac{d(d-2)\alpha^2}{4(1+\alpha X)^2}.
\end{equation}
On $a\le\Re X\le D,\ |\Im X|\le1$ take the solutions $\mathrm{e}^{-\kappa(X-a)}F_m(X)$ and $\mathrm{e}^{-\kappa(D-X)}G_m(X)$ given by
\begin{align*}
 F_m(X)&=1+\int_X^D
     \frac{1-\mathrm{e}^{-2\kappa(t-X)}}{2\kappa}V_\alpha(t)F_m(t)\,\mathrm{d}t,\\
 G_m(X)&=1+\int_a^X
     \frac{1-\mathrm{e}^{-2\kappa(X-t)}}{2\kappa}V_\alpha(t)G_m(t)\,\mathrm{d}t.
\end{align*}
On the straight segments the exponentials have modulus at most one.
The integral operators are contractions for small complex $\alpha$.
Their series and the differentiated equations give
\[
 F_m,G_m=1+O(|\alpha|^2/\kappa),\qquad F_m',G_m'=O(|\alpha|^2).
\]
Let $r_m$ be the prescribed value or derivative at $a$, and $Z_m=v_m(D)$.
Set $e_m=\exp(-\kappa(D-a))$ and $h_\alpha=d\alpha/(2(1+\alpha a))$.
For the two coefficients $c_m,d_m$ of this solution basis the second row, at $D$, is $(e_m,G_m(D))$, with right-hand side $\sqrt{w_\alpha(D)/w_\alpha(a)}Z_m$.
The first row, at $a$, is $(F_m(a),e_m)$ with datum $r_m$ for Dirichlet data, and
\[
 \left(-(1+h_\alpha/\kappa)F_m(a)+F_m'(a)/\kappa,\
        (1-h_\alpha/\kappa)e_m\right)
 \quad\text{with datum } r_m/\kappa
\]
for Neumann data.
Thus the inverse is uniformly bounded with off-diagonal entries $O(e_m)$.
With $b=0$ for Dirichlet and $b=1$ for Neumann data we obtain
\[
 |c_m|\le K_1(m^{-b}|r_m|+e_m|Z_m|),\qquad
 |d_m|\le K_1(e_m m^{-b}|r_m|+|Z_m|).
\]

First take $q=\xi$ constant with $|\xi|\le r_0\ll\zeta$.
The identity
\[
 \mathrm{e}^{-\kappa(X-a)}\mathrm{e}^{-\mathrm{i}mY}
 =\mathrm{e}^{-m(z-a)}\mathrm{e}^{(m-\kappa)(X-a)}
\]
and its three counterparts give exponential factors $\mathrm{e}^{-m(z-a)},\mathrm{e}^{-m(w-a)},\mathrm{e}^{-m(D-z)},\mathrm{e}^{-m(D-w)}$ times uniformly bounded factors since $m-\kappa=O(1/m)$.
Here $\Re w$ stays a fixed distance from $a,D$.
Only the first exponential lacks decay on the left edge, and it carries the coefficient $c_m$.
For Neumann data a partial derivative before substitution costs at most $O(m)$.
On either vertical edge each exponential is a single Fourier mode.
Orthogonality therefore bounds the required $H^s$ norms by $K_2(\|r\|_{H^s}+\|v(D,\cdot)\|_{L^2})$ plus the low initial data in the Neumann case.

Odd reflection makes the Dirichlet components vanish at $Y\in\pi\mathbb Z$, and even reflection does the same for the Neumann $Y$-derivatives.
Division by $\sin Y$ is removable there and bounded on both edges since $|\Im Y|\ge\zeta-r_0$.
The quotients in the statement have the required real symmetry by parity in $Y$.
The bounds hold in a complex neighborhood of $\alpha=0$.
Expanding in the constant $\xi$ by Cauchy's formula and substituting $q(z)$ in the resulting series proves analytic dependence by the algebra estimate.

The proof is complete.
\end{proof}

\subsection{The two graphs and the flux}

For Dirichlet data solve
\begin{equation}\label{eq:cav-Dgraph}
 (A/\sin Y)(X,Y)=0
 \quad\text{on \eqref{eq:cav-graph} with }q=q_j.
\end{equation}
At the reference field the quotient is $\sin(2X)$, so the derivative in $q_j$ is twice the identity.
For Neumann data, substitution of \eqref{eq:cav-reference} into the determinant in Lemma~\ref{lem:cav-extension} gives
\begin{equation}\label{eq:cav-Kstar}
 \begin{aligned}
 K_*&=\sin x\,(12\cos^2x\cos^2y+2\cos^2x+2\cos^2y-1),\\
 K_*(b_j,y)&=0,\qquad
 \partial_xK_*(b_j,y)=\sigma_j(1+14\cos^2y).
 \end{aligned}
\end{equation}
The last derivative is separated from zero on the real axis.
We must also account for its complex zeros.
Set $p^{(0)}=0$, $p^{(1)}(Y)=p_0+p_1\cos Y$, with $p_0,p_1$ real.
We solve
\begin{equation}\label{eq:cav-Kcorrected}
 K(X,Y)=p^{(j)}(Y)
 \quad\text{on \eqref{eq:cav-graph} with }q=q_j,\qquad j=0,1.
\end{equation}
The two coefficients in this equation will be set to zero in the final boundary map.
At the reference data $q_0=q_1=0$ and $p_0=p_1=0$.
By \eqref{eq:cav-Kstar}, with $Y_j=(z-b_j)/\mathrm{i}$, the derivative in $q_j$ is multiplication by
\[
 \sigma_j \mathfrak m(Y_j),\qquad \mathfrak m(Y)=1+14\cos^2Y.
\]
For $j=0$ there are no zeros on the closed strip.
For $j=1$ there are precisely two simple zeros modulo the period,
\[
 z_\pm=\pi-\rho\pm\mathrm{i}\pi/2.
\]
At these points the values of $\cos Y_1$ are opposite purely imaginary numbers of modulus $1/\sqrt{14}$.
Thus for every right-hand side in $\mathcal A_1^s$ a unique pair of real increments in $p_0,p_1$ cancels the two conjugate values of the numerator before division by $\mathfrak m(Y_1)$.
Point evaluation at these two points is bounded.
The quotient is holomorphic and division is bounded in both edge norms since the zeros lie strictly inside.
Consequently the derivative in $(q_1,p_0,p_1)$ is an isomorphism onto $\mathcal A_1^s$.

In both cases the implicit function theorem gives graphs depending real analytically on the data.
For real $y$ the corresponding equation in $x$ has a unique real solution $r_j(y)$ near $b_j$.
The real solutions are even, periodic and real analytic, including at $0,\pi$.
For $z$ in a small neighborhood of $\Re z=b_j$ the scalar equation on \eqref{eq:cav-graph} has a unique small root, uniformly by compactness modulo the period and the nonzero derivative on the reference line.
Substituting $z=r_j(y)+\mathrm{i}y$ gives
\begin{equation}\label{eq:cav-realcurve}
 q_j(r_j(y)+\mathrm{i}y)=r_j(y)-b_j,\qquad
 r_j'(y)=\frac{\mathrm{i}q_j'(r_j(y)+\mathrm{i}y)}
                {1-q_j'(r_j(y)+\mathrm{i}y)}.
\end{equation}
These curves stay strictly inside $\mathcal S_j$.
Cauchy estimates there and the implicit function theorem in $C^2([0,\pi])$ give the asserted dependence of the real graphs.
Evenness and periodicity yield $r_j'(0)=r_j'(\pi)=0$.

On \eqref{eq:cav-graph} with $q=q_j$ define
\begin{equation}\label{eq:cav-residual}
 N_j(z)=
 \begin{cases}
 V(X,Y)/\sin Y &\text{(Dirichlet)},\\
 A_X(X,Y)-\dfrac{\mathrm{i}q_j'(z)}{1-q_j'(z)}A_Y(X,Y)
      &\text{(Neumann)},
 \end{cases}
 \qquad \mathcal R_j(t)=\Im N_j(a+\mathrm{i}t).
\end{equation}
In the Neumann case the oddness of $A_Y$ and the factor $\mathrm{i}$ give the same real symmetry as in the Dirichlet case.
We can now define the map into $\mathcal Y$ in Proposition~\ref{prop:cav-selection} by
\[
 \mathcal B_\alpha(U)=
 \begin{cases}
 (\mathcal R_0,\mathcal R_1)&\text{(Dirichlet)},\\
 (\mathcal R_0,\mathcal R_1,p_0,p_1)&\text{(Neumann)}.
 \end{cases}
\]
Let $\mathcal F_0(f,g)=\mathcal B_0(U_{0,0}(f,g))$, so that $F^{\mathrm{cl}}(0,z)=\mathcal F_0((f_*,0)+z)$ on the subspace to be chosen.
The trace theorem, Lemma~\ref{lem:cav-extension} and the closed solution map give real analytic dependence, and $\mathcal F_0(f_*,0)=0$.

Suppose $\mathcal B_\alpha(U)=0$.
On the periodic region between $\Re z=a$ and the graph $z=r_j(y)+\mathrm{i}y$, the harmonic function $\Im N_j$ vanishes on both boundary components by \eqref{eq:cav-realcurve} and \eqref{eq:cav-residual}.
The maximum principle and holomorphicity imply $N_j\equiv c_j\in\mathbb R$.
In the Dirichlet case $A=0,\ V=c_j\sin y$ on the wall, so \eqref{eq:cav-wallflux} gives
\[
 \Phi_j=-c_j\int_0^\pi w_\alpha(r_j(y))\sin y\,
              (A_x-r_j'A_y)(r_j(y),y)\,\mathrm{d}y.
\]
At the reference field the integral equals $\pi$.
In the Neumann case $A_x-r_j'A_y=c_j$, and $p_0=p_1=0$ gives
\[
 V_x-r_j'V_y=c_j\frac{V_y/\sin y}{A_y/\sin y}.
\]
The denominator stays uniformly close to $-1$, including at the endpoints by even reflection and local $C^2$ convergence.
It follows that
\[
 \Phi_j=c_j\int_0^\pi w_\alpha(r_j(y))
 \left(A\frac{V_y/\sin y}{A_y/\sin y}-V\right)(r_j(y),y)\,\mathrm{d}y.
\]
At the reference field the integrand is $\sigma_j(1+2\cos^2 y)$, with integral $2\pi\sigma_j$.
Both cases therefore give $c_0=c_1=0$ when the common flux vanishes.

\subsection{Transmission between the two sections}

All derivatives below are evaluated at $(\alpha,f,g)=(0,f_*,0)$.
Set $L_j=b_j+\delta$.
At $x=0,\pi,C$ we need the values of the Dirichlet variations and the $x$-derivatives of the Neumann variations.
Both satisfy the same one-dimensional differential equation in each transverse mode.
Write $E,T$ for the diagonal multipliers carrying data at $0,C$, respectively, to $x=\pi$.
\begin{align}
 E_m&=\frac{\sinh((C-\pi)\kappa_m)}{\sinh(C\kappa_m)},&
 T_m&=\frac{\sinh(\pi\kappa_m)}{\sinh(C\kappa_m)}
       &&(m\ge3),\label{eq:cav-transfer}\\
 E_0&=\frac{\sin((C-\pi)\sqrt5)}{\sin(C\sqrt5)},&
 T_0&=\frac{\sin(\pi\sqrt5)}{\sin(C\sqrt5)},\nonumber\\
 E_1&=1,\quad E_2=-1,&T_1&=T_2=0.\nonumber
\end{align}
The denominator for $m=0$ is nonzero by irrationality of $\sqrt5$.
The zeroth mode occurs only in the Neumann problem.
For modes $1,2$ the longitudinal frequencies are $2,1$, so the values at $C$ equal those at zero and the multipliers from zero to $\pi$ are $1,-1$.
For $m\ge3$, the multipliers from the two ends $a,C$ to zero are
\begin{equation}\label{eq:cav-fromends}
 P_m=\frac{\sinh(C\kappa_m)}{\sinh((C+\delta)\kappa_m)},\qquad
 Q_m=\frac{\sinh(\delta\kappa_m)}{\sinh((C+\delta)\kappa_m)}.
\end{equation}
In particular $P_m\asymp\mathrm{e}^{-m\delta}$ and $Q_m=O(\mathrm{e}^{-m C})$.

\subsection{The Dirichlet linearization}\label{sec:cav-dinverse}

Let $\dot A,\dot V$ denote the Eulerian variations.
On the real wall, differentiation of \eqref{eq:cav-Dgraph} gives $\dot r_j=-\dot A(b_j,y)/(2\sin y)$.
Differentiating the first line of \eqref{eq:cav-residual} therefore gives
\begin{equation}\label{eq:cav-dirvariation}
 \begin{aligned}
 P_j^*(y)&=\dot V(b_j,y)-\sigma_j\cos y\,\dot A(b_j,y),\\
 \dot{\mathcal R}_j(t)&=\Im\frac{P_j^*(t+\mathrm{i}L_j)}{\sin(t+\mathrm{i}L_j)}.
 \end{aligned}
\end{equation}
Write $R_{j,m}$ for the coefficient of $\sin(my)$ in $P_j^*$.
Here $V_x(b_j,y)=\sigma_j\sin(2y)$ at the reference field and $Y=t+\mathrm{i}L_j$ on the left edge at $q_j=0$.
The first sine mode drops out.
The remaining coefficients, with squared norm
\[
 \sum_{m\ge2} m^{2s}\mathrm{e}^{2mL_j}|R_{j,m}|^2 ,
\]
map isomorphically onto $H^s_{\mathrm{odd}}$ by \eqref{eq:cav-dirvariation}.
Boundedness follows by multiplication on the shifted edge.
For the inverse, given $\sum_{l\ge1}v_l\sin(lt)$, take
\[
 -\sin Y\sum_{l\ge1}\frac{v_l\cos(lY)}{\sinh(lL_j)}
\]
and delete its first sine mode.
This inverse is bounded in the indicated norm.
Indeed the quotient by $\sin Y$ is even and real on the real axis, and a real constant is the entire kernel of taking its imaginary part on the shifted edge.

Restrict both components of $\dot f$ to modes $m\ge3$.
The derivative on the moving wall at $C$ is
\[
 (\dot A,\dot V)(C,y)=(h,\cos y\,h),\qquad h=-2\sin y\,\dot g.
\]
This follows by differentiating the zero trace on the support of $\dot g$, away from the corners.
Write $h_m$ for its sine coefficients, $h_0=0$ and $l_m=(h_{m-1}+h_{m+1})/2$.
Denote the two coefficients at $x=0$ by $a_m,v_m$.
At $m=1,2$ we have $a_m=h_m,\ v_m=l_m$.
For $m\ge3$, \eqref{eq:cav-fromends} gives
\[
 (a_m,v_m)=P_m(\dot f_A,\dot f_V)_m+Q_m(h_m,l_m).
\]
Thus for fixed $h$ the high coefficients at zero can be prescribed freely in the space of order $s$ with weight $\mathrm{e}^{m\delta}$, with bounded recovery of $\dot f$.
At $x=\pi$ the coefficients are $E_m(a_m,v_m)+T_m(h_m,l_m)$.

For $m\ge3$ the first wall gives $v_m=R_{0,m}+(a_{m-1}+a_{m+1})/2$.
Substitution at the second wall yields
\begin{equation}\label{eq:cav-dirrec}
 \sum_{l=m\pm1}(E_m+E_l)a_l
 =2(R_{1,m}-E_mR_{0,m})-\sum_{l=m\pm1}(T_m+T_l)h_l.
\end{equation}
For $m\ge4$ divide by $E_m+E_{m-1}$.
The coefficient of $a_{m+1}$ then lies in $(0,1)$, since $E_m$ decreases strictly for $m\ge3$.
The shift by two has norm at most $\mathrm{e}^{-2\delta}$ in the weighted space for the sequence starting at $a_3$.
The right side after division belongs to that space with norm bounded by a constant times the sum of the two data norms and $\|h\|_{L^2}$.
Indeed $E_m\asymp\mathrm{e}^{-\pi m}$ and $T_m\asymp\mathrm{e}^{-(C-\pi)m}$.
The Neumann series now gives all $a_m$, $m\ge3$.

There remain three real equations,
\begin{equation}\label{eq:cav-dirlow}
 \begin{aligned}
 2R_{0,2}&=h_3-a_3,\\
 2R_{1,2}&=E_3a_3+(T_3-1)h_3,\\
 2(R_{1,3}-E_3R_{0,3})&=(E_3+T_3-1)h_2+(E_3+E_4)a_4+(T_3+T_4)h_4.
 \end{aligned}
\end{equation}
First allow arbitrary $h\in L^2(0,\pi)$ in these linear equations.
Since $E_3+T_3<1$ by strict superadditivity of $\sinh$ on the positive half-line, the first two rows determine $h_3,a_3$.
The response of $a_3$ to the fifth sine mode, computed from \eqref{eq:cav-dirrec} at $m=6,4$, is
\[
 \frac{\partial a_3}{\partial h_5}=
 \frac{E_4+E_5}{E_3+E_4}
 \left(\frac{T_5+T_6}{E_5+E_6}-\frac{T_4+T_5}{E_4+E_5}\right)<0.
\]
The two fractions in parentheses are weighted averages of consecutive terms of the strictly decreasing sequence $T_m/E_m$.
The second sine mode enters only the last equation of \eqref{eq:cav-dirlow}, with nonzero coefficient.
The three directions $\sin(my)$, $m=2,3,5$, thus give an invertible matrix.

By continuity in $L^2$, replacing all three directions by $\chi_0(y)\sin(my)$ preserves invertibility when $0\le\chi_0\le1$ is smooth, compactly supported in $(0,\pi)$ and equal to one except near the endpoints.
Choose $I$ containing its support and reserve a disjoint interval $I_{\mathrm{o}}$ with positive distance from $I$.
Take
\[
 G=\operatorname{span}_{\mathbb R}
 \left\{-\frac{\chi_0(y)\sin(my)}{2\sin y}:m=2,3,5\right\}.
\]
With the stated restriction on $\dot f$, the product of its space and $G$ gives $Z$.
Solving \eqref{eq:cav-dirlow} after the elimination above and then recovering the auxiliary data proves the isomorphism in Proposition~\ref{prop:cav-selection} for Dirichlet data.

\subsection{The Neumann linearization}\label{sec:cav-ninverse}

Use $g$ also for an infinitesimal displacement at $x=C$.
Write
\[
 a_j(y)=\dot A_x(b_j,y),\qquad v_j(y)=\dot V_x(b_j,y).
\]
The dot denotes an Eulerian derivative in the fixed part of the rectangle.
Define the real differential operators
\begin{equation}\label{eq:cav-PQ}
 \mathsf P h=4\cos y\,h-\sin y\,h',\qquad
 \mathsf Q h=\cos(2y)\,h-2\sin(2y)\,h'.
\end{equation}
If the displaced graph $x=b_j+h(y)$ were a Neumann wall, its linearized condition would be
\[
 (a_j,v_j)=(\mathsf P h,\sigma_j\mathsf Q h).
\]
At the wall $x=C$ the same calculation gives $(\dot A_x,\dot V_x)=(\mathsf P g,\mathsf Q g)$ for a displacement $g$, since $M$ is even.
This shape derivative can also be obtained by differentiating the pullback variational identity and subtracting the derivative of the coordinate change.
The support of $g$ is separated from the corners, so differentiation of the classical boundary condition on its support is justified by local regularity.

For the linearized selection map, write $h_j=\dot r_j$.
Equations \eqref{eq:cav-Kcorrected} and \eqref{eq:cav-residual} give
\begin{equation}\label{eq:cav-selection}
 \begin{aligned}
 v_j-4\sigma_j\cos y\,a_j+\sigma_j \mathfrak m(y)h_j
    &=\dot p^{(j)}(y),\\
 \dot N_j(b_j+\mathrm{i}y)&=a_j-\mathsf P h_j.
 \end{aligned}
\end{equation}
The coefficients of $\dot p^{(1)}$ are fixed by cancellation at the two zeros as above.
In the second identity the derivative of the evaluation point contributes nothing because $N_j$ vanishes identically at the reference field.
The operation producing $\dot{\mathcal R}_j$ from the second line of \eqref{eq:cav-selection} is continuation to $y=t+\mathrm{i}L_j$ followed by taking the imaginary part.
In particular, on a cosine it gives
\begin{equation}\label{eq:cav-sinhs}
 \cos(my)\longmapsto -\sinh(mL_j)\sin(mt).
\end{equation}

\begin{proposition}\label{prop:cav-fredholm}
The map $D_f\mathcal F_0:\mathcal X\to\mathcal Y$ is Fredholm over the reals.
\end{proposition}

\begin{proof}
For the variation $r=(r_A,r_V)$ of the datum \eqref{eq:cav-virtual}, with $g=0$, the $m$-th cosine coefficients of $(a_j,v_j)$ for $m\ge3$ are those of $r$ multiplied by
\[
 \frac{\sinh(\kappa_m(C-b_j))}{\sinh(\kappa_m(C+\delta))}
  =\mathrm{e}^{-mL_j}\big(1+O(1/m)\big).
\]
This follows by solving the scalar equation for the $x$-derivative.
Let $\Pi_-$ denote projection onto the strictly negative Fourier frequencies on $\mathbb T$.
At $t+\mathrm{i}L_j$ the continued pair equals $\Pi_- r$ modulo a compact operator from $\mathcal X$ to $H^s(\mathbb T;\mathbb C^2)$.
Indeed the negative frequencies have error $O(1/m)$, the positive frequencies decay exponentially and the first three modes contribute finite rank.

Put $S_j=\sin(t+\mathrm{i}L_j)$, $C_j=\cos(t+\mathrm{i}L_j)$ and $\mathfrak m_j=1+14C_j^2$.
By \eqref{eq:cav-selection} the principal term is
\begin{equation}\label{eq:cav-symbol}
 D_f(\mathcal R_0,\mathcal R_1)r
   =\Im\big(\mathsf A(t)\Pi_- r'\big)+\mathcal K r,
 \quad
 \mathsf A=
 \begin{pmatrix}
  4S_0C_0/\mathfrak m_0&-S_0/\mathfrak m_0\\
  4S_1C_1/\mathfrak m_1&S_1/\mathfrak m_1
 \end{pmatrix},
\end{equation}
where $\mathcal K:\mathcal X\to(H_{\mathrm{odd}}^{s-1})^2$ is compact.
Terms where the derivative falls on a coefficient are bounded into order $s$, the two interpolation coefficients have finite rank and differentiating the compact error above preserves compactness into order $s-1$.
We have
\[
 \det\mathsf A=\frac{4S_0S_1(C_0+C_1)}{\mathfrak m_0\mathfrak m_1},\quad
 C_0+C_1=2\cosh((L_1-L_0)/2)\cos(t+\mathrm{i}(L_0+L_1)/2).
\]
Neither $S_j$ vanishes, and $L_0<\rho<L_1$ ensures that neither $\mathfrak m_j$ vanishes.
Thus the determinant is nonzero on the whole circle.

For a real odd input $u$, the identities $\mathsf A(-t)=-\overline{\mathsf A(t)}$ and $(\Pi_-u)(-t)=-\overline{(\Pi_-u)(t)}$ show that the imaginary part in \eqref{eq:cav-symbol} is real and odd.
Negative Fourier coefficients identify real odd functions with sequences of purely imaginary coefficients supported on the negative integers.
On this real space the negative projection of $u\mapsto\Im(\mathsf A\Pi_-u)$ is, modulo a compact operator, $\Pi_-\mathsf B\Pi_-$, with $\mathsf B=\mathsf A/(2\mathrm{i})$.
Indeed the term from complex conjugation goes from positive to negative frequencies through a smooth multiplier.
Such a term is compact, as is seen by approximation by trigonometric polynomials in a sufficiently high smooth norm.
Both $\mathsf B$ and $\mathsf B^{-1}$ have real Fourier coefficients, so their compressed multipliers preserve the real sequence space.
The two products of $\Pi_-\mathsf B\Pi_-$ and $\Pi_-\mathsf B^{-1}\Pi_-$ equal the identity modulo compact operators by the same argument.
Finally, differentiation from $H_{\mathrm{even}}^s$ onto $H_{\mathrm{odd}}^{s-1}$ has only constants in its kernel.
Adding the two real outputs $p_0,p_1$ preserves the Fredholm property.
\end{proof}

\begin{proposition}\label{prop:cav-onto}
There is a finite-dimensional real subspace $G\subset C_c^\infty(I;\mathbb R)$ such that $D_{f,g}\mathcal F_0:\mathcal X\times G\to\mathcal Y$ is onto.
Its restriction to a closed complement of its kernel is an isomorphism.
\end{proposition}

\begin{proof}
We first allow all directions $g\in C_c^\infty(I;\mathbb R)$.
Let $\Lambda\in\mathcal Y^*$ annihilate the range.
We will show that $\Lambda=0$.
In this proof a coefficient of order $m$ refers to the expansion in $1,\cos y,\cos(2y),\ldots$, without normalization.

For either $j$, use \eqref{eq:cav-selection} to map an arbitrary pair of even trigonometric polynomials $(a,v)$ to the corresponding linearized outputs on that section alone, including the two real interpolation coefficients for $j=1$.
Denote this map by $\mathcal D_j$, with all other coordinates of $\mathcal Y$ filled by zeros.
The formula is well defined for independent polynomial pairs, since the interpolation removes the two poles for $j=1$.
Let
\[
 X_{j,m}=\Lambda \mathcal D_j(\cos(my),0),\qquad
 Y_{j,m}=\Lambda \mathcal D_j(0,\cos(my)).
\]
Let $X_j=(X_{j,m})_{m\ge0}$ and $Y_j=(Y_{j,m})_{m\ge0}$.
On the shifted edge the functions $1/\mathfrak m$ and their derivatives are bounded.
The evaluation points used for interpolation are strictly inside the corresponding strip.
Consequently for some $s_0$ and $K_1$
\begin{equation}\label{eq:cav-dualbound}
 |X_{j,m}|+|Y_{j,m}|
 \le K_1(1+m)^{s_0}\mathrm{e}^{L_j m}.
\end{equation}
The same formulas act by convergent Fourier pairing on data decaying with any exponential rate strictly greater than $L_j$.

For every even trigonometric polynomial $h$,
\begin{equation}\label{eq:cav-fake}
 \mathcal D_j(\mathsf P h,\sigma_j\mathsf Q h)=0.
\end{equation}
Indeed $\mathsf Q h-4\cos y\,\mathsf P h=-\mathfrak m(y)h$, so $h_j=h$ and $\dot p^{(j)}=0$ solve \eqref{eq:cav-selection}, and the second line vanishes.
This test concerns the kernel of $\mathcal D_j$ and does not require independent physical displacement of the two sections.

Write $x_m=X_{1,m}$, $y_m=Y_{1,m}$.
The multipliers in \eqref{eq:cav-transfer} applied to the two normal derivatives give
\begin{equation}\label{eq:cav-pairtransfer}
 (a_1,v_1)=E(a_0,v_0)+T(\mathsf P g,\mathsf Q g).
\end{equation}
At $m=1,2$ the longitudinal frequencies are $2,1$, respectively.
Propagation from $0$ to $\pi$ multiplies the derivative by $1,-1$, and propagation to $C$ preserves it.
Thus on those two modes $(a_0,v_0)_m=(\mathsf P g,\mathsf Q g)_m$.

For $g=0$, the auxiliary datum generates an arbitrary pair of coefficients at $x=0$ in each mode except $1,2$.
For $m\ge3$ the multiplier is $\sinh(C\kappa_m)/\sinh((C+\delta)\kappa_m)$, and for $m=0$ the analogous sine quotient is nonzero.
Testing with one mode at a time gives
\begin{equation}\label{eq:cav-firstdual}
 X_0=-Ex+\lambda,\qquad Y_0=-Ey+\mu,
\end{equation}
where $\lambda,\mu$ are supported on $\{1,2\}$.
For a variation of $g$ alone the coefficients at $x=0$ have high-mode multiplier $\sinh(\delta\kappa_m)/\sinh((C+\delta)\kappa_m)$ on $(\mathsf P g,\mathsf Q g)$.
Thus the exponential decay justifies using \eqref{eq:cav-dualbound} termwise in \eqref{eq:cav-pairtransfer}.

For sequences indexed by nonnegative integers set
\[
 \begin{aligned}
 (\mathcal L_1 u)_m&=(4+m)u_{|m-1|}+(4-m)u_{m+1},\\
 (\mathcal L_2 u)_m&=(1+2m)u_{|m-2|}+(1-2m)u_{m+2}.
 \end{aligned}
\]
These are twice the pairings with $\mathsf P\cos(my)$ and $\mathsf Q\cos(my)$, respectively.
From \eqref{eq:cav-fake} on the second and first sections, then from \eqref{eq:cav-pairtransfer} and \eqref{eq:cav-firstdual} for the remote wall, we obtain
\begin{equation}\label{eq:cav-threerows}
 \begin{aligned}
 \mathcal L_1 x-\mathcal L_2 y&=0,\\
 \mathcal L_1(-Ex+\lambda)+\mathcal L_2(-Ey+\mu)&=0,\\
 \mathcal L_1(Tx+\lambda)+\mathcal L_2(Ty+\mu)&=0.
 \end{aligned}
\end{equation}
For the last identity we initially know only that the functional of $g$ vanishes for tests supported in $I$.
Let $H_m$ denote half the left side of the third row at index $m$.
These numbers decay exponentially by \eqref{eq:cav-dualbound} and \eqref{eq:cav-transfer}, since $(M-1)\pi>L_1$.
Expanding each test $g$ in cosines shows that the functional is integration against the analytic function
\[
 \frac{H_0}{\pi}+\frac2\pi\sum_{m\ge1}H_m\cos(my).
\]
It vanishes on $I$, hence on the entire interval, which proves the last identity at every index.

For $m\ge5$ write $h=m+1,\ b=m-1,\ u=m+2,\ v=m-2$.
Put $C_j'=(1,E_j,T_j)^\top$ and $D_j'=(-1,E_j,T_j)^\top$, where the primes here distinguish the column vectors from scalar coefficients.
After changing the sign of the second row, \eqref{eq:cav-threerows} at index $m$ becomes
\begin{equation}\label{eq:cav-columns}
 (4-m)x_h C_h'+(4+m)x_b C_b'
 +(1-2m)y_u D_u'+(1+2m)y_v D_v'=0.
\end{equation}
For $j=u,v$ the relevant determinants are
\[
 \Delta_j=\det(C_h',C_b',D_j')
  =(E_b-E_h)(T_j+T_h)-(T_b-T_h)(E_j+E_h).
\]
To keep the estimates uniform down to $v=3$, note that $1<\kappa_{j+1}-\kappa_j<3/2$ for $j\ge3$.
This follows from concavity of $\sqrt{t^2-5}$ and the first difference $\sqrt{11}-2$.
The hyperbolic quotients give
\[
 \tfrac12\mathrm{e}^{-\pi\kappa_j}\le E_j\le2\mathrm{e}^{-\pi\kappa_j},
 \qquad
 \tfrac12\mathrm{e}^{-(M-1)\pi\kappa_j}\le T_j\le2\mathrm{e}^{-(M-1)\pi\kappa_j}.
\]
In particular $E_h/E_b\le4\mathrm{e}^{-2\pi}$, $E_v/E_b\le4\mathrm{e}^{3\pi/2}$, and $T_b/T_v\le4\mathrm{e}^{-(M-1)\pi}$.
The coefficients $E_j,T_j$ decrease with $j\ge3$, as follows also from these bounds.
Hence
\begin{align*}
 \frac{\Delta_v}{E_bT_v}
 &\ge1-4\mathrm{e}^{-2\pi}
    -4\mathrm{e}^{-(M-1)\pi}(4\mathrm{e}^{3\pi/2}+4\mathrm{e}^{-2\pi})>\tfrac12,\\
 |\Delta_u|&\le E_b(T_u+T_h)+T_b(E_u+E_h)
              \le 10\mathrm{e}^{-2\pi}E_bT_b.
\end{align*}
For the last estimate use $T_h/T_b\le4\mathrm{e}^{-2(M-1)\pi}$ and $E_u\le E_h$.
Taking the determinant of \eqref{eq:cav-columns} with the first two columns yields
\begin{equation}\label{eq:cav-iterate}
 |y_{m-2}|\le 80\mathrm{e}^{-(M+1)\pi}|y_{m+2}|.
\end{equation}
Our choice $M=6$ gives $80\mathrm{e}^{-(M-3)\pi+4\delta}<1$ uniformly for $0<\delta<\rho/2$.
Multiplying \eqref{eq:cav-iterate} by $\mathrm{e}^{-L_1(m-2)}$ gives a strict contraction toward higher indices.
By \eqref{eq:cav-dualbound} the weighted coefficients grow at most polynomially, so iteration gives $y_j=0$ for every $j\ge3$.
The first two columns in \eqref{eq:cav-columns} are independent because $\Delta_v\ne0$.
Thus $x_j=0$ for every $j\ge4$.

The first row of \eqref{eq:cav-threerows} at indices zero through four gives
\[
 \begin{aligned}
  8x_1&=2y_2,& 3x_2+5x_0&=3y_1,& 2x_3+6x_1&=5y_0,\\
  x_2&=y_1,& 8x_3&=9y_2.
 \end{aligned}
\]
Subtracting the second row of \eqref{eq:cav-threerows} from the third eliminates the two sequences supported on the resonant modes.
The resulting equation at index four is
\[
 8(E_3+T_3)x_3-9y_2=0.
\]
Since $E_3+T_3<1$ by strict superadditivity of $\sinh$ on the positive half-line, $x_3=y_2=0$.
Substitution gives $x_1=y_0=x_0=0$, leaving only $x_2=y_1$.
This pair satisfies the last two rows with $\lambda=\mu=0$ because $E_1=1$, $E_2=-1$ and $T_1=T_2=0$.
The remaining equation is $\mathcal L_1\lambda+\mathcal L_2\mu=0$.
At indices zero, four and three it gives, respectively,
\[
 8\lambda_1+2\mu_2=0,\qquad 9\mu_2=0,\qquad
 7(\lambda_2+\mu_1)=0.
\]
Thus $\lambda_1=\mu_2=0$ and $\lambda_2=-\mu_1$.

By \eqref{eq:cav-firstdual}, each functional $\Lambda \mathcal D_j$ on polynomial pairs $(a,v)$ is now a multiple of $a_2-\sigma_j v_1$, with subscripts denoting cosine coefficients.
These are precisely the two linearized flux constraints.
Indeed at $x=b_j$ the derivative of the rightward planar flux equals $-\sigma_j(\pi/2)(a_2-\sigma_jv_1)$.
Taking $a=1$ and $v=4\sigma_j\cos y$ in \eqref{eq:cav-selection} gives $h_j=0$, zero interpolation coefficients and constant $\dot N_j=1$.
Hence $\mathcal D_j(a,v)=0$, whereas $a_2-\sigma_jv_1=-4$.
Both multiples must vanish.

Finally, for an arbitrary even trigonometric polynomial $r$, take
\[
 a=r,\qquad v=4\sigma_j\cos y\,r+p^{(j)}(y),
\]
where $p^{(0)}=0$ and $p^{(1)}$ is any real linear combination of $1,\cos y$.
Then \eqref{eq:cav-selection} has $h_j=0$ and the specified interpolation coefficients.
By \eqref{eq:cav-sinhs}, the images of these tests span both odd trigonometric polynomial spaces and the two scalar coordinates.
Density gives $\Lambda=0$.

Proposition~\ref{prop:cav-fredholm} gives a closed range of finite codimension for $D_f\mathcal F_0$.
Projecting the dense combined range to the finite-dimensional quotient, we can select finitely many directions in $C_c^\infty(I;\mathbb R)$ whose images span that quotient.
Their span is the desired $G$.
The enlarged operator is Fredholm and onto, so its restriction to the orthogonal complement of the kernel is an isomorphism.
\end{proof}

Taking the complement in Proposition~\ref{prop:cav-onto} as $Z$ completes the Neumann case and hence the proof of Proposition~\ref{prop:cav-selection}.

\section{Coupling the cavity to the exterior}\label{app:channel}

We prove Lemma~\ref{lem:cav-coupling}.
Truncate the exterior by a ball $B_L$ centered at the origin and containing $\overline P$, imposing the exact outgoing Dirichlet-to-Neumann condition on the scattered field there.
For $n\ge3$ we use the invariant subspace of the full exterior $H^1$ space and divide the physical forms by $c_\alpha=|\mathbb S^d|R^d$.
For $n=2$ take the entire space and $c_0=1$.
Denote the resulting exterior space by $\mathcal H_e$ and put
\[
 \mathcal H=H^1(Q_0;\mathbb C)\oplus\mathcal H_e,\qquad
 \mathcal H_e\subset H^1(B_L\setminus\overline P;\mathbb C).
\]
We use the pullback from Section~\ref{sec:cav-geometry} in the first factor.
For $n\ge3$ the normalized physical integrals in the cavity and channel are exactly the meridian integrals with weight $w_\alpha$.
Locally at both mouths this weight is bounded above and below by positive constants, so the local meridian $H^1$ norms obey the ordinary two-dimensional trace estimates.
At the axis we retain the original $n$-dimensional norm.
An invariant weak equation against invariant tests gives the full weak equation by averaging each test over $O(n-1)$.

For Dirichlet data the corrections have zero trace on all solid walls and on the auxiliary section, with the two mouths treated as interfaces.
All $C^1$ estimates below are local in $\lambda=(f,g,\tau)$, with $g\in G$, in the operator norm for the derivatives.
We hold $\alpha$ fixed and do not differentiate in $\varepsilon$.
On the disconnected cavity and exterior the solution at zero width consists of $U_{\mathrm{in}}$ and $\exp(\mathrm{i}\tau)W$.
The closed resolvents are uniformly bounded on a neighborhood of the closed branch by \eqref{eq:cav-nonres}, the perturbation argument in Section~\ref{sec:cav-geometry} and exterior uniqueness.

\subsection{The Neumann channel}

We first prove
\begin{equation}\label{eq:cav-H1}
 \|U_{\alpha,\varepsilon}-U_{\alpha,0}\|_{C^1_\lambda(\mathcal H)}
    =O_\alpha(\varepsilon^{3/4}),
\end{equation}
where the norm compares the two restrictions after pullback and $U_{\alpha,0}$ includes the disconnected exterior field.
Put $a_*=a(z)$, $b_*=\mathrm{e}^{\mathrm{i}\tau}b$ as in \eqref{eq:cav-mouthdata}.
In the channel set $t=x-C$ and $\varpi(t)=w_\alpha(C+t)$.
Denote the two end traces by $h_-,h_+$.
Write $z_m=(a_m,b_m)^\top$ for their coefficients in the Neumann cosine basis of $I_\varepsilon$, orthonormal for $\,\mathrm{d}y/(2\varepsilon)$ with constant mode one.
The weight is independent of $y$.
For $\mu_m=m\pi/(2\varepsilon)$ the channel equation and the matrix of outward conormal derivatives are
\begin{equation}\label{eq:cav-tubeODE}
 \begin{aligned}
  (\varpi v_m')'+(5-\mu_m^2)\varpi v_m&=0,\qquad
   (v_m(0),v_m(\ell))=(a_m,b_m),\\
  \mathsf{D}_m z_m&=(-\varpi(0)v_m'(0),\,\varpi(\ell)v_m'(\ell))^\top.
 \end{aligned}
\end{equation}
These real matrices are symmetric by Green's formula.
The solution of the mean equation with end values $0,1$ is $s_\alpha(t)/s_\alpha(\ell)$.
Consequently
\[
 \beta_\alpha=-(\mathsf{D}_0)_{12}=1/s_\alpha(\ell)>0.
\]
For $m\ge1$, put $\gamma_m=(\mu_m^2-5)^{1/2}$, which is positive for small $\varepsilon$.
The form of $\mathsf{D}_m$ is the minimum of $\int_0^\ell\varpi(|v'|^2+\gamma_m^2|v|^2)\,\mathrm{d}t$ over functions with the given endpoint values.
Comparing with the unweighted minimum, whose two eigenvalues are $\gamma_m\tanh(\gamma_m\ell/2)$ and $\gamma_m\coth(\gamma_m\ell/2)$, gives
\begin{equation}\label{eq:cav-Dhigh}
 c\,m\varepsilon^{-1}\operatorname{Id}\ \le \mathsf{D}_m\le C_1 m\varepsilon^{-1}\operatorname{Id}
 \qquad (m\ge1).
\end{equation}
For the left trace, even extension after rescaling to the unit interval gives
\begin{equation}\label{eq:cav-trace}
 \sum_{m\ge1}m|a_m|^2
 \le C_1\int_{I_\varepsilon}\int_{I_\varepsilon}
   \frac{|h_-(y)-h_-(y')|^2}{|y-y'|^2}\,\mathrm{d}y\,\mathrm{d}y'.
\end{equation}
The same estimate holds for the right trace.
Indeed the reflected distances in the periodic seminorm dominate $|y-y'|$, and this seminorm is scale invariant.
The bound also proves convergence in $H^1(T_\varepsilon)$ of the channel solution, by the energy identity for each high mode and the bounded solution operator for the constant mode.

Let $A_0(g)$ denote the disconnected variational operator on $\mathcal H$, using the form with volume terms $\nabla U\cdot\nabla\overline{\psi}-5U\overline{\psi}$ in physical coordinates, subtracting the outgoing boundary form on $\partial B_L$ and using the normalization $c_\alpha^{-1}$.
The exterior load is the pairing with $c_\alpha^{-1}(\partial_r-\mathcal T_L)\mathrm{e}^{\mathrm{i}\tau}u^i$, where $\mathcal T_L$ is the outgoing map.
The left load is the weighted load in Section~\ref{sec:cav-geometry}.
The disconnected operator at the chosen $g=g_\alpha$, the second component of $(f_*,0)+z(\alpha)$, is invertible by the closed cavity construction and exterior uniqueness with the Fredholm alternative.
It satisfies a G{\aa}rding inequality with a compact lower-order term.
In fact, the spherical outgoing map has degree-$q$ eigenvalues
\[
 k_0\frac{H^{(1)\prime}_{q+d/2}(k_0L)}{H^{(1)}_{q+d/2}(k_0L)}
       -\frac{d}{2L}=-\frac{q+d}{L}+O(q^{-1})
       \qquad(q\to\infty)
\]
by separation of variables and the fixed-argument expansions in~\cite{olver2010nist}.
The $L^2$ trace on the sphere is compact.
These estimates restrict to the invariant subspace.

Integration by parts in the channel adds the two forms
\begin{align*}
 P_\varepsilon(U,\psi)&=2\varepsilon\sum_{m\ge1}
       (\mathsf{D}_mz_m(U))\cdot\overline{z_m(\psi)},\\
 Q_\varepsilon^{\,0}(U,\psi)&=2\varepsilon(\mathsf{D}_0z_0(U))\cdot\overline{z_0(\psi)}.
\end{align*}
Conversely, adjoining the channel solution to a solution of the reduced problem gives the global weak solution.
The traces match and the two forms give exactly the channel contribution for every test function.
Thus we need to invert $A_\varepsilon(g)=A_0(g)+P_\varepsilon+Q_\varepsilon^{\,0}$.

By \eqref{eq:cav-trace}, $P_\varepsilon$ is nonnegative and uniformly bounded.
For every fixed $\psi\in\mathcal H$ we have $P_\varepsilon(\psi,\psi)\to0$ by absolute continuity of the integral on the right of \eqref{eq:cav-trace}.
The trace embedding into $L^4$ gives
\[
 |z_0(\psi)|\le C_2\varepsilon^{-1/4}\|\psi\|_{\mathcal H},\qquad
 \|Q_\varepsilon^{\,0}\|\le C_3\varepsilon^{1/2}.
\]
At $g=g_\alpha$ the operators $A_\varepsilon(g_\alpha)$ are Fredholm of index zero by the G{\aa}rding inequality, since the high-mode form is nonnegative and the mean form is of finite rank.
If the uniform lower bound failed, unit vectors with residuals tending to zero along $\varepsilon\downarrow0$ would have a weakly converging subsequence.
For fixed $\psi$ the term $P_\varepsilon(U,\psi)$ tends to zero by Cauchy--Schwarz for the nonnegative form.
The weak limit therefore lies in the kernel of $A_0(g_\alpha)$, hence vanishes.
Compactness of the lower-order terms and the same G{\aa}rding inequality contradict the unit norms.
Since the two added forms are independent of $g$, norm continuity of $A_0(g)$ gives uniform invertibility throughout a smaller fixed neighborhood.

For the rest of this subsection abbreviate $U_{\alpha,\varepsilon}$ to $U_\varepsilon$.
The closed solution and its first parameter derivatives have uniformly bounded $C^1$ norms near the mouths by smooth local Neumann boundary estimates on the fixed patches, applied also to the differentiated solutions.
In these neighborhoods the equations and the homogeneous boundary conditions do not vary with the parameters.
For any such field $Z$, \eqref{eq:cav-trace} gives $P_\varepsilon(Z,Z)^{1/2}=O(\varepsilon)$, and $\|Q_\varepsilon^{\,0}Z\|_{\mathcal H^*}=O(\varepsilon^{3/4})$.
Applying the uniform inverse to
\[
 A_\varepsilon(g)(U_\varepsilon-U_0)=-(P_\varepsilon+Q_\varepsilon^{\,0})U_0
\]
and differentiating the identity gives \eqref{eq:cav-H1}, since $D_\lambda A_\varepsilon=D_\lambda A_0$ is uniformly bounded.
The $L^4$ trace estimate applied once more gives $(a_0,b_0)=(a_*,b_*)+O_{C^1_\lambda}(\varepsilon^{1/2})$ for the two mean channel coefficients.
Here the subscripts on $a_m,b_m$ denote transverse modes, independently of the wall positions in Section~\ref{sec:cav-geometry}.

For the rightward flux \eqref{eq:cav-J} use the negative of the first row of \eqref{eq:cav-tubeODE}.
Divide the flux by $2\varepsilon$ to account for the normalization of the cosine basis.
The diagonal contribution of the mean mode is real.
Its off-diagonal contribution is $\beta_\alpha\Im(\overline{a_0}b_0)$.
To bound all the other modes, the estimates above show that
\[
 P_\varepsilon(Z,Z)^{1/2}=O_\alpha(\varepsilon^{3/4})
\]
for $Z=U_\varepsilon$ and for each first derivative in a unit parameter direction.
Indeed this follows by adding the estimate for the closed solution to \eqref{eq:cav-H1} and using uniform boundedness of $P_\varepsilon$.
By \eqref{eq:cav-Dhigh} and Cauchy--Schwarz,
\[
 \left|\sum_{m\ge1}\overline{a_m(\psi)}\,(\mathsf{D}_mz_m(Z))_1\right|
 \le \frac{C_4}{2\varepsilon}P_\varepsilon(\psi,\psi)^{1/2}P_\varepsilon(Z,Z)^{1/2}.
\]
Here the subscript $1$ means the first entry of the column.
Thus the high modes and their first derivatives contribute $O_\alpha(\varepsilon^{1/2})$ to the flux per unit width.
This proves \eqref{eq:cav-power} with $\gamma_\varepsilon=2\varepsilon$ and $\beta=\beta_\alpha=1/s_\alpha(\ell)>0$.

\subsection{The Dirichlet channel}

In the channel and near the two mouths use $\widetilde U=\sqrt{w_\alpha}\,U$.
It solves $(\Delta+5-V_\alpha)\widetilde U=0$, with $V_\alpha$ from \eqref{eq:cav-conjugate}.
The zero side values are unchanged and
\[
 \Im(\overline{\widetilde U}\,\partial_x\widetilde U)
 =w_\alpha\Im(\overline U\,\partial_x U).
\]
Matching the traces and the sum of the two outward derivatives of $\widetilde U$ is equivalent to the corresponding transmission conditions for $U$, since the derivatives of the weight cancel at each interface.

Put $t=(y-y_*)/\varepsilon$ and $\lambda_m=m\pi/2$.
The functions $\phi_m(t)=\sin(\lambda_m(t+1))$, $m\ge1$, are orthonormal for $\mathrm{d}t$ on $(-1,1)$.
For the end traces use the space
\[
 \mathcal E=\left\{v=\sum_{m\ge1}v_m\phi_m:
             \|v\|_{\mathcal E}^2=\sum_{m\ge1}\lambda_m|v_m|^2<\infty\right\},
 \qquad \Lambda\phi_m=\lambda_m\phi_m.
\]
The harmonic extension $\sum v_m\mathrm{e}^{-\lambda_m s}\phi_m(t)$ into the half-strip $s>0$ has Dirichlet energy $\|v\|_{\mathcal E}^2$.
Extend it by zero beyond the lateral walls.
If $\mathcal G$ denotes the half-plane Dirichlet-to-Neumann operator applied after zero extension of the trace and restricted back to $(-1,1)$, energy minimization gives $0\le\mathcal G\le\Lambda$ as forms on $\mathcal E$.

\subsubsection{Transmission through the channel}

Let $u,v\in\mathcal E$ be the left and right traces of $\widetilde U$ in the variable $t$.
With $\xi_m=\lambda_m/\varepsilon$, let $\mathsf D_m^{\mathrm{D}}$ send the endpoint values of a solution of
\[
 Y''=(\xi_m^2+V_\alpha(C+s)-5)Y,\qquad 0<s<\ell ,
\]
to $(-Y'(0),Y'(\ell))$.
This matrix is real symmetric.
For $S_m(0)=0,\ S_m'(0)=1$, the corresponding solution $S_m$ gives $\beta_m=-(\mathsf D_m^{\mathrm{D}})_{12}=1/S_m(\ell)>0$ at small widths.
Put $M_0=\sup_{[C,C+\ell]}|V_\alpha-5|$ and $\xi_\pm=(\xi_m^2\pm M_0)^{1/2}$.
Scalar comparison bounds $S_m(\ell)$ between $\sinh(\xi_\pm\ell)/\xi_\pm$.
For the full matrix compare the minimum energies at fixed endpoint values with the two constant potentials.
The comparison matrices have eigenvalues $\xi_\pm\tanh(\xi_\pm\ell/2)$ and $\xi_\pm\coth(\xi_\pm\ell/2)$.
Consequently, uniformly for $m\ge1$,
\begin{equation}\label{eq:cav-softtrans}
 \begin{aligned}
 \|\varepsilon\mathsf D_m^{\mathrm{D}}-\lambda_m\operatorname{Id}\|
      &\le K_1\varepsilon^2/\lambda_m,\\
 \beta_m&=2\xi_m\mathrm{e}^{-\xi_m\ell}(1+O(1/\xi_m)),\qquad
 \sup_{m\ge2}\beta_m/\beta_1\le K_2\mathrm{e}^{-\pi\ell/(2\varepsilon)}.
 \end{aligned}
\end{equation}
The factor $\varepsilon$ in the matrix estimate comes from $\mathrm{d}y=\varepsilon\,\mathrm{d}t$ in the trace pairing.
The same energy comparison shows that the traces of finite energy functions vanishing on the lateral walls belong to $\mathcal E$, and that each pair in $\mathcal E^2$ has a finite energy channel solution.

\subsubsection{The two mouths}

For each of the two closed regions consider the solution with trace $h(t)$ for the conjugated field at its mouth, zero data elsewhere and, in the exterior, the outgoing condition.
Let $\mathcal G_{\varepsilon,\pm}h$ be its outward derivative in the conjugated variable multiplied by $\varepsilon$, with the minus sign in the subscript referring to the cavity.
We claim that
\begin{equation}\label{eq:cav-mouthlim}
 \|\mathcal G_{\varepsilon,\pm}-\mathcal G\|_{C^1_\lambda(\mathcal L(\mathcal E,\mathcal E^*))}
 \le K_3\varepsilon\sqrt{1+|\log\varepsilon|}.
\end{equation}

Take fixed flat half-disks around the mouths, away from the support of $g$.
In each use the inward coordinate $s$ and the tangential coordinate $\zeta=y-y_*$.
Let $P_h$ be the Poisson extension to the half-plane of the zero extension of $h$.
Use the lifting
\[
 L_\varepsilon h=\chi(s,\zeta) P_h(s/\varepsilon,\zeta/\varepsilon)
\]
with a fixed smooth cutoff supported in the half-disk and equal to one near its center.
Its gradient has $L^2$ norm at most $K_4\|h\|_{\mathcal E}$ by the energy bound for $\mathcal G$ and scale invariance in the plane.
For $r=(s^2+\zeta^2)^{1/2}\ge2\varepsilon$, the Poisson kernel gives a bound $K_5\varepsilon\|h\|_{\mathcal E}/r$ on the uncut lifting.
For $r<2\varepsilon$ use the $L^2$ contraction of the Poisson operator on each line.
On the support of the cutoff derivatives the uncut lifting and its first derivatives are $O(\varepsilon\|h\|_{\mathcal E})$.
By harmonicity,
\[
 \|L_\varepsilon h\|_{L^2}
 +\|(\Delta+5-V_\alpha)L_\varepsilon h\|_{L^2}
 \le K_6\varepsilon\sqrt{1+|\log\varepsilon|}\,\|h\|_{\mathcal E}.
\]

Cancel this residual by the closed Dirichlet inverse in the cavity and by the outgoing zero boundary inverse in the exterior.
For $n\ge3$ we first divide the local lifting and residual by $\sqrt{w_\alpha}$, lift by rotation and perform the global correction in the original variables.
The cavity inverse is needed only on the invariant subspace.
On the fixed collars the weighted and ordinary norms are equivalent.
The correction has local $H^1$ norm bounded by the last right-hand side up to a constant.
The same bound holds after a unit parameter derivative, since the local lifting is fixed and only the uniformly bounded closed inverse varies after pullback.
Pairing the normal derivative of the correction with a second cutoff lifting and using Green's identity gives the same bound in $\mathcal E^*$.
The scaled normal derivative of the first lifting is exactly $\mathcal G h$ on the mouth, proving \eqref{eq:cav-mouthlim}.

\subsubsection{Matching and the leading flux}

Every mouth trace now admits liftings on both sides, so matching the two outward derivatives in $\mathcal E^*$ gives the weak equation across each interface.
By \eqref{eq:cav-softtrans} and \eqref{eq:cav-mouthlim}, the system for the end values is
\begin{equation}\label{eq:cav-match}
 \begin{aligned}
 &\left[\operatorname{diag}(\mathcal G+\Lambda,\mathcal G+\Lambda)
     +O_{C^1_\lambda}\big(\varepsilon\sqrt{1+|\log\varepsilon|}\big)\right]
   \binom{u}{v}\\
 &\hspace{18mm}=-\varepsilon\binom{a(z)}{\mathrm{e}^{\mathrm{i}\tau} b}
       \mathbf 1+O_{C^1_\lambda}(\varepsilon^2)
       \quad\text{in }(\mathcal E^*)^2.
 \end{aligned}
\end{equation}
Here $\mathbf1$ acts by integration on $(-1,1)$.
The right side follows by expanding the closed normal derivatives at the centers of the fixed smooth patches, also for the parameter derivatives.
In particular \eqref{eq:cav-mouthdata} uses the two outward normals of the closed regions.
The operator $\mathcal G+\Lambda$ is coercive, so \eqref{eq:cav-match} is uniformly invertible.
Writing $H=(\mathcal G+\Lambda)^{-1}\mathbf1$, we obtain in $\mathcal E^2$
\begin{equation}\label{eq:cav-traces}
 \binom{u}{v}=-\varepsilon\binom{a(z)}{\mathrm{e}^{\mathrm{i}\tau}b}H
    +O_{C^1_\lambda}\big(\varepsilon^2\sqrt{1+|\log\varepsilon|}\big).
\end{equation}
The lifting and correction bounds above give $O_{C^1_\lambda}(\varepsilon)$ convergence in $H^1$ on the fixed rectangle.
The real function $H$ uniquely minimizes $\frac12\langle(\mathcal G+\Lambda)h,h\rangle-\int_{-1}^1h(t)\,\mathrm{d}t$ over real traces.
Taking absolute values of the two harmonic extensions cannot increase their energies, so $H\ge0$.
Since $H\ne0$ and $\phi_1(t)=\cos(\pi t/2)>0$ for $|t|<1$, its first coefficient $H_1$ is positive.

Before using \eqref{eq:cav-traces}, take the imaginary part of the exact pairing with the negative of the first row of each channel matrix.
All diagonal terms are real, leaving
\begin{equation}\label{eq:cav-crossflux}
 J_{\alpha,\varepsilon}=\varepsilon\sum_{m\ge1}
       \beta_m\Im(\overline{u_m}v_m).
\end{equation}
Divide \eqref{eq:cav-crossflux} by $\gamma_\varepsilon=\varepsilon^3\beta_1$.
The modes $m\ge2$ are bounded in $C^1_\lambda$ by a constant times $\sup_{m\ge2}\beta_m/\beta_1$, since $u/\varepsilon,v/\varepsilon$ and their first derivatives are bounded in $\mathcal E$.
The first mode gives
\[
 \frac{J_{\alpha,\varepsilon}}{\gamma_\varepsilon}
 =H_1^2\Im\big(\overline{a(z)}\,\mathrm{e}^{\mathrm{i}\tau}b\big)
 +O_{C^1_\lambda}\big(\varepsilon\sqrt{1+|\log\varepsilon|}\big).
\]
This proves \eqref{eq:cav-power} with $\beta=H_1^2>0$.
The asymptotic for $\gamma_\varepsilon$ follows from \eqref{eq:cav-softtrans}, completing the proof of Lemma~\ref{lem:cav-coupling}.

\bibliographystyle{plain}
\bibliography{ref28}
\end{document}